\documentclass[11pt]{amsart}
\usepackage[T1]{fontenc}
\usepackage{lmodern}
\usepackage[margin=1in]{geometry}
\usepackage{amsmath,amssymb,amsthm,mathtools,mathrsfs}
\usepackage{microtype,enumitem,booktabs,tabularx,array,needspace}
\usepackage{tikz}
\usepackage[colorlinks=true,linkcolor=blue,citecolor=blue,urlcolor=blue]{hyperref}
\hypersetup{
 pdftitle={Simple generators of fusion categories in arbitrary characteristic},
 pdfauthor={Shlomo Gelaki},
 pdfsubject={Fusion categories, tensor generators, universal gradings and positive characteristic},
 pdfkeywords={fusion category, simple generator, universal grading, nilpotent category}}
\setlist[enumerate]{label=\textup{(\arabic*)},leftmargin=2.2em}
\newcolumntype{Y}{>{\raggedright\arraybackslash}X}
\newtheorem{theorem}{Theorem}[section]
\newtheorem{proposition}[theorem]{Proposition}
\newtheorem{lemma}[theorem]{Lemma}
\newtheorem{corollary}[theorem]{Corollary}
\theoremstyle{definition}

\newtheorem{example}[theorem]{Example}

\newtheorem{remark}[theorem]{Remark}
\DeclareMathOperator{\ad}{ad}

\DeclareMathOperator{\Dim}{Dim}
\DeclareMathOperator{\End}{End}
\DeclareMathOperator{\Fib}{Fib}
\DeclareMathOperator{\FPdim}{FPdim}
\DeclareMathOperator{\Hom}{Hom}
\DeclareMathOperator{\Irr}{Irr}
\DeclareMathOperator{\Ind}{Ind}
\DeclareMathOperator{\rank}{rank}
\DeclareMathOperator{\Rep}{Rep}
\DeclareMathOperator{\Soc}{Soc}
\DeclareMathOperator{\Vect}{Vec}
\DeclareMathOperator{\Ver}{Ver}
\newcommand{\C}{\mathscr C}
\newcommand{\D}{\mathscr D}
\newcommand{\CC}{\mathbb C}
\newcommand{\QQ}{\mathbb Q}
\newcommand{\ZZ}{\mathbb Z}
\newcommand{\one}{\mathbf1}
\newcommand{\kk}{\mathbf k}
\newcommand{\gen}[1]{\langle #1\rangle}

\numberwithin{equation}{section}

\title[Simple generators of fusion categories in arbitrary characteristic]
{Simple generators of fusion categories in arbitrary characteristic}

\author{Shlomo Gelaki}
\address{Department of Mathematics,
Iowa State University, Ames, IA 50011, USA.}
\email{gelaki@iastate.edu}

\date{\today}

\begin{document}

\begin{abstract}
We study simple tensor generators of fusion categories over an
algebraically closed field of characteristic $p\ge 0$. We give intrinsic
formulas for ordinary and weighted counts of ordered generating tuples of simples,
where the weight of a tuple is the product of the squared Frobenius--Perron dimensions of its entries. For nilpotent fusion categories in which
every product $[Y][Y^*]$ for simple $Y$ is central in the Grothendieck ring, universal
degrees detect tensor generation. For arbitrary fusion categories, the universal grading
determines the fusion subcategory generated by external products of powers of
homogeneous tensor generators. For a self-dual simple generator in rank $r\geq2$, graph distances determine
the eventual support threshold. The sharp bound is $r-2$ for a bipartite fusion graph
and $2r-2$ otherwise.
For group-theoretical fusion categories $\mathscr C(G,\omega,H,\psi)$, we show that the Frobenius--Perron dimension of a fusion subcategory
with support subgroup $K$ and neutral kernel $N$ is $|K|/|N|$, obtaining a finite generator test and
counting formulas. These
results hold whenever $p\nmid |H|$, even
when $p\mid |G|$. We derive explicit criteria for core-free $H$ and for normal $H$ with trivial cocycles. In characteristic $0$, the center of a group-theoretical fusion
category has a faithful simple object exactly when its group of
invertible objects is cyclic; we also compute the weighted number of its
faithful simple objects. Finally, sphericalization yields arithmetic
obstructions for rank-two fusion categories.
Over an algebraically closed field of characteristic $p\equiv3\pmod4$, there are exactly four rank-two fusion
categories up to tensor equivalence. The rank-two rule
$X^{\otimes2}\cong\mathbf{1}\oplus2X$ is impossible for $p>2$.
\end{abstract}

\maketitle
\enlargethispage{3pt}
\begingroup
\small
\tableofcontents
\endgroup

\section{Introduction}\label{sec:introduction}

Let $\C$ be a fusion category over an algebraically closed field $\kk$ of characteristic $p\geq0$.
A {\em simple} object $X\in\C$ is \emph{faithful} if
every simple object of $\C$ occurs in a nonnegative tensor power of
$X$. Equivalently, the smallest fusion subcategory of $\C$ containing $X$ is
$\C$, and we write $\C=\langle X\rangle$. 
The requirement that a generator be simple imposes a substantial
restriction on the fusion rules.

The universal grading group $U(\C)$ is a first obstruction. If $X\in\C$ is faithful,
its degree generates $U(\C)$, so $U(\C)$ is cyclic
\cite[Theorem~4.1]{Natale}. Cyclicity alone is insufficient, even
for symmetric fusion categories in characteristic $0$ with trivial universal grading
(Example~\ref{ex:cyclic-not-sufficient}). The present paper studies
when degrees do determine generation, what further data are needed
when they do not, and how these criteria control the support of
tensor powers. We formulate statements for general fusion categories 
first, develop them for group-theoretical fusion categories, and then deduce
the characteristic-zero symmetric case and the pointed case.

\subsection{General generation criteria and support}

For an integer $t\geq1$, let $\nu_t(\C)$ count ordered generating tuples
$(X_1,\dots,X_t)$ of simple objects of $\C$, and let $\Phi_t(\C)$ be their weighted count,
with weight $\prod_{i=1}^t\FPdim(X_i)^2$. M\"obius inversion on the {\em lattice 
of fusion subcategories} $L(\C)$ of $\C$  gives
\[
 \nu_t(\C)=\sum_{\D\subseteq\C}\mu(\D,\C)\rank(\D)^t,
 \qquad
 \Phi_t(\C)=\sum_{\D\subseteq\C}\mu(\D,\C)\FPdim(\D)^t,
\]
where $\mu$ is the {\em M\"obius function} of $L(\C)$. Thus positivity of either invariant for $t=1$ is an intrinsic
categorical criterion for the existence of a faithful simple object
(Theorem~\ref{thm:intrinsic}).

Theorem~\ref{thm:nilpotent-central} shows that, in a {\em nilpotent}
fusion category $\C$ satisfying
\[
 [Y][Y^*]\in Z({\rm Gr}(\C))\qquad(Y\in\Irr(\C)),
\]
a family of objects generates $\C$ exactly when the degrees of its simple
constituents generate $U(\C)$. In particular, a faithful simple object
exists exactly when $U(\C)$ is cyclic. The centrality hypothesis is
weaker than commutativity of the Grothendieck ring ${\rm Gr}(\C)$. The proof extends
the commutator construction of \cite{GN} and the
commutative nilpotent criterion of \cite{Natale}. It also gives
counts for generating tuples and applies to generalized
Tambara--Yamagami fusion categories.

For arbitrary fusion categories $\C_i=\langle X_i\rangle$ with
$X_i$ simple, $1\le i\le t$, Theorem~\ref{thm:exponent-vectors} determines the
subcategory of $\boxtimes_{i=1}^t\C_i$ generated by any finite family of objects
$\boxtimes_{i=1}^tX_i^{\otimes q_{ij}}$; it is the sum of the universal
components indexed by the subgroup generated by the exponent vectors,
after removing inactive factors. The external product criterion and
the criterion for powers of one simple object follow immediately.
In particular, a product of faithful simples is faithful exactly when
the orders of the groups $U(\C_i)$ are pairwise
coprime (Corollary~\ref{thm:product-generators}). This removes the
nilpotence and commutativity assumptions in the sufficient product
criterion of \cite[Lemma~4.6]{Natale}.
The underlying connectivity criterion for the product of directed graphs is due to McAndrew \cite[Theorem~2]{McAndrew}.
The support and generated-subcategory formulas also hold when the
objects $X_i$ are homogeneous tensor generators which are not necessarily simple.

For a {\em self-dual} simple generator $X\in\C$ in rank $r\geq2$,
Theorem~\ref{thm:self-dual-saturation} identifies the exact eventual
support threshold with one less than the eccentricity of the root in the {\em fusion graph} of $X$ or its
{\em parity double cover}. The resulting uniform bounds are $r-2$ for a
bipartite graph and $2r-2$ otherwise. The threshold at the unit object $\one$ equals
the threshold for all fusion matrix entries. Classical 
results on primitive graphs give the odd-girth refinement \cite{WangWang,Zhou}, and quantum
$\mathfrak{sl}_2$ categories over $\mathbb C$ realize both uniform bounds in every rank.

\subsection{Group-theoretical categories and their centers}

Let $\C:=\mathscr C(G,\omega,H,\psi)$ be the category of
$\kk^\psi[H]$-bimodules in $\Vect(G,\omega)$. Its projective
representation labels and neutral fusion subcategory $\C_H\simeq \Rep(H)$ are described in
\cite{GelakiNaidu}. We work in characteristic $0$ or 
$p\nmid |H|$; the latter condition ensures semisimplicity of $\C$ even when $p\mid|G|$.

Theorem~\ref{thm:gt-subcategory} associates to a fusion subcategory
$\D\subseteq \C$ its {\em support} subgroup $H\subseteq K\subseteq G$ and a {\em normal} subgroup
$N\subseteq K$ contained in $H$, determined by
$\D\cap\C_H\simeq\Rep(H/N)$, and proves
$\FPdim(\D)=\frac{|K|}{|N|}$.
Thus, a generator test separates into full support $K=G$ and
trivial {\em neutral kernel} $N=1$. Theorem~\ref{thm:gt-generator} makes this
test finite using bounded tensor powers, and the subsequent results
express the intrinsic counts in group data. For {\em core-free} $H$, full
support suffices. For {\em normal} $H$ and {\em trivial} cocycles, a faithful simple exists precisely when $G/H$ is cyclic, the relative socle of $H$ is normally generated by one element in $G$, $Z(H)\subseteq Z(G)$, and $\gcd([G:H],|Z(H)|)=1$. The representation
criterion is Gasch\"utz's theorem, in the form reviewed and extended
in~\cite{Steinberg}; the pointed criterion is ordinary cyclic
generation. Both appear as corollaries of the general
group-theoretical results.

In characteristic $0$, Theorem~\ref{thm:center-existence} proves
that the {\em Drinfeld center} $\mathcal Z(\C)$ has a faithful
simple object if and only if its group of invertible objects is
cyclic, equivalently if its universal grading group is cyclic.
Natale proved necessity for all modular categories and sufficiency in the nilpotent modular case \cite[Corollary~4.9]{Natale}. For $Z(G)=1$, Naidu showed that a simple object of the twisted double generates exactly when its supporting conjugacy class normally generates $G$ \cite[Corollary~3.10]{Naidu2021}.
The proof combines the support and centralizer identities of
\cite{NNW} with a realization argument for monodromy characters.
We recover Naidu's criterion for an individual simple object
\cite[Theorem~3.9]{Naidu2021}, and give an explicit existence criterion for untwisted doubles. For {\em cyclic} $G$, the known fusion group \cite{BuicanRadhakrishnan,LiLiu} gives examples in which twisting changes the existence of a simple generator.
Corollary~\ref{thm:center-generator} also gives a weighted count in
terms of the normally generating elements of $G$ and the invertible
extension \eqref{eq:center-flux-sequence}.

\subsection{Rank-two fusion categories in positive characteristic}

In rank two the nontrivial simple object $X$ is self-dual and generates. The unit object occurs once in $X^{\otimes2}$, so the only undetermined fusion coefficient is the multiplicity of $X$ in $X^{\otimes2}$. In positive characteristic the lifting theorem applies when the categorical global dimension is nonzero. The remaining case leads to an arithmetic restriction on that multiplicity. For a rank-two fusion category with
$X^{\otimes2}=\one\oplus mX$ and $p>2$,
Theorem~\ref{thm:rank-two-obstruction} proves that zero global
dimension forces
\[
 p\mid s^2+4,
 \qquad |s|\leq m,
 \qquad s\equiv m\pmod2
\]
for some integer $s$. The argument uses the signed multiplicities of the two lifts of $X$ in the sphericalization, as in the characteristic-zero calculation of \cite[Lemmas~2.3--2.4]{Thornton}. It gives stronger bounds for even $m$
and for nonpivotal categories. Together with the lifting theorem
\cite{ENO,EtingofLifting} and the rank-two classifications
\cite{EOV,OstrikRankTwo}, it yields the four-class result for
$p\equiv3\pmod4$ and excludes $m=2$ for all $p>2$.

The organization of the paper is as follows. Section~\ref{sec:preliminaries} collects the definitions and standard
results used throughout. Sections~\ref{sec:general-generation}--\ref{sec:self-dual}
prove the general generation and support theorems, 
Section~\ref{sec:group-theoretical} treats
group-theoretical fusion categories and their centers, and 
Section~\ref{sec:rank-two} proves the rank-two obstructions.

\medskip
\noindent
{\bf Acknowledgements.}
This work was supported by Simons Foundation Award 963288.
ChatGPT assisted with proof checking, reference searches, and the revision of the exposition.

\section{Preliminaries}\label{sec:preliminaries}

Throughout, $\kk$ is an algebraically closed field of characteristic
$p\geq0$. 

\subsection{Finite groups}
\label{Finite groups:conventions} 
Let $G$ be a finite group.
For a subgroup $L\subseteq G$, its \emph{core} is the subgroup
$$\operatorname{core}_G(L):=\bigcap_{g\in G}gLg^{-1}\subseteq L;$$
$L$ is \emph{core-free} if $\operatorname{core}_G(L)=1$.
The \emph{socle} of $G$ is the subgroup $\Soc(G)\subseteq G$ generated by the {\em minimal nontrivial
normal subgroups} of $G$, and its \emph{abelian socle} is the subgroup $A(G)\subseteq G$ generated by those that are {\em abelian}.
For a subgroup $H\subseteq G$, the \emph{relative socle} is
\[
 S_G(H):=
 \left\langle 1\ne N\subseteq H\mid  
  N\text{ is minimal normal in }G\right\rangle.
\]
Then 
$S_G(H)=\Soc(G)\cap\operatorname{core}_G(H)$, and $S_G(H)=\Soc(G)\cap H$
when $H\subseteq G$ is {\em normal}.
Indeed, every normal subgroup contained in $H$ lies in
$\operatorname{core}_G(H)$, and the intersection of the socle with a
normal subgroup $N$ is generated by the minimal normal subgroups of
$G$ contained in $N$ \cite[Proposition~2.6]{Steinberg}. We say that a {\em normal} subgroup $N\subseteq G$ is
\emph{normally cyclic in $G$} if
$N=\langle gng^{-1}\mid g\in G\rangle$ for some element $n\in N$.

For {\em abelian} $G$, let
$\widehat G:=\operatorname{Hom}(G,\kk^\times)$ be its character
group; if $p\nmid |G|$, then
$|\widehat G|=|G|$.

\subsection{Nonnegative matrices and support graphs}\label{subsec:graph-terminology}

All graphs $\mathcal G$ considered below are {\em finite} with set of vertices $V(\mathcal G)$. Loops are allowed, but
multiple edges are omitted.

A \emph{walk of length} $n\geq0$ in a graph $\mathcal G$ is a sequence of vertices
$v_0,\ldots,v_n\in V(\mathcal G)$ in which consecutive vertices are adjacent.
If $\mathcal G$ is {\em directed}, each step must follow the direction of an edge.
Vertices and edges may be repeated. A walk is \emph{closed} if
$v_0=v_n$, and a \emph{path} if its vertices are distinct.
An {\em undirected} graph is \emph{connected} if any two vertices can be
joined by a path. A {\em directed} graph is \emph{strongly connected}
if there is a directed path for each ordered pair of vertices.

For a connected undirected graph $\mathcal G$, the \emph{distance}
$\operatorname{dist}_{\mathcal G}(u,v)$ is the minimum length of a
walk from $u$ to $v$. The \textbf{eccentricity} of a vertex $u$ and the
\emph{diameter} of $\mathcal G$ are
\[
 \operatorname{ecc}_{\mathcal G}(u)
   :=\max_{v\in V(\mathcal G)}\operatorname{dist}_{\mathcal G}(u,v),\qquad
 \operatorname{diam}(\mathcal G)
   :=\max_{u\in V(\mathcal G)}\operatorname{ecc}_{\mathcal G}(u).
\]
A \emph{cycle} in an undirected graph is a closed walk of positive
length with no repeated edges and with no repeated vertices apart
from its first and last vertex. A {\em loop} is a cycle of length one.
Traversing an edge and immediately returning along it does not form
a cycle. The \textbf{girth} of $\mathcal G$ is the minimum cycle length, and the
\textbf{odd girth} is the minimum odd cycle length. The respective
value is $\infty$ if no such cycle exists. A graph is \textbf{bipartite}
if its vertices can be partitioned into two sets so that every edge
joins the two sets (equivalently, it has no odd cycle).

The \textbf{parity double cover} of an {\em undirected} graph $\mathcal G$
is the graph $\widehat{\mathcal G}$ with vertex set
$V(\mathcal G)\times\ZZ/2\ZZ$ and adjacency rule
\[
 (u,\epsilon)\sim(v,\epsilon+1)
 \text{\quad if and only if \quad} u\sim v\text{ in }\mathcal G.
\]
In particular, a loop at $u$ gives an edge between $(u,0)$ and
$(u,1)$. The cover $\widehat{\mathcal G}$ is bipartite. A walk from $u$ to $v$ of length
$n$ lifts uniquely, after choosing its initial vertex $(u,0)$,
to a walk ending at $(v,n\bmod2)$. If $\mathcal G$ is {\em connected},
then $\widehat{\mathcal G}$ is connected exactly when
$\mathcal G$ is not bipartite.

Now let $M=(M_{v,u})_{u,v\in I}$ be a nonzero nonnegative real matrix,
with rows and columns indexed by a finite set $I$. Its
\textbf{directed support graph} $\mathcal G$ has vertex set $V(\mathcal G)=I$ and an arrow
$u\longrightarrow v$ exactly when $M_{v,u}>0$.
For every $n\geq0$, matrix multiplication gives
\[
 (M^n)_{v,u}>0
 \text{\quad if and only if there is a directed walk of length $n$ from $u$ to $v$}.
\]

The matrix $M$ is \textbf{irreducible} if its directed support graph 
is strongly connected. For an irreducible $M$, its \textbf{period}
(or {\em index of imprimitivity}) is the greatest common divisor
of the positive lengths of closed walks at a vertex. This number
is independent of the chosen vertex. If the period of $M$ is $d$, fixing
a vertex $u_0$ partitions $I$ into its \emph{cyclic classes}
$I_0,\ldots,I_{d-1}$, where a vertex $v$ belongs to $I_a$ when a walk
from $u_0$ to $v$ has length congruent to $a$ modulo $d$.
All such walks have the same residue, and every arrow goes from
$I_a$ to $I_{a+1}$, with indices interpreted modulo $d$
\cite[\S\S 1.2--1.3, Lemma~1.2 and Theorem~1.3]{Seneta}.

There is also a matrix characterization of irreducibility. Writing $n:=|I|$,
the matrix $M$ is irreducible if and only if it leaves no nonzero proper
coordinate subspace $\operatorname{span}\{e_u\mid u\in J\}$ invariant, where
$\varnothing\ne J\subsetneq I$ and the $e_u$ are the standard basis vectors.
Equivalently, every entry of $(I_n+M)^{n-1}$ is strictly positive
\cite[Chapter~1, Definition~3.14 and Theorem~3.20]{BermanPlemmons}.
Indeed, the $(v,u)$ entry is positive exactly when $v$ is reachable from $u$
by a walk of length at most $n-1$, and a shortest such walk has no repeated vertices.

The matrix $M$ is \textbf{primitive} if some positive power $M^n$
has all entries strictly positive. An irreducible matrix is primitive
exactly when its period is $1$ 
\cite[\S 1.3 and Theorem~1.4]{Seneta}.
For a primitive matrix, the \textbf{exponent} is the least positive
power with all entries positive \cite[pp.~67--68]{Zhou}.

Replacing every {\em positive} entry of $M$ by $1$ gives the
$0$--$1$ {\em adjacency matrix} $A$ of its support graph.
The matrices $M^n$ and $A^n$ have the same support graph for every $n\geq0$.

If $M$ is {\em symmetric}, we regard its support graph $\mathcal G$ as
undirected. Then $M$ is irreducible exactly when $\mathcal G$ is
connected. For a symmetric irreducible matrix with at least two rows, the period
is $2$ when its support graph is bipartite and $1$ otherwise.

\subsection{Fusion categories}
\label{subsec:conventions}

Let $\C$ be a fusion category over $\kk$. Thus $\C$ is a finite semisimple rigid
$\kk$-linear tensor category with simple unit object $\one$ and finite-dimensional
morphism spaces. 
We write $\Irr(\C)$ for the isomorphism
classes of the simples of $\C$, and $\rank(\C):=|\Irr(\C)|$. 

The {\em based Grothendieck ring} ${\rm Gr}(\C)$ of $\C$ has basis
$\{[Y]\mid Y\in\Irr(\C)\}$, nonnegative integral structure constants,
and involution $[Y]^*:=[Y^*]$. A \emph{based subring} of ${\rm Gr}(\C)$ is spanned by
a subset of this basis containing $[\one]$ and closed under duals and
constituents of products. The based subrings of ${\rm Gr}(\C)$ correspond to fusion
subcategories of $\C$. 

The \emph{adjoint subcategory} of $\C$ is the fusion subcategory $\C_{\ad}\subseteq \C$  
generated by the constituents of $Y\otimes Y^*$, $Y\in \Irr(\C)$.
The fusion category $\C$ is \emph{nilpotent} if its {\em upper central series}
$\C^{(0)}:=\C$ and $\C^{(j+1)}:=(\C^{(j)})_{\ad}$
eventually reaches $\Vect=\langle\one\rangle$. 

An object of $\C$ is \emph{invertible} if it has a two-sided tensor inverse, and
$\C$ is \emph{pointed} if all its simples are invertible.
We write $\Vect(G,\omega)$ for the fusion category of finite-dimensional $G$-graded vector
spaces with associator specified by a normalized $3$-cocycle
$\omega\in Z^3(G,\kk^\times)$.
Every pointed fusion category has this form
\cite[Proposition~4.10.3]{EGNO}.

The {\em Frobenius--Perron dimension} is the unique ring homomorphism
$\FPdim:{\rm Gr}(\C)\to\mathbb R$ taking positive values on the
simple basis, and
$\FPdim(\C):=\sum_{Y\in\Irr(\C)}\FPdim(Y)^2$.
For a full semisimple subcategory of $\C$, its Frobenius--Perron dimension is
defined by the same sum over its simples
(see \cite[\S 3.3 and \S 4.5]{EGNO}).

\subsubsection{The universal grading}
A grading of $\C$ by a finite group $G$ is a decomposition into full
semisimple subcategories $\C=\bigoplus_{g\in G}\C_g$ such that
$\C_g\otimes\C_h\subseteq\C_{gh}$. It is \emph{faithful} if every
component is nonzero. An object contained in one component is
\emph{homogeneous}, with that component index as its {\em degree}.
The {\em universal grading} is the faithful grading through which every
faithful group grading factors \cite[\S 3.6]{EGNO}. Write $U(\C)$ for the 
{\em universal grading group} of $\C$ and
$\C=\bigoplus_{g\in U(\C)}\C_g$
for its universal grading. Its neutral component is the adjoint subcategory
$\C_{\ad}$. In any faithful grading by a finite group $G$, the homogeneous components
have equal Frobenius--Perron dimension
\[
  \FPdim(\C_g)=\frac{\FPdim(\C)}{|G|}\qquad (g\in G).
\]
This holds in any characteristic; see \cite[Theorem~3.5.2]{EGNO}.

\begin{lemma}[{\cite[Proposition~4.14.7]{EGNO}}]
\label{lem:subgroups-components}
The assignment
$H\longmapsto\C_H:=\bigoplus_{h\in H}\C_h$
is an inclusion preserving bijection between subgroups $H\subseteq U(\C)$
and fusion subcategories of $\C$ containing $\C_{\ad}$. \qed
\end{lemma}

\subsubsection{Pivotal structures and sphericalization}
\label{subsec:sphericalization}

Let $V\in\C$. For a morphism $\phi:V\to V^{**}$, its \emph{left categorical trace} is
\[
 \operatorname{Tr}_V(\phi):=
 \operatorname{ev}_{V^*}\circ
 (\phi\otimes\mathrm{id}_{V^*})\circ\operatorname{coev}_V
 \in\End(\one)=\kk.
\]
A \emph{pivotal structure} on $\C$ is a monoidal natural isomorphism
$j:\mathrm{Id}_{\C}\xrightarrow{\cong}(-)^{**}$. It defines {\em dimensions}
$\dim_j(V):=\operatorname{Tr}_V(j_V)$ and is \emph{spherical} if
$\dim_j(V)=\dim_j(V^*)$ for all $V\in\C$.
Equivalently, the left and right pivotal traces agree.
It suffices to check this equality on simple objects
\cite[Definitions~4.7.7, 4.7.11, 4.7.14 and Theorem~4.7.15]{EGNO}.

Every simple $Y\in\C$ is isomorphic to $Y^{**}$.
For an isomorphism $\phi:Y\xrightarrow{\cong}Y^{**}$, the \emph{squared norm} of $Y$ and
the \emph{categorical global dimension} of $\C$ are
\[
 |Y|^2:=
 \operatorname{Tr}_Y(\phi)
 \operatorname{Tr}_{Y^*}\bigl((\phi^{-1})^*\bigr),
 \qquad
 \Dim(\C):=\sum_{Y\in\Irr(\C)}|Y|^2.
\]
The squared norm is independent of $\phi$ and is nonzero.
In a spherical category it equals $\dim(Y)^2$.
These facts hold in characteristic $p\ge 0$
\cite[\S 2.1, 2.2 and~9.1]{ENO};
see also \cite[Propositions~4.8.1, 4.8.4 and Definitions~7.21.2, 7.21.3]{EGNO}.

For the rest of this subsection, assume $p=0$ or $p>2$.
The categorical Radford isomorphism gives a canonical monoidal
isomorphism
\[
 \rho_V:V\xrightarrow{\cong}V^{****}\qquad (V\in\C)
\]
\cite[Corollary~7.19.3]{EGNO}. Together with double duality it defines
a coherent action of $\mathbb{Z}/2\mathbb{Z}$ on $\C$. The equivariantization
$\widetilde{\C}:=\C^{\mathbb{Z}/2\mathbb{Z}}$ is called the \emph{sphericalization} of $\C$
(the \emph{pivotalization} in \cite[Definition~7.21.9]{EGNO}).
The objects of $\widetilde{\C}$ are pairs $(V,f)$ with
\[
V\in\C,\qquad f:V\xrightarrow{\cong}V^{**},\qquad f^{**}\circ f=\rho_V.
\]
A morphism $u:(V,f)\to(W,h)$ is a morphism $u:V\to W$ satisfying
$h\circ u=u^{**}\circ f$. Tensor products use the monoidal
structure of double duality, and forgetting $f$ gives a faithful
exact tensor functor $F:\widetilde{\C}\to\C$.
The maps $f$ give $\widetilde{\C}$ a canonical pivotal structure,
which is spherical even when $\Dim(\C)=0$
\cite[Corollary~7.6 and Remark~7.7]{ENORadford}.

For each simple $Y\in\C$, choose $f_Y$ satisfying this compatibility
condition, with $f_{\one}={\rm id}_{\one}$.
Such a choice exists by rescaling any isomorphism
$Y\xrightarrow{\cong} Y^{**}$. There are exactly two simple lifts
$Y_\pm:=(Y,\pm f_Y)$, and these give all simples of
$\widetilde{\C}$. Indeed, after fixing the $f_Y$, the compatibility
condition on each isotypic multiplicity space is an involution,
which is diagonalizable since $p\ne2$.
Thus a general object may have both signs on different summands.
The unit object of $\widetilde{\C}$ is $\one_+$, while the sign object $g:=\one_-$ satisfies
$g^{\otimes 2}\cong\one_+$ and
$g\otimes(V,f)\cong(V,-f)\cong(V,f)\otimes g$, naturally in $(V,f)$.
Writing $d_Y:=\dim(Y_+)$, we have
\begin{equation}\label{eq:sphericalization-norms}
 \dim(Y_-)=-d_Y,\qquad
 d_Y\ne0,\qquad |Y|^2=d_Y^2.
\end{equation}
The last equality follows by computing the squared norm using $f_Y$
and the forgetful functor; compare \cite[Remark~3.1]{ENO}.
In particular, $\dim(\one_+)=1$ and $\dim(g)=-1$.
The restriction on $p$ is needed for semisimplicity of $\widetilde{\C}$, and imposes no condition on $\Dim(\C)$.

\subsubsection{Tambara--Yamagami categories}\label{subsec:nilpotent-prelim}

Let $A\ne 1$ be a finite {\em abelian} group. The
\emph{Tambara--Yamagami fusion categories} have simple objects
$A\sqcup\{m\}$ and tensor products
\[
 a\otimes b=ab,\qquad a\otimes m=m\otimes a=m,\qquad
 m\otimes m=\bigoplus_{a\in A}a.
\]
When $p\nmid|A|$, these 
categories are classified by triples $(A,\chi,\tau)$, where
$\chi:A\times A\to\kk^\times$ is a nondegenerate symmetric
bicharacter and $\tau^2=|A|^{-1}$, up to group isomorphisms
preserving $\chi$ and $\tau$ \cite{TY} and
\cite[\S 5.1]{DR}.

A {\em nonpointed} fusion category is a \emph{generalized
Tambara--Yamagami category} if the tensor product of every two
noninvertible simple objects is a sum of invertible simples.
Let $G$ be its group of invertible objects. The fusion rule
analysis of \cite[Lemma~5.1 and Proposition~5.2]{Natale} gives a
{\em normal} subgroup $\Gamma\subseteq G$, independent of the
noninvertible simple object $Y$, such that
\[
 Y\otimes Y^*=\bigoplus_{a\in\Gamma}a,
 \qquad \FPdim(Y)=\sqrt{|\Gamma|},
 \qquad \C_{\ad}=\langle a\mid a\in\Gamma\rangle\simeq\Vect(\Gamma).
\]
The subgroup $\Gamma$ fixes each noninvertible simple on both
the left and the right. Moreover, we have $|U(\C)|=2[G:\Gamma]$,
the degrees of the invertible objects form a subgroup of $U(\C)$ of index two isomorphic
to $G/\Gamma$, and every other universal component
has exactly one simple object. The claims about fusion rules and
universal degrees hold in every characteristic in which the category
exists. The equivalence $\C_{\ad}\simeq\Vect(\Gamma)$ follows
because the additive subcategory generated by a noninvertible simple
is a rank-one module category over $\C_{\ad}$, so the associator
restricted to $\Gamma$ is cohomologically trivial.

\subsubsection{Fibonacci and Verlinde categories}\label{subsec:standard-examples}

We write $\Fib$ for the {\em Fibonacci fusion category} over $\CC$ and
$\tau$ for its nontrivial simple object. Thus
$\tau^{\otimes2}\cong\one\oplus\tau$ and 
$\FPdim(\tau)=\frac{1+\sqrt5}{2}$.
The other nonpointed fusion category of rank two in characteristic $0$ is its
Yang--Lee Galois conjugate \cite{OstrikRankTwo}.

In characteristic $p>0$, $\Ver_p$ denotes the symmetric
semisimplification of $\Rep_{\kk}(\mathbb{Z}/p\mathbb{Z})$.
The fusion category $\Ver_p$ has simple objects
$L_1=\one,L_2,\ldots,L_{p-1}$, where $L_r$ is the image of the
indecomposable $\mathbb{Z}/p\mathbb{Z}$-module of dimension $r$. Their dimensions and
fusion rules are
\begin{equation*}
  \dim(L_r)=r\in\kk,\qquad
  L_r\otimes L_s\cong
  \bigoplus_{i=1}^{\min(r,s,p-r,p-s)}L_{|r-s|+2i-1}.
\end{equation*}
For $p>2$, $\Ver_p^+\subset \Ver_p$ is the full fusion subcategory with
simples $L_1,L_3,\ldots,L_{p-2}$ \cite[\S 3.1]{OstrikVerlinde}.

\subsection{Tensor generation}\label{subsec:fusion-matrices}
Let $\C$ be a fusion category over $\kk$.
For objects $V_1,\ldots,V_t\in\C$, let $\langle V_1,\ldots,V_t\rangle$
be the smallest fusion subcategory of $\C$ containing them, and call them
\emph{tensor generators} when $\langle V_1,\ldots,V_t\rangle=\C$.
A simple tensor generator is also called a \emph{faithful simple
object}. Tensor generation permits taking individual direct summands and is
therefore weaker than generation of the ordinary Grothendieck algebra;
\S\ref{subsec:ty} gives an example.

\begin{proposition}[{\cite[Theorem~4.1]{Natale}}]\label{prop:grading-obstruction}
If $X\in\C$ is a faithful simple object and $X\in\C_g$, then
$U(\C)=\langle g\rangle$ is cyclic. If $X\cong X^*$, then
$U(\C)=1$ or $U(\C)=\ZZ/2\ZZ$. \qed
\end{proposition}
The cited proof uses only degrees in the fusion ring and therefore applies
in any characteristic.

\Needspace{10\baselineskip}
For an integer $t\geq1$, let
\begin{equation}\label{nut}
 \nu_t(\C)
   :=\#\{(X_1,\ldots,X_t)\in\Irr(\C)^t\mid 
              \langle X_1,\ldots,X_t\rangle=\C\},
 \end{equation}
 \begin{equation}\label{Phit}             
 \Phi_t(\C)
   :=\sum_{\substack{(X_1,\ldots,X_t)\in\Irr(\C)^t\\
                     \langle X_1,\ldots,X_t\rangle=\C}}
              \prod_{i=1}^t\FPdim(X_i)^2.
\end{equation}
In \eqref{nut} and \eqref{Phit}, the tuples are ordered and repetitions are allowed.
For instance, $(X,X)$ contributes to $\nu_2(\C)$ exactly when $X$ generates
$\C$, in which case its contribution to $\Phi_2(\C)$ is $\FPdim(X)^4$.
Write $\nu(\C):=\nu_1(\C)$ and $\Phi(\C):=\Phi_1(\C)$.

Let $L(\mathscr C)$ be the finite {\em lattice of fusion subcategories}
of $\mathscr C$, ordered by inclusion. For
$\mathscr E\subseteq\mathscr F$ in $L(\C)$, define the interval
$[\mathscr E,\mathscr F]
 :=\{\mathscr D\in L(\mathscr C)\mid
       \mathscr E\subseteq\mathscr D\subseteq\mathscr F\}$.
The \emph{M\"obius function} $\mu$ assigns an integer
$\mu(\mathscr E,\mathscr F)$ to every such interval. It is defined
recursively by
\[
\mu(\mathscr F,\mathscr F)=1,\qquad \mu(\mathscr E,\mathscr F)
 =-\!\!\sum_{\mathscr E\subsetneq\mathscr D\subseteq\mathscr F}
          \mu(\mathscr D,\mathscr F)\qquad (\mathscr E\subsetneq\mathscr F).
\]
Equivalently, moving $\mu(\mathscr E,\mathscr F)$ to the sum
gives
\begin{equation}\label{defmub}
 \sum_{\mathscr E\subseteq\mathscr D\subseteq\mathscr F}
       \mu(\mathscr D,\mathscr F)
 =\begin{cases}
    1,&\mathscr E=\mathscr F,\\
    0,&\mathscr E\subsetneq\mathscr F.
   \end{cases}
\end{equation}

Let $0\ne V\in\C$.
The \emph{fusion matrix} $N_V$ is the matrix of left multiplication
by $[V]$ on the basis of simple objects; that is,
$(N_V)_{Z,Y}:=\dim_{\kk}\Hom_{\C}(Z,V\otimes Y)$.
We regard $N_V$ as a nonnegative real matrix, without reducing its
integer entries modulo $p$. Its directed support graph has vertex
set $\Irr(\C)$ and an arrow $Y\longrightarrow Z$ exactly when
$Z$ occurs in $V\otimes Y$. For every $n\geq0$, we have
\begin{equation}\label{eq:matrix-walk-support}
 (N_V^n)_{Z,Y}>0
 \text{\quad if and only if \quad}
 \Hom_{\C}(Z,V^{\otimes n}\otimes Y)\ne0.
\end{equation}

The following lemma identifies $\langle V\rangle$
with the constituents of the nonnegative powers of $V$.

\begin{lemma}\label{lem:short-powers}
Let $0\ne V\in\C$, and let
$\D:=\langle V\rangle$. The following hold:
\begin{enumerate}
\item
Every simple object of $\D$ occurs in
$V^{\otimes n}$ for some
$0\leq n\leq\rank(\D)-1$. 
\item
The fusion matrix $N_V$ of $V$
on $\Irr(\D)$ is irreducible. In particular, $\langle V\rangle=\C$ if and only if $N_V$ is
irreducible.
\end{enumerate}
\end{lemma}

\begin{proof}
(1) Let $\mathscr P\subseteq\C$ be the full additive subcategory spanned by the
simple constituents of $V^{\otimes n}$, $n\geq0$. It contains
$\one$ and is closed under constituents of tensor products, since
if $Y$ occurs in $V^{\otimes m}$ and $Z$ occurs in
$V^{\otimes n}$, every constituent of $Y\otimes Z$ occurs in
$V^{\otimes(m+n)}$. Moreover, the dual of a simple object $Y$
occurs in some nonnegative tensor power of $Y$
\cite[Lemma~4.11.3 and Corollary~4.11.4]{EGNO} (the cited argument
uses only the integral fusion ring and thus applies in every
characteristic). If $Y$ belongs to $\mathscr P$, its powers and
their constituents also belong to $\mathscr P$, so $Y^*$ belongs
to $\mathscr P$. Thus $\mathscr P\subseteq\C$ is a fusion subcategory
containing $V$, and hence $\D\subseteq\mathscr P$. 

Conversely, every $V^{\otimes n}$ belongs to
$\D=\langle V\rangle$, and hence $\mathscr P\subseteq\D$. Thus $\mathscr P=\D$, as claimed.

(2) Let $Y,Z\in\Irr(\D)$, and choose a simple constituent $T$ of
$Z\otimes Y^*$. Rigidity gives
\[
 0\ne\Hom_{\C}(T,Z\otimes Y^*)
 \cong\Hom_{\C}(T\otimes Y,Z).
\]
By semisimplicity, $Z$ is therefore a constituent of
$T\otimes Y$. Since $T$ occurs in some $V^{\otimes n}$ by (1), the
object $Z$ occurs in $V^{\otimes n}\otimes Y$. By
\eqref{eq:matrix-walk-support}, the support graph of the fusion
matrix $N_V$ on $\Irr(\D)$ has a directed walk from $Y$ to $Z$.
Thus the matrix $N_V$ is irreducible.

In particular, every vertex can be reached from $\one$.
A shortest such directed walk has no repeated vertices, since
the portion between two repetitions could be removed. Its length
is at most $\rank(\D)-1$, proving the claimed bound in (1). 

Finally,
if $N_V$ on $\Irr(\C)$ is irreducible, every simple of $\C$ is
reachable from $\one$ and hence belongs to $\D$. The converse
is the irreducibility just proved when $\D=\C$.
\end{proof}

For a faithful simple object, the period determines
the universal grading exactly. This case of the following proposition
is \cite[Theorem~4.2]{Burciu}. We give a fusion rule proof valid in
any characteristic and extend it to arbitrary tensor generators.

\begin{proposition}\label{prop:exact-period}
Let $\C$ be a fusion category over $\kk$. The following hold:
\begin{enumerate}
\item
Let $V\ne 0$ be a tensor generator of $\C$, let
$S\subseteq U(\C)$ be the set of degrees of its simple constituents,
and let $K\subseteq U(\C)$ be the normal subgroup generated by $gh^{-1}$ for
$g,h\in S$. If $d_V$ is the period of the fusion matrix $N_V$, then
\[
 U(\C)/K\cong\ZZ/d_V\ZZ,
\]
and the cyclic classes of $N_V$ are the components of this quotient
grading. In particular, for a homogeneous tensor generator the period
again equals $|U(\C)|$ and the cyclic classes are the universal components.
\item
Assume $\C=\langle X\rangle$, where $X$ is simple, and let $d$ be
the period of the fusion matrix $N_X$. Then
\begin{equation*}
 U(\C)\cong\ZZ/d\ZZ\text{\qquad and \qquad}
 d=\gcd\{n\geq1\mid\one\text{ occurs in }X^{\otimes n}\}.
\end{equation*}
Normalize $\deg X=1$ and index the cyclic class containing $\one$
by zero. Then the cyclic classes of $N_X$ are precisely
$\Irr(\C_a)$, for $a\in\ZZ/d\ZZ$.
\end{enumerate}
\end{proposition}

\begin{proof}
(1) By Lemma~\ref{lem:short-powers}, $N_V$ is irreducible, so its
directed support graph is strongly connected. Let $R_V$ be the set of
lengths of directed walks that start at $\one$, take at least one
step, and end at $\one$. By \eqref{eq:matrix-walk-support},
\[
 R_V=\{n\geq1\mid(N_V^n)_{\one,\one}>0\}
    =\{n\geq1\mid\one\text{ occurs in }V^{\otimes n}\}.
\]
This set is nonempty. Indeed, a simple constituent of $V$ gives an
arrow out of $\one$, and strong connectivity gives a walk from its
endpoint back to $\one$. By the definition of the period,
$d_V=\gcd R_V$.

Fix a simple object $Y\in\C$. Choose a directed walk from $\one$ to $Y$
and denote its length by $m$. To compare it with another such walk
of length $n$, append to both the same directed walk from $Y$ back
to $\one$, say of length $r$. If $Y=\one$, choose this last walk
with positive length, as above. The two resulting closed walks have
positive lengths $m+r$ and $n+r$. Both belong to $R_V$, so $d_V$
divides their difference $m-n$. Thus every walk from $\one$ to $Y$
has the same length modulo $d_V$. Denote this residue by
$a(Y)\in\ZZ/d_V\ZZ$. Equivalently, $a(Y)$ is the residue of any
$n\geq0$ for which $Y$ occurs in $V^{\otimes n}$. The length-zero
walk at $\one$ gives $a(\one)=0$.

If $Y$ occurs in $V^{\otimes m}$ and $Z$ occurs in
$V^{\otimes n}$, every constituent $T$ of $Y\otimes Z$ occurs
in $V^{\otimes(m+n)}$. Thus
\[
 a(T)=a(Y)+a(Z),\qquad a(\one)=0.
\]
Since $\one$ is a constituent of $Y\otimes Y^*$, it also
follows that $a(Y^*)=-a(Y)$. For each $0\leq n<d_V$, the
nonzero object $V^{\otimes n}$ has a simple constituent of
residue $n$. Hence the cyclic classes define a faithful
$\ZZ/d_V\ZZ$-grading of $\C$, in which every constituent of
$V$ has degree $1$.

The universal property of $U(\C)$ now gives a surjective
homomorphism
\[
 f:U(\C)\twoheadrightarrow\ZZ/d_V\ZZ,
 \qquad f(\deg Y)=a(Y).
\]
For $g,h\in S$, we have $f(g)=f(h)=1$, so $f(gh^{-1})=0$.
Thus $f$ kills the normal subgroup $K$ and induces a surjection
$U(\C)/K\twoheadrightarrow\ZZ/d_V\ZZ$.

Conversely, $S$ generates $U(\C)$, since every simple object occurs
in a power of $V$, so its universal degree is a product of
elements of $S$. All elements of $S$ have the same image in
$U(\C)/K$, and that image therefore generates the quotient.
Write $\bar g$ for this common image and $q:=|U(\C)/K|$ for its
order. In the quotient grading, $V^{\otimes n}$ is homogeneous of
degree $\bar g^{\,n}$. For each $n\in R_V$, the unit occurs in
$V^{\otimes n}$, so $\bar g^{\,n}=1$. Thus $q$ divides every
$n\in R_V$ and therefore divides $\gcd R_V=d_V$. The preceding surjection
gives $d_V\mid q$, so $q=d_V$ and the surjection is an
isomorphism. Since it sends the quotient degree of every simple
$Y$ to $a(Y)$, its homogeneous components are exactly the cyclic
classes of $N_V$. 

Finally, if $V$ is homogeneous, $S$ has one element,
so $K=1$ and the grading is universal.

(2) Apply (1) to $V=X$. A simple object is homogeneous, so
$U(\C)\cong\ZZ/d\ZZ$, and its degree corresponds to $1$.
With $V=X$, the description of $R_V$ at the start of the proof gives
\[
 d=\gcd R_X=\gcd\{n\geq1\mid\one\text{ occurs in }X^{\otimes n}\}.
\]
For each $a\in\ZZ/d\ZZ$, the cyclic class of residue $a$ consists of
the simples $Y$ with $a(Y)=a$. By (1) these are exactly the simples
in the universal component $\C_a$.
\end{proof}

If $X\in\Irr(\C)$ is {\em self-dual}, rigidity gives
$(N_X)_{Z,Y}=(N_X)_{Y,Z}$. The support graph of $N_X$ is then undirected
and is called the \emph{fusion graph} of $X$. If $X$ is faithful, this graph is connected. If in addition $\rank(\C)\geq2$, $U(\C)=\mathbb{Z}/2\mathbb{Z}$ when the graph is bipartite and $U(\C)=1$
otherwise, by Proposition~\ref{prop:exact-period}.

\subsubsection{Separable categories and lifting}\label{subsec:lifting}

Assume that $p>0$.
A fusion category $\C$ over $\kk$ with $\Dim(\C)\ne0$
is called \emph{separable}. In \cite[Theorem~9.3]{ENO}
it is proved that such a category has a unique lift to the Witt ring $W(\kk)$.
After extending scalars to an algebraic closure of the fraction field of $W(\kk)$, one
obtains a fusion category in characteristic $0$ with the same fusion rules.
Braided and symmetric structures lift as well \cite[Corollary~9.4]{ENO}.

Since the fusion rules are preserved, a faithful simple object of $\C$ lifts to a
faithful simple object. Thus classification theorems in characteristic $0$ 
apply to this subclass.

Faithfulness of the lifting procedure is proved by
Etingof~\cite{EtingofLifting}, who supplies complete proofs correcting a
gap in the original argument. In particular, equivalent 
lifts of separable categories in characteristic $0$ imply equivalent categories downstairs.

The existence of a simple generator does not imply separability. In
characteristic $p>0$, the category $\Vect(\mathbb{Z}/p\mathbb{Z})$ has an invertible simple
generator and global dimension $0$. Conversely, $0$ global
dimension does not imply failure to lift, since this pointed category
plainly lifts. Nonzero global dimension is a sufficient condition for the
general lifting theorem.

\subsection{Group-theoretical fusion categories}
\label{subsec:gt-preliminaries}

A fusion category is \emph{group-theoretical} if it is tensor equivalent to the tensor category
\begin{equation}
\label{eq:gt-presentation}
 \mathscr C(G,\omega,H,\psi)
 :={}_{\kk^\psi[H]}(\Vect(G,\omega))_{\kk^\psi[H]},
 \qquad d\psi=\omega|_{H^3},
\end{equation}
of $\kk^\psi[H]$-bimodules in $\Vect(G,\omega)$,
with the associator and coboundary conventions of
\cite[\S 2.1]{GelakiNaidu}. Here $G$ is a finite group, $H\subseteq G$ is a subgroup,
$\omega\in Z^3(G,\kk^{\times})$ is normalized, and $\psi\in C^2(H,\kk^{\times})$ is normalized. Our associator $(U\otimes V)\otimes W\to U\otimes(V\otimes W)$ acts in degrees $(a,b,c)$ by $\omega(a,b,c)^{-1}$, and $u_a u_b=\psi(a,b)u_{ab}$ in $\kk^\psi[H]$. 
The tensor product is the relative tensor product of
bimodules, and the unit object is $\kk^\psi[H]$.
In characteristic $p>0$ we assume $p\nmid|H|$, which ensures $\mathscr C(G,\omega,H,\psi)$ is fusion. 

Bimodules decompose
according to double cosets $HgH$. The category on each double coset
is the category of projective representations of
$H_g:=H\cap gHg^{-1}$
with a fixed multiplier $\alpha_g$ determined by $(\omega,\psi)$ as in \cite[Theorem~5.1]{GelakiNaidu}
and \cite[Corollary~6.7]{GelakiSanmarco}.
Since $p\nmid|H_g|$, 
each of these categories is semisimple. The usual 
construction of the dual category gives rigidity, and the neutral component has simple
unit object. Thus \eqref{eq:gt-presentation} is a fusion category under the
stated hypothesis, including when $p\mid|G|$.
Conversely, this hypothesis is necessary when $p>0$, since 
the full subcategory supported on $H$ is equivalent to $\Rep(H)$,
which is not semisimple if $p\mid|H|$.

Let $R$ be a set of representatives of $H\backslash G/H$ containing $1$.
The simple objects of $\C:=\mathscr C(G,\omega,H,\psi)$ are labeled by $(HgH,\pi)$, where
$g\in R$ and $\pi\in\Irr_{\alpha_g}(H_g)$ (equivalently, $\pi$ is an irreducible representation of the twisted group algebra $\kk^{\alpha_g}[H_g]$).
For a $\kk^\psi[H]$-bimodule $M$ in $\Vect(G,\omega)$, let
\[
 \operatorname{supp}(M):=\{g\in G\mid M_g\ne0\}.
\]
For a subgroup $H\subseteq K\subseteq G$, let $\mathscr C_K\subseteq \C$ be the full subcategory
of objects supported on $K$, and let $M_H$ be the direct summand
of $M$ supported on $H$.
We have the standard tensor equivalence
\begin{equation}\label{standard tensor equivalence}
 F_H:\mathscr C_H\xrightarrow{\simeq}\Rep(H)
\end{equation}
given by the degree-$1$ fiber \cite[Theorem~4.1]{GelakiNaidu}.
Explicitly, if $l_{h,1},r_{1,h}:M_1\to M_h$ are the left and right
actions, the ordinary $H$-action on $F_H(M)=M_1$ is
$r_{1,h}^{-1}l_{h,1}$.
For trivial cocycles it is $h\cdot v=hvh^{-1}$.

The usual Tannakian correspondence identifies fusion subcategories
of $\Rep(H)$ with the subcategories $\Rep(H/N)$, for {\em normal} subgroups
$N\subseteq H$ \cite{EGNO}. Indeed, if $T$ is the direct sum of the simples in such a subcategory and $N:=\ker T$, the matrix coefficients of $T$ separate the points of $H/N$. They therefore generate the function algebra $\mathscr O(H/N)$. Products of matrix coefficients are coefficients of tensor powers, and $\mathscr O(H/N)$ is the direct sum of the coefficient spaces of the irreducibles since $\kk[H/N]$ is semisimple. Thus every irreducible representation of $H/N$ occurs in a tensor power of $T$.

We use the dimension formulas
\begin{equation}\label{eq:gt-simple-dimensions}
 \FPdim(HgH,\pi)=[H:H_g]\dim\pi,\qquad
 \sum_{\pi\in\Irr_{\alpha_g}(H_g)}
      \FPdim(HgH,\pi)^2=|HgH|.
\end{equation}
Indeed, $\dim_\kk M/|H|$ is a positive normalized dimension function
on the bimodule fusion ring; graded right modules over $\kk^\psi[H]$
are free, so relative tensor product multiplies these normalized
dimensions. The second identity follows from
$\sum_\pi(\dim\pi)^2=|H_g|$ for the semisimple twisted group algebra $\kk^{\alpha_g}[H_g]$.
If
$\kappa_g:=|\Irr_{\alpha_g}(H_g)|$, then
\begin{equation}\label{eq:gt-subgroup-dimensions}
 r(K):=\rank(\mathscr C_K)=\sum_{g\in R\cap K}\kappa_g,
 \qquad \FPdim(\mathscr C_K)=|K|.
\end{equation}

\subsubsection{Drinfeld centers and monodromy in characteristic $0$}
\label{subsec:center-preliminaries}

Throughout this subsection 
$p=0$, $G$ is a finite group, and $\omega\in Z^3(G,\kk^\times)$ is normalized.
Let $\mathscr B:=\mathcal Z(\Vect(G,\omega))$ be the Drinfeld center of $\Vect(G,\omega)$. An object of $\mathscr B$ is an
object $V\in\Vect(G,\omega)$ together with a half-braiding, a family of natural
isomorphisms %
$\sigma^V_Y:Y\otimes V\xrightarrow{\cong}V\otimes Y$
compatible with tensor products.
With this convention the braiding of two central objects is
$c_{V,W}=\sigma^W_V$ \cite[Proposition~8.5.1]{EGNO}. 
With its canonical ribbon structure, $\mathscr B$
is a {modular} category of Frobenius--Perron dimension $|G|^2$;
in particular it is {\em nondegenerate}, and $\operatorname{Inv}(\mathscr B)$ is finite abelian.
For a fusion subcategory
$\mathscr D\subseteq\mathscr B$, its \emph{M\"uger centralizer}
$\mathscr D'$ consists of the objects whose double braiding with every
object of $\mathscr D$ is the identity. A braided fusion category is
\emph{nondegenerate} if its own M\"uger centralizer is $\Vect$.

We use the twisted double conventions of \cite[\S 5.1]{NNW}.
For $a\in G$, let
\begin{equation}\label{eq:center-beta-explicit}
 \beta_a(x,y)
 :=\frac{\omega(a,x,y)\omega(x,y,a)}{\omega(x,a,y)}
 \qquad (x,y\in C_G(a)).
\end{equation}
This is a normalized $2$-cocycle on the centralizer $C_G(a)$ of $a$.
The simple objects of $\mathscr B$ are $X(a,\pi)$, where $a$ represents a conjugacy
class of $G$ and $\pi$ is an irreducible projective representation of $C_G(a)$ with
$\pi(x)\pi(y)=\beta_a(x,y)\pi(xy)$.
More explicitly, on the degree-$a$ fiber of $X(a,\pi)$ the
half-braiding with the line of degree $x\in C_G(a)$ acts by $\pi(x)$.
The half-braiding identity then gives the multiplier in
\eqref{eq:center-beta-explicit}.
The underlying graded vector space of $X(a,\pi)$ has support $a^G$ and
\[
 \FPdim X(a,\pi)=[G:C_G(a)]\dim\pi.
\]
In particular, the invertible objects of $\mathscr B$  are precisely $(z,\lambda)$ with
$z\in Z(G)$ and a one-dimensional $\beta_z$-projective representation
$\lambda$ of $G$.

Let 
\[
G_{\mathrm{ab}}:=G/[G,G],\qquad 
 Z_\omega(G):=
 \{z\in Z(G)\mid [\beta_z]=0\text{ in }H^2(G,\kk^\times)\}.
\]
Then $\widehat{G_{\mathrm{ab}}}=\Hom(G,\kk^\times)$ is the group of invertibles in the fusion subcategory
$\Rep(G)\subseteq\mathscr B$.
The support map $q(z,\lambda)=z$ gives a (not necessarily split) exact sequence of finite
abelian groups
\begin{equation}\label{eq:center-flux-sequence}
 1\longrightarrow \widehat{G_{\mathrm{ab}}}\longrightarrow \operatorname{Inv}(\mathscr B)
       \xrightarrow{\,q\,} Z_\omega(G)\longrightarrow1.
\end{equation}
The twisted double coproduct gives
\begin{equation}\label{eq:center-invertible-product-explicit}
 (z,\lambda)(w,\mu)=(zw,\nu),\qquad
 \nu(x):=\beta_x(z,w)\lambda(x)\mu(x)\quad(x\in G).
\end{equation}
These descriptions of the group and its extension are standard 
\cite[Proposition~5.2 and its proof]{MasonNgCleft}.

For a simple object $X\in\mathscr B$ and an invertible object $L\in\operatorname{Inv}(\mathscr B)$, the object
$L\otimes X$ is simple in $\mathscr B$. Hence there is a nonzero scalar $m_X(L)\in\kk^\times$ such that
\begin{equation*}
 c_{X,L}c_{L,X}
   =m_X(L)\operatorname{id}_{L\otimes X},
\end{equation*}
where $c$ is the braiding of $\mathscr B$. The hexagon identities show that $m_X:\operatorname{Inv}(\mathscr B)\to\kk^\times$ is a
character. They also show that if $X,Y\in\mathscr B$ are simple and $Z\in\mathscr B$ is
any simple constituent of $X\otimes Y$, then
\begin{equation}\label{eq:center-monodromy-product}
 m_Z=m_Xm_Y.
\end{equation}
This gives an intrinsic character attached to every simple object of $\mathscr B$, which can be computed as
\begin{equation}\label{eq:center-monodromy-explicit}
 m_{X(a,\pi)}(z,\lambda)
   =\lambda(a)\frac{\operatorname{tr}\pi(z)}{\dim\pi}.
\end{equation}
Indeed, writing $L=(z,\lambda)$, on $L_z\otimes X(a,\pi)_a$,
which has total degree $za$, the standard twisted double
double braiding gives the operator $\lambda(a)\pi(z)$
\cite[\S 3]{ERW}. It is a scalar since the braiding square is an
endomorphism of the simple object $(z,\lambda)\otimes X(a,\pi)$.
In particular, $\pi(z)$ is scalar for every $z\in Z_\omega(G)$.

\section{General criteria for tensor generation}\label{sec:general-generation}

\subsection{An intrinsic categorical criterion}\label{sec:intrinsic}

The subcategory lattice (see \S\ref{subsec:fusion-matrices}) gives an intrinsic criterion for the
existence of a faithful simple object and, more generally, counts
all ordered tuples of simple objects that jointly generate the category. It applies to
every fusion category over an algebraically closed field $\kk$ of any
characteristic.
For a pointed category $\Vect(G,\omega)$, fusion subcategories
correspond to subgroups of $G$ and every simple has Frobenius--Perron
dimension one. Both counts then specialize to Hall's formula for the
number of ordered generating $t$-tuples of $G$ \cite{Hall}.
For $\C:=\Rep_{\CC}(G)$ and $t=1$, the weighted formula is
Palcoux's dual normal Euler totient. His central Euler totient gives
the corresponding identity for depth-two subfactor planar algebras
\cite[Theorem~8.4 and Corollary~8.7]{Palcoux}.

\begin{theorem}\label{thm:intrinsic}
Let $\C$ be a fusion category over $\kk$, let $\mu$ be the M\"obius function
of $L(\C)$, and let $t\geq1$ be an integer. Then the following hold:
\begin{enumerate}
\item
For $\nu_t(\C)$ \eqref{nut} and $\Phi_t(\C)$ \eqref{Phit}, we have
$$\nu_t(\C)
   =\sum_{\D\subseteq\C}\mu(\D,\C)\rank(\D)^t, 
       \qquad \Phi_t(\C)
=\sum_{\D\subseteq\C}\mu(\D,\C)\FPdim(\D)^t.$$
In particular, $\C$ has a faithful simple object if and only if
$\nu(\C)>0$, equivalently $\Phi(\C)>0$.
\item
Let $\D_1,\ldots,\D_s$ be the maximal proper
fusion subcategories of $\C$, let $J\subseteq\{1,\ldots,s\}$, and let
$\D_J:=\bigcap_{j\in J}\D_j$, with $\D_{\varnothing}:=\C$.
Then
$$
 \nu_t(\C)
 =\sum_{J\subseteq\{1,\ldots,s\}}
          (-1)^{|J|}\rank(\D_J)^t,\qquad\Phi_t(\C)
   =\sum_{J\subseteq\{1,\ldots,s\}}
          (-1)^{|J|}\FPdim(\D_J)^t.$$
\end{enumerate}
\end{theorem}

\begin{proof}
(1) Fix a tuple $(X_1,\ldots,X_t)\in\Irr(\C)^t$, and let
$\mathscr E:=\langle X_1,\ldots,X_t\rangle\subseteq\C$. By the definition of the generated fusion subcategory, a fusion subcategory
$\D\subseteq\C$ contains every $X_i$ if and only if it contains
$\mathscr E$.
Thus \eqref{defmub} gives
\[
 \sum_{\substack{\D\subseteq\C\\
                  X_1,\ldots,X_t\in\D}}\mu(\D,\C)
 =\sum_{\mathscr E\subseteq\D\subseteq\C}\mu(\D,\C)
 =\begin{cases}
    1,&\mathscr E=\C,\\
    0,&\mathscr E\ne\C.
   \end{cases}
\]
In particular, this sum is the indicator that the chosen tuple generates
$\C$. Summing over all $t$-tuples and interchanging the finite sums
therefore gives
\[
 \begin{aligned}
 \nu_t(\C)
 &=\sum_{(X_1,\ldots,X_t)\in\Irr(\C)^t}
       \sum_{\substack{\D\subseteq\C\\X_1,\ldots,X_t\in\D}}
          \mu(\D,\C)\\
 &=\sum_{\D\subseteq\C}\mu(\D,\C)
       \sum_{(X_1,\ldots,X_t)\in\Irr(\D)^t}1\\
 &=\sum_{\D\subseteq\C}\mu(\D,\C)\rank(\D)^t,
 \end{aligned}
\]
as claimed.

For the weighted count, multiply the indicator identity by
$\prod_{i=1}^t\FPdim(X_i)^2$ before summing. This gives
\[
 \begin{aligned}
 \Phi_t(\C)
 &=\sum_{\D\subseteq\C}\mu(\D,\C)
       \sum_{(X_1,\ldots,X_t)\in\Irr(\D)^t}
          \prod_{i=1}^t\FPdim(X_i)^2\\
 &=\sum_{\D\subseteq\C}\mu(\D,\C)
       \left(\sum_{X\in\Irr(\D)}\FPdim(X)^2\right)^t\\
 &=\sum_{\D\subseteq\C}\mu(\D,\C)\FPdim(\D)^t.
 \end{aligned}
\]
The second equality uses the independent choices of the $t$ entries
of a tuple. 

When $t=1$, the defining sum for $\Phi(\C)$ has one
strictly positive summand for each faithful simple object. Thus
$\nu(\C)>0$ and $\Phi(\C)>0$ are both equivalent to the existence
of such an object, irrespective of the signs in the M\"obius formulas.

(2) For a fixed tuple $(X_1,\ldots,X_t)$, let
\[
 I:=\{1\le j\le s\mid X_1,\ldots,X_t\in\D_j\}.
\]
If $\langle X_1,\ldots,X_t\rangle=\C$, then $I=\varnothing$. Conversely,
if $\langle X_1,\ldots,X_t\rangle\subsetneq \C$, $\langle X_1,\ldots,X_t\rangle$ is
contained in a maximal proper fusion subcategory (as $L(\C)$ is finite). Thus $\langle X_1,\ldots,X_t\rangle=\C$ if and only if
$I=\varnothing$.

For $J\subseteq\{1,\ldots,s\}$, every $X_i$ belongs
to $\D_J$ exactly when $J\subseteq I$. Hence
\[
 \sum_{\substack{J\subseteq\{1,\ldots,s\}\\
                  X_1,\ldots,X_t\in\D_J}}(-1)^{|J|}
 =\sum_{J\subseteq I}(-1)^{|J|}
 =\begin{cases}
    1,&I=\varnothing,\\
    (1-1)^{|I|}=0,&I\ne\varnothing.
   \end{cases}
\]
In particular this is another indicator for generation. Summing it over all $t$-tuples
gives the unweighted formula, since exactly $\rank(\D_J)^t$
$t$-tuples have all their entries in $\D_J$. 

For the weighted formula,
multiply by $\prod_{i=1}^t\FPdim(X_i)^2$ and sum. The total weight
of the tuples in $\Irr(\D_J)^t$ is $\FPdim(\D_J)^t$, by the
factorization used in (1). The convention $\D_{\varnothing}:=\C$
includes all tuples in the empty-intersection term and also covers
the case in which there are no maximal proper fusion subcategories.
\end{proof}

\subsection{Nilpotent fusion categories with central products}\label{sec:nilpotent}
\label{subsec:nilpotent-new}

For nilpotent fusion categories $\C$, the condition
\begin{equation}\label{eq:central-products}
 [Y][Y^*]\in Z({\rm Gr}(\C))\qquad(Y\in\Irr(\C))
\end{equation}
makes universal degrees detect generation. For commutative ${\rm Gr}(\C)$,
the degree criterion follows from
\cite[Theorem~2.1]{Natale}. The following extension uses a
version of the commutator construction that does not require
${\rm Gr}(\C)$ to be commutative.

For a based subring
$S\subseteq {\rm Gr}(\C)$, let
$S^{\mathrm{co}}
   :=\operatorname{span}_{\ZZ}\{[Y]\mid Y\in\Irr(\C),\ [Y][Y^*]\in S\}$.
For commutative ${\rm Gr}(\C)$, this is the \emph{commutator}
construction of \cite[Definition~4.8, Remark~4.9, and Lemma~4.15]{GN};
see also \cite[Definition~3.6.9]{EGNO}.

\begin{lemma}\label{lem:commutator-central}
Let $R:={\rm Gr}(\C)$ and $B:=\{[Y]\mid Y\in\Irr(\C)\}$, and assume
\eqref{eq:central-products}. The following hold. 
\begin{enumerate}
\item
For every $b\in B$, $bb^*=b^*b$.
\item
For every based subring $S\subseteq R$, 
$S^{\mathrm{co}}$ is a based subring of $R$ and satisfies
$(S^{\mathrm{co}})_{\ad}\subseteq S\subseteq S^{\mathrm{co}}$.
\end{enumerate}
\end{lemma}

\begin{proof}
(1) Extend the involution on $R$ $\mathbb R$-linearly to
$R_{\mathbb R}$, and let $t:R_{\mathbb R}\to\mathbb R$
extract the coefficient of the unit. The based-ring identities
give
\[
 t(uv)=t(vu),\qquad
 t(vv^*)=\sum_{b\in B}v_b^2
 \quad\text{for }v:=\sum_{b\in B}v_bb.
\]
In particular, $t(vv^*)=0$ implies $v=0$.
Fix $b\in B$, and let $z:=bb^*$ and $c:=b^*b$.
Both $z$ and $c$ are self-adjoint. Cyclicity of $t$ gives
$t(c^2)=t(z^2)$, while centrality of $z$ gives
\[
 t(cz)=t(b^*bz)=t(b^*zb)=t(zbb^*)=t(z^2).
\]
It follows that
$t\bigl((c-z)(c-z)^*\bigr)
 =t(c^2)-2t(cz)+t(z^2)=0$.
Positive definiteness therefore gives $c=z$, as claimed.

(2) If $b$ belongs to the basis of $S$, then $b^*$ does also,
so $bb^*\in S$. Hence $S\subseteq S^{\mathrm{co}}$; in
particular, $S^{\mathrm{co}}$ contains the unit. The basis set
defining $S^{\mathrm{co}}$ is closed under duality, since (1)
gives $b^*b=bb^*$.

Let $b,c\in B$ satisfy $bb^*,cc^*\in S$. Centrality of
$cc^*$ gives
\[
 (bc)(bc)^*=b(cc^*)b^*=(bb^*)(cc^*)\in S.
\]
Write $bc=\sum_a n_a a$, where $n_a\geq0$. Expanding the
left-hand side gives $\sum_{a,a'}n_an_{a'}aa'^*$, a sum
with nonnegative coefficients in the basis $B$. If $n_a>0$,
this expansion includes $n_a^2aa^*$. Since $S$ is based,
every basis element occurring in $(bc)(bc)^*$ belongs to $S$;
there can be no cancellation. Thus $aa^*\in S$ whenever
$n_a>0$. Every constituent of $bc$ therefore belongs to the
basis defining $S^{\mathrm{co}}$, proving product closure.
This proves that $S^{\mathrm{co}}$ is a based subring.

Finally, each product $bb^*$ defining
$(S^{\mathrm{co}})_{\ad}$ belongs to $S$, so
$(S^{\mathrm{co}})_{\ad}\subseteq S$.
\end{proof}

The following theorem includes the braided nilpotent criterion in
\cite[Theorems~4.1 and~4.7]{Natale}. Its proof uses only the
fusion rules, so it applies in every characteristic.

\begin{theorem}\label{thm:nilpotent-central}
Let $\C=\bigoplus_{g\in U(\C)}\C_g$ be a nilpotent fusion
category satisfying~\eqref{eq:central-products}.
\begin{enumerate}
\item Every maximal proper fusion subcategory of $\C$ contains
$\C_{\ad}$. These maximal proper fusion subcategories of $\C$ are exactly
$\C_H:=\bigoplus_{h\in H}\C_h$, where $H\subsetneq U(\C)$ is a maximal proper
subgroup.
\item For any finite family of nonzero objects $V_1,\ldots,V_t\in\C$,
let
\[
 S:=\{\deg X\mid X\in\Irr(\C),\ X\text{ occurs in some }V_i\}.
\]
Then
\[
 \langle V_1,\ldots,V_t\rangle=\C
 \text{\quad if and only if \quad} \langle S\rangle=U(\C).
\]
In particular if every $V_i$ is homogeneous, then
\[
 \langle V_1,\ldots,V_t\rangle=\C
 \text{\quad if and only if \quad}
 \langle\deg V_1,\ldots,\deg V_t\rangle=U(\C).
\]
\item 
A simple object of $\C$ is faithful if and only if its degree
generates $U(\C)$. Thus a faithful simple object exists if and only if
$U(\C)$ is cyclic.
\end{enumerate}
\end{theorem}

\begin{proof}
(1) Let $R:={\rm Gr}(\C)$, and let $M\subsetneq R$ be a
maximal proper based subring. The upper central series
$R^{(0)}:=R$, $R^{(j+1)}:=(R^{(j)})_{\ad}$ reaches
$\ZZ[\one]\subseteq M$. Thus there is a least integer $j$
such that $R^{(j)}\subseteq M$. Since $M\ne R$, we have
$j\geq1$ and $R^{(j-1)}\not\subseteq M$.
For every basis element $b$ of $R^{(j-1)}$, the product
$bb^*$ lies in $R^{(j)}\subseteq M$. By definition,
$R^{(j-1)}\subseteq M^{\mathrm{co}}$.

Lemma~\ref{lem:commutator-central} shows that
$M\subseteq M^{\mathrm{co}}$ and that $M^{\mathrm{co}}$ is
a based subring. The inclusion is strict, since
$R^{(j-1)}\not\subseteq M$. Maximality of $M$ therefore
gives $M^{\mathrm{co}}=R$, and the same lemma yields
$R_{\ad}=(M^{\mathrm{co}})_{\ad}\subseteq M$.
Thus every maximal proper fusion subcategory of $\C$ contains
$\C_{\ad}$. Lemma~\ref{lem:subgroups-components} identifies
the fusion subcategories containing $\C_{\ad}$ with subgroups
of $U(\C)$, preserving inclusions. It therefore identifies
their maximal proper members with the maximal proper subgroups,
as claimed.

(2) Let $H:=\langle S\rangle\subseteq U(\C)$. Every
constituent of every $V_i$ belongs to
$\C_H=\bigoplus_{h\in H}\C_h$. Since $\C_H\subseteq\C$ is a fusion
subcategory, it contains $\langle V_1,\ldots,V_t\rangle$.
Thus generation of $\C$ implies $H=U(\C)$.

Conversely, suppose that $S$ generates $U(\C)$ but that
$\langle V_1,\ldots,V_t\rangle\subsetneq\C$ is proper. Finiteness of the
subcategory lattice places it in a maximal proper fusion subcategory,
which has the form $\C_M$ for a proper subgroup
$M\subsetneq U(\C)$ by (1). Every constituent degree in $S$
then lies in $M$, contradicting $\langle S\rangle=U(\C)$.

If each $V_i$ is homogeneous, its constituents have the common
degree $\deg V_i$, giving the stated specialization.

(3) Apply (2) to a single simple object. Its degree generates
$U(\C)$ exactly when it is faithful. If $U(\C)$ is cyclic,
choose a generator of that group. The corresponding universal
component is nonzero and hence contains a simple object, which
is faithful by (2). 

Conversely, the degree of any faithful
simple generates $U(\C)$, so that group is cyclic. For
$\C=\Vect$, the claims hold directly, since there are no
maximal proper fusion subcategories, and the unit is faithful.
\end{proof}

Nilpotence cannot be omitted in Theorem \ref{thm:nilpotent-central}; Example~\ref{ex:cyclic-not-sufficient} below
gives a symmetric fusion category with trivial universal grading
and no faithful simple object.

\begin{corollary}\label{cor:generator-counts}\label{cor:generating-tuples}
Under the hypotheses of Theorem~\ref{thm:nilpotent-central}, the following hold:
\begin{enumerate}
\item
The minimum number of simple tensor generators of $\C$ equals the
minimum number of generators of $U(\C)$ (the empty generating
set is allowed for $\Vect$). 
\item
For every integer $t\geq1$, we have
$$
 \nu_t(\C)
=\sum_{\substack{(g_1,\ldots,g_t)\in U(\C)^t\\
                  \langle g_1,\ldots,g_t\rangle=U(\C)}}
          \prod_{i=1}^t\rank(\C_{g_i}),\qquad 
\Phi_t(\C)=\gamma_t(U(\C))
       \left(\frac{\FPdim(\C)}{|U(\C)|}\right)^t,
$$
where $\gamma_t(U(\C))$ denotes the number of $t$-tuples that generate $U(\C)$.
\item
If $U(\C)=\mathbb{Z}/d\mathbb{Z}$, then
\[
 \Phi_t(\C)=\FPdim(\C)^t
       \prod_{\substack{\ell\mid d\\\ell\text{ prime}}}
                (1-\ell^{-t}).
\]
In particular,
$$\nu(\C)=\sum_{\substack{g\in \mathbb{Z}/d\mathbb{Z}\\\langle g\rangle=\mathbb{Z}/d\mathbb{Z}}}
                    \rank(\C_g),\qquad\Phi(\C)=\frac{\varphi(d)}d\FPdim(\C).$$
\end{enumerate}                    
\end{corollary}

\begin{proof}
(1) The degrees of any family of simple tensor generators must
generate $U(\C)$, giving the lower bound. 

Conversely, choose
one simple object in each degree of a generating set of minimum cardinality; every such degree occurs because the universal grading is
faithful. Theorem~\ref{thm:nilpotent-central} shows that the
chosen simples generate $\C$. If $U(\C)=1$, then
$\C=\C_{\ad}$, so its upper central series is constant;
nilpotence forces $\C=\Vect$. In this case both minima are
zero, with the empty generating set convention.

(2) By Theorem~\ref{thm:nilpotent-central}, a tuple of simple
objects generates exactly when its tuple of degrees generates
$U(\C)$. For a fixed generating tuple $(g_1,\ldots,g_t)$ of $U(\C)$,
the choices of its simple entries are independent, so their
number is $\prod_{i=1}^t\rank(\C_{g_i})$. Their total weight is
\[
 \sum_{X_i\in\Irr(\C_{g_i}),\,1\leq i\leq t}
       \prod_{i=1}^t\FPdim(X_i)^2
 =\prod_{i=1}^t
       \left(\sum_{X_i\in\Irr(\C_{g_i})}\FPdim(X_i)^2\right)
 =\left(\frac{\FPdim(\C)}{|U(\C)|}\right)^t.
\]
The last equality uses the equal Frobenius--Perron dimensions
of faithful grading components. Summing over the generating
degree tuples gives both formulas.

(3) In the products below, $\ell$ ranges over the prime divisors of $d$. Write $d:=\prod_{\ell\mid d}\ell^{a_\ell}$.
A tuple generates $\ZZ/\ell^{a_\ell}\ZZ$ precisely when its
entries are not all divisible by $\ell$. Of the
$\ell^{a_\ell t}$ tuples, exactly
$\ell^{(a_\ell-1)t}$ fail this condition. The Chinese remainder
theorem therefore gives
\[
 \gamma_t(\ZZ/d\ZZ)
 =\prod_{\ell\mid d}
       \bigl(\ell^{a_\ell t}-\ell^{(a_\ell-1)t}\bigr)
 =d^t\prod_{\ell\mid d}(1-\ell^{-t}).
\]
Substitution in (2) proves the weighted formula. 

Taking $t=1$
gives the two last formulas, since a cyclic group of order $d$
has $\varphi(d)$ generators. For $d=1$, the products are empty
and equal one.
\end{proof}

\subsection{Tambara--Yamagami applications}\label{subsec:ty}
\label{subsec:generalized-ty-new}

The unique noninvertible simple $m$ in a Tambara--Yamagami
category generates it. This illustrates the distinction between
tensor generation and generation of the ordinary Grothendieck
algebra. Namely, $[m]^3=|A|[m]$, so the $\QQ$-algebra generated
by $[m]$ has dimension at most $3$. If $|A|>2$, this is smaller
than $\dim_{\QQ}({\rm Gr}(\C)\otimes_{\ZZ}\QQ)=|A|+1$.

\begin{corollary}\label{cor:generalized-ty-generators}
Let $\C$ be a generalized Tambara--Yamagami fusion category, and
let $G$ and $\Gamma$ be as in
\S\ref{subsec:nilpotent-prelim}. Then the following hold:
\begin{enumerate}
\item
$\C$ admits a
faithful simple object if and only if $U(\C)$ is cyclic.
\item
If $U(\C)$ is cyclic of order $d:=2[G:\Gamma]$, exactly $\varphi(d)$
simple objects of $\C$ are faithful. Each is noninvertible and has
Frobenius--Perron dimension $\sqrt{|\Gamma|}$.
\end{enumerate}
\end{corollary}

\begin{proof}
(1) Let $N:=\sum_{a\in\Gamma}[a]$. Since
$\Gamma\subseteq G$ is normal, conjugation by any invertible
class permutes the summands of $N$; hence $N$ commutes with
every invertible class. For a noninvertible simple $Y$, the
left and right stabilization by $\Gamma$ give
\[
 N[Y]=\sum_{a\in\Gamma}[a\otimes Y]
      =|\Gamma|[Y]
      =\sum_{a\in\Gamma}[Y\otimes a]=[Y]N.
\]
Thus $N$ is central in ${\rm Gr}(\C)$. For an invertible simple $Y$, the product
$[Y][Y^*]$ is $1$, and for a noninvertible simple it is $N$.
Therefore~\eqref{eq:central-products} holds. Moreover,
$\C_{\ad}\simeq\Vect(\Gamma)$ is pointed, so
$(\C_{\ad})_{\ad}=\Vect$ and $\C$ is nilpotent.
Theorem~\ref{thm:nilpotent-central} now proves (1).

(2) Theorem~\ref{thm:nilpotent-central} says that the faithful simples are exactly
those in components whose degrees generate $U(\C)$.
Every generator of the cyclic group of even order $d$ lies
outside its index-two subgroup of invertible degrees.
Each of these $\varphi(d)$ generator components has exactly
one simple object, which is noninvertible. These are all the
faithful simples, and their Frobenius--Perron dimensions are
$\sqrt{|\Gamma|}$ by the fusion rules in
\S\ref{subsec:nilpotent-prelim}.
\end{proof}

\begin{example}\label{ex:noncommutative-cyclic}
Assume $p\ne2$. Let
\[
 A:=\mathbb F_2^2,\qquad
 \chi(a,b):=(-1)^{a_1b_2+a_2b_1},\qquad
 \mathcal T:=\operatorname{TY}(A,\chi,1/2).
\]
The isometry $\alpha(a_1,a_2)=(a_2,a_1+a_2)$ has order $3$.
It permutes the invertibles and fixes the noninvertible simple
$m$. The standard Tambara--Yamagami associators are invariant
under this relabeling, giving a coherent $\mathbb{Z}/3\mathbb{Z}$-action 
\cite[Proposition~2.10]{NikshychActions}. Let
\[
 \C:=\mathcal T\rtimes \mathbb{Z}/3\mathbb{Z},\qquad
 (V,g)\otimes(W,h):=(V\otimes\alpha_g(W),gh),
\]
as in \cite[\S 3.1]{NikshychActions}. The underlying
semisimple category of $\C$ is a direct sum of copies of $\mathcal T$.

There are twelve invertible simples $(a,h)$, forming
$A\rtimes\mathbb{Z}/3\mathbb{Z}\cong A_4$, and three
noninvertible simples $(m,h)$ of Frobenius--Perron dimension $2$.
Thus $\rank(\C)=12+3=15$ and $\FPdim(\C)=12+3\cdot2^2=24$.
For an invertible simple $Y$ the product $Y\otimes Y^*$ is
$\one$, while
$(m,h)\otimes(m,h)^*\cong\bigoplus_{a\in A}(a,e)$.
These products generate $\Vect(A)$, so $\C_{\ad}=\Vect(A)$.
The assignments
\[
 \deg(a,h)=(0,h),\qquad \deg(m,h)=(1,h)
\]
define a faithful
$\mathbb{Z}/2\mathbb{Z}\times\mathbb{Z}/3\mathbb{Z}$-grading, since
the action preserves the Tambara--Yamagami parity, and the
crossed-product rule multiplies the second coordinates.
Its neutral component is exactly $\Vect(A)=\C_{\ad}$, so
this grading is universal. In particular,
$U(\C)=\mathbb{Z}/2\mathbb{Z}\times\mathbb{Z}/3\mathbb{Z}
       \cong\mathbb{Z}/6\mathbb{Z}$.
The invertible classes already form the nonabelian group $A_4$,
so ${\rm Gr}(\C)$ is noncommutative. Nevertheless,
$\sum_{a\in A}[(a,e)]$ is central in ${\rm Gr}(\C)$, since $A$ is normal in $A_4$,
and 
each summand fixes every noninvertible simple on both sides.
Consequently the sum acts by multiplication by $|A|=4$ on each
noninvertible basis class, on the left and on the right.
Thus every $[Y][Y^*]$ is central.
If $\mathbb{Z}/3\mathbb{Z}=\langle g\rangle$, Corollary~\ref{cor:generalized-ty-generators}
shows that the faithful simples are exactly $(m,g)$ and $(m,g^2)$.
Thus condition~\eqref{eq:central-products} is strictly weaker
than commutativity, even for categories generated by one simple. \qed
\end{example}

\section{Deligne products and tensor powers}\label{sec:products-powers}

The universal grading determines the fusion subcategory generated by
any finite collection of external products of powers of faithful
simple objects. This includes both external simple products and
powers within one category. All results in this section hold in
every characteristic $p\ge 0$.

Recall that a finite {\em Deligne product} $\boxtimes_i\C_i$ of fusion categories $\C_i$ has simple objects $\boxtimes_iX_i$ with $X_i\in\Irr(\C_i)$, componentwise tensor
product, and $\FPdim(\boxtimes_iX_i)=\prod_i\FPdim(X_i)$.

\begin{lemma}\label{lem:eventual-support}
Let $\C=\langle X\rangle$ be a fusion category over $\kk$, where $X$ is simple, and write
$U(\C)=\mathbb{Z}/d\mathbb{Z}$ with $\deg X=1$. For each simple $Y\in\C_a$,
the object $Y$ occurs in $X^{\otimes n}$ for every sufficiently
large $n\equiv a\pmod d$, and for no other residue class.
\end{lemma}

\begin{proof}
By Lemma~\ref{lem:short-powers}, $N_X$ is irreducible, and
Proposition~\ref{prop:exact-period} identifies its period with $d$
and its cyclic classes with the universal components. In the cyclic
decomposition of $N_X$, the restriction of $N_X^d$ to each cyclic
class is primitive \cite[Theorems~1.3--1.4]{Seneta}. In particular,
there is an integer $k_0$ such that
\[
 (N_X^{kd})_{\one,\one}>0\qquad(k\geq k_0).
\]
Choose $n_0\geq0$ for which $Y$ occurs in $X^{\otimes n_0}$.
Its degree gives $n_0\equiv a\pmod d$. For $k\geq k_0$,
nonnegativity of the matrix entries gives
\[
 (N_X^{n_0+kd})_{Y,\one}
 \geq (N_X^{n_0})_{Y,\one}(N_X^{kd})_{\one,\one}>0.
\]
Every sufficiently large integer congruent to $a$ has the form
$n_0+kd$ with $k\geq k_0$, so \eqref{eq:matrix-walk-support}
proves the claimed occurrence. 

Conversely, homogeneity of
$X^{\otimes n}$ forces $n\equiv a\pmod d$ whenever it contains $Y$.
\end{proof}

\begin{theorem}\label{thm:exponent-vectors}
Let $\C_i=\langle X_i\rangle$ be a fusion category over $\kk$ for $1\leq i\leq r$, with each
$X_i$ simple, and write $U(\C_i)=\mathbb{Z}/d_i\mathbb{Z}$ with $\deg X_i=1$.
Let $q^{(1)},\ldots,q^{(s)}\in\ZZ_{\geq0}^r$, where
$q^{(j)}:=(q_{1j},\ldots,q_{rj})$, and assume that every coordinate
is active; that is,
$\sum_{j=1}^s q_{ij}>0$ $(1\leq i\leq r)$.
Let
\[
 W_j:=\boxtimes_{i=1}^r X_i^{\otimes q_{ij}},\qquad
 H:=\langle\overline{q^{(1)}},\ldots,\overline{q^{(s)}}\rangle
       \subseteq\prod_{i=1}^r \mathbb{Z}/d_i\mathbb{Z},
\]
where the bar denotes coordinatewise reduction modulo $d_i$.
Then
\begin{equation}\label{eq:exponent-vector-subcategory}
 \langle W_1,\ldots,W_s\rangle
 =\bigoplus_{(a_1,\ldots,a_r)\in H}
       (\C_1)_{a_1}\boxtimes\cdots\boxtimes(\C_r)_{a_r},
\end{equation}
and
\[
 \FPdim\bigl(\langle W_1,\ldots,W_s\rangle\bigr)
   =\frac{|H|}{\prod_{i=1}^r d_i}
        \prod_{i=1}^r\FPdim(\C_i).
\]
In particular, $\langle W_1,\ldots,W_s\rangle=\boxtimes_{i=1}^r \C_i$ if and only if $H=\prod_{i=1}^r \mathbb{Z}/d_i\mathbb{Z}$.
If some coordinates are inactive, they contribute only $\Vect$;
the same formulas apply after deleting those coordinates.
\end{theorem}

\begin{proof}
Every $W_j$ is homogeneous of degree $\overline{q^{(j)}}$.
The full subcategory on the right side of
\eqref{eq:exponent-vector-subcategory} is closed under tensor
products, duals, and direct summands, since $H$ is a subgroup.
It contains every $W_j$, so it contains the generated subcategory.

For the reverse inclusion, fix $a:=(a_1,\ldots,a_r)\in H$ and
simples $Y_i\in(\C_i)_{a_i}$. By the definition of $H$, there
are (not necessarily nonnegative) integers $n_1,\ldots,n_s$ such that
\[
 a=\sum_{j=1}^s n_j\overline{q^{(j)}}.
\]
Let
$d:=\operatorname{lcm}(d_1,\ldots,d_r)$, and, for an integer
$m\geq0$, let
\[
 n_j(m):=n_j+dm,\qquad
 e_i(m):=\sum_{j=1}^s n_j(m)q_{ij}
       =\sum_{j=1}^s n_jq_{ij}+dm\sum_{j=1}^s q_{ij}.
\]
Adding $dm$ to each coefficient preserves the displayed equality
in the product of cyclic groups. Thus
$e_i(m)\equiv a_i\pmod{d_i}$ for every $i$. Moreover,
$n_j(m)\geq0$ for all sufficiently large $m$, and the activity
assumption $\sum_jq_{ij}>0$ implies $e_i(m)\longrightarrow\infty$
for every $i$. By Lemma~\ref{lem:eventual-support}, we may
therefore choose one $m$ such that all $n_j(m)$ are nonnegative
and every $Y_i$ occurs in $X_i^{\otimes e_i(m)}$.
It follows that $\boxtimes_{i=1}^rY_i$ is a direct summand of
\[
 \bigotimes_{j=1}^s W_j^{\otimes n_j(m)}
 \cong\boxtimes_{i=1}^r X_i^{\otimes e_i(m)}.
\]
This tensor product belongs to $\langle W_1,\ldots,W_s\rangle$,
which proves the reverse inclusion.

Each component of the product grading has Frobenius--Perron
dimension
\[
 \prod_{i=1}^r\FPdim((\C_i)_{a_i})
 =\prod_{i=1}^r\frac{\FPdim(\C_i)}{d_i}.
\]
There are exactly $|H|$ components in the generated fusion subcategory,
giving the dimension formula. All components of the product
grading are nonzero, so this fusion subcategory is the full product
exactly when $H$ is the full grading group. If a coordinate is
inactive, every $W_j$ has the unit object in that coordinate. Hence the generated
fusion subcategory lies in the copy of the product of the active factors
obtained by inserting units in the inactive coordinates.
\end{proof}

\subsection{External products of simple objects}\label{subsec:product-new}

For a single external product of faithful simples, one can also
identify the adjoint subcategory and the universal grading of
the generated category. This extends the sufficient condition
in \cite[Lemma~4.6]{Natale}, removing nilpotence and
commutativity of the Grothendieck rings, and making the condition necessary. It is
compatible with the categorical Goursat description in
\cite[Theorem~2.2]{NikshychBraidings}.
At the level of directed graphs, the coprimality criterion also follows
from McAndrew's theorem on the strong components of a direct product
\cite[Theorem~2]{McAndrew}. Indeed, the fusion matrix of an external
product is the Kronecker product of the individual fusion matrices.

\begin{corollary}\label{thm:product-generators}
Let $\C_i=\langle X_i\rangle$ be a fusion category over $\kk$ for $1\leq i\leq r$, with
$X_i$ simple, and let $U(\C_i)=\mathbb{Z}/d_i\mathbb{Z}$ with $\deg X_i=1$.
Let
$Z:=X_1\boxtimes\cdots\boxtimes X_r$, $H:=\langle(1,\ldots,1)\rangle\subseteq\prod_{i=1}^r \mathbb{Z}/d_i\mathbb{Z}$,
and $\ell:=\operatorname{lcm}(d_1,\ldots,d_r)$.
Then
\begin{equation*}
 \langle Z\rangle
 =\bigoplus_{(a_1,\ldots,a_r)\in H}
       (\C_1)_{a_1}\boxtimes\cdots\boxtimes(\C_r)_{a_r},
\end{equation*}
\begin{equation*}
 \langle Z\rangle_{\ad}=\boxtimes_{i=1}^r(\C_i)_{\ad},
 \qquad U(\langle Z\rangle)\cong H\cong \mathbb{Z}/\ell\mathbb{Z},
\end{equation*}
and
\begin{equation*}
 \FPdim(\langle Z\rangle)
   =\frac{\ell}{d_1\cdots d_r}\prod_{i=1}^r\FPdim(\C_i).
\end{equation*}
In particular, $\langle Z\rangle=\boxtimes_{i=1}^r\C_i$ if and
only if $d_1,\ldots,d_r$ are pairwise relatively prime.
\end{corollary}

\begin{proof}
Since $|H|=\ell$, the subcategory and dimension formulas follow from
Theorem~\ref{thm:exponent-vectors} with $s=1$ and
$q^{(1)}:=(1,\ldots,1)$.

Let $\mathscr E:=\langle Z\rangle$.
First, the simple-object support of $\mathscr E$ projects onto
every simple in each factor. Indeed, given $Y_i\in\Irr(\C_i)$,
choose $n\geq0$ such that $Y_i$ occurs in $X_i^{\otimes n}$.
Each $X_j^{\otimes n}$ is nonzero, so choose a simple constituent
$Y_j$ for every $j\ne i$. Then $\boxtimes_jY_j$ occurs in
$Z^{\otimes n}$ and hence belongs to $\mathscr E$.

For a simple $V:=V_1\boxtimes\cdots\boxtimes V_r$ of
$\mathscr E$, every $V_j\otimes V_j^*$ contains $\one$.
Thus $V\otimes V^*$ has, for every $i$, the direct summand
\[
 \one\boxtimes\cdots\boxtimes(V_i\otimes V_i^*)
       \boxtimes\cdots\boxtimes\one.
\]
All constituents of this summand belong to $\mathscr E_{\ad}$.
The preceding surjectivity allows $V_i$ to range over all
simples of $\C_i$, so $\mathscr E_{\ad}$ contains each embedded
factor $(\C_i)_{\ad}$. Taking tensor products yields
\[
 \boxtimes_{i=1}^r(\C_i)_{\ad}\subseteq\mathscr E_{\ad}.
\]
Conversely, every constituent of $V\otimes V^*$ belongs to the
product of the adjoint subcategories. These objects generate
$\mathscr E_{\ad}$, proving equality.

The displayed $H$-grading of $\mathscr E$ is faithful and its
neutral component is exactly $\mathscr E_{\ad}$. By universality
there is a group surjection $U(\mathscr E)\twoheadrightarrow H$.
The neutral component of the induced $H$-grading is the sum of
the universal components indexed by the kernel of this map.
Since it is already $\mathscr E_{\ad}$, and every universal
component is nonzero, the kernel is trivial. Hence
$U(\mathscr E)\cong H$.

Finally, the element $(1,\ldots,1)$ has order $\ell$, so
$H\cong\mathbb Z/\ell\mathbb Z$. It equals the full product
exactly when $\ell=d_1\cdots d_r$. Comparing the exponent of
each prime on both sides shows that this is equivalent to the
$d_i$ being pairwise relatively prime.
\end{proof}

\begin{example}\label{ex:unbounded-rank}
Since $U(\Fib)=1$, it follows from
Corollary~\ref{thm:product-generators} that the category $\Fib\boxtimes\Vect(\mathbb{Z}/n\mathbb{Z})$ has rank $2n$ and the
simple tensor generator $\tau\boxtimes g$, of Frobenius--Perron dimension $(1+\sqrt{5})/2$,
where $g$ generates $\mathbb{Z}/n\mathbb{Z}$. Thus fixed generator Frobenius--Perron dimension does not bound the rank. \qed
\end{example}

\begin{corollary}\label{cor:existence-in-product}
The Deligne product $\boxtimes_{i=1}^r\C_i$ of fusion categories over $\kk$ admits a faithful
simple object if and only if every $\C_i$ does and the orders
$|U(\C_i)|$ are pairwise relatively prime.
Under these conditions, its faithful simples are exactly the
external products of faithful simples in the $\C_i$, and
\[
 \nu\left(\boxtimes_{i=1}^r\C_i\right)=\prod_{i=1}^r\nu(\C_i),\qquad
 \Phi\left(\boxtimes_{i=1}^r\C_i\right)=\prod_{i=1}^r\Phi(\C_i).
\]
If these conditions fail, both invariants of the product vanish.
\end{corollary}

\begin{proof}
Every simple of $\boxtimes_{i=1}^r\C_i$ has the form
$X_1\boxtimes\cdots\boxtimes X_r$. If it generates the full
product, then, for any $Y_i\in\Irr(\C_i)$, the simple object
with $Y_i$ in the $i$th coordinate and units elsewhere occurs
in one of its tensor powers. In particular, $Y_i$ occurs in a
power of $X_i$, so each $X_i$ is faithful.
Corollary~\ref{thm:product-generators} now implies that the
orders $|U(\C_i)|$ are pairwise relatively prime. 

Conversely,
if each factor has a faithful simple and these orders are
pairwise relatively prime, Corollary~\ref{thm:product-generators} shows that every
external product of faithful simples is faithful.

Thus, under the stated conditions, the set of faithful simples
is the Cartesian product of the corresponding sets in the
factors. Its cardinality is the claimed product of the $\nu(\C_i)$.
For the weighted count, use
\[
 \FPdim(X_1\boxtimes\cdots\boxtimes X_r)^2
   =\prod_{i=1}^r\FPdim(X_i)^2
\]
and factor the finite sum over these independent choices.
This gives the formula for $\Phi$. If either condition fails,
there is no faithful simple in the product, so both defining
sums are empty and both invariants vanish.
\end{proof}

\begin{example}
Let $\mathcal T_A$ and $\mathcal T_B$ be Tambara--Yamagami
categories, with noninvertible generators $m$ and $n$.
Both universal grading groups are $\mathbb{Z}/2\mathbb{Z}$, so
$\mathcal T_A\boxtimes\mathcal T_B$ has no faithful simple.
The subcategory $\langle m\boxtimes n\rangle$ has simples
$A\times B$ and $m\boxtimes n$, and has Tambara--Yamagami
fusion rules. Its rank is $|A||B|+1$, and its
Frobenius--Perron dimension is $2|A||B|$, half that of the
ambient product. \qed
\end{example}

\subsection{Tensor powers in one category}\label{subsec:powers-new}

\begin{corollary}\label{thm:tensor-powers}\label{cor:several-powers}
Let $\C=\langle X\rangle$ be a fusion category over $\kk$, where $X$ is simple, and let
$U(\C)=\mathbb{Z}/d\mathbb{Z}$ with $\deg X=1$.
For integers $q_1,\ldots,q_s\geq1$, let
$h:=\gcd(d,q_1,\ldots,q_s)$. Then
\begin{equation*}
 \langle X^{\otimes q_1},\ldots,X^{\otimes q_s}\rangle
   =\bigoplus_{a\in h\ZZ/d\ZZ}\C_a,
 \qquad
 \FPdim\bigl(\langle X^{\otimes q_1},\ldots,
                         X^{\otimes q_s}\rangle\bigr)
   =\frac{\FPdim(\C)}h.
\end{equation*}
Thus $\langle X^{\otimes q_1},\ldots,X^{\otimes q_s}\rangle
   =\C$ if and only if $h=1$.
In particular, for every integer $q\geq1$, the object $X^{\otimes q}$ is a tensor generator exactly
when $\gcd(q,d)=1$.
\end{corollary}

\begin{proof}
Apply Theorem~\ref{thm:exponent-vectors} with one factor.
The subgroup of $\mathbb Z/d\mathbb Z$ generated by the
classes of $q_1,\ldots,q_s$ is $h\mathbb Z/d\mathbb Z$ 
(every integer combination is divisible by $h$, and B\'ezout's
identity expresses $h$ as an integer combination of
$d,q_1,\ldots,q_s$). This subgroup has $d/h$ elements.
The subcategory formula follows, and summing the common
component dimension $\FPdim(\C)/d$ over these $d/h$ components
gives $\FPdim(\C)/h$. It is the whole category exactly when
$h=1$. Taking $s=1$ gives the final claim.
\end{proof}

\begin{remark}\label{rem:inherited-grading}
(1) The grading in Theorem~\ref{thm:exponent-vectors} need not be
the universal grading of the generated fusion subcategory.
For example, an Ising category has simples $\one,g,\sigma$,
with $\sigma^{\otimes2}=\one\oplus g$ and $U(\C)=\mathbb{Z}/2\mathbb{Z}$.
The fusion subcategory $\langle\sigma^{\otimes2}\rangle$ is the
pointed rank-two category on $\one,g$. Its inherited grading
is trivial, whereas its universal grading group is $\mathbb{Z}/2\mathbb{Z}$.

(2) The eventual-support, exponent-vector, external-product fusion subcategory,
and tensor-power formulas in this section also hold for nonzero
homogeneous tensor generators. Indeed, Proposition~\ref{prop:exact-period}
identifies their periods and cyclic classes with the universal grading,
and the subsequent support arguments use only this identification.
The statements counting faithful simple objects retain their simplicity
assumptions. \qed
\end{remark}

\section{A self-dual generator}\label{sec:self-dual}
\label{subsec:sharp-self-dual}

Lemma~\ref{lem:short-powers} bounds the first occurrence of a
simple object. A self-dual simple generator also gives precise
thresholds beyond which every allowed simple continues to occur.
Each threshold is one less than the eccentricity of the starting vertex
in the fusion graph or its parity double cover (see
\S\ref{subsec:graph-terminology}). In the nonbipartite case the uniform
bound recovers the classical exponent bound for symmetric primitive
matrices~\cite{Shao,Zhou}. Fusion categories attain the bipartite and
nonbipartite bounds in every rank $r\geq2$.
For a nonbipartite graph, the global diameter formula below is
the identity for the exponent of a primitive graph
\cite[Corollary~3.7]{HuXu}, since its parity double cover is its
direct product with the two-vertex path.

\begin{theorem}\label{thm:self-dual-saturation}\label{prop:exact-thresholds}
Let $\C=\langle X\rangle$ be a fusion category over $\kk$, where $X$ is simple and self-dual,
let $r:=\rank(\C)\geq2$, and let $\mathcal G$ be the fusion graph of $X$.
For $Y\in\Irr(\C)$, let $N(Y)\geq0$ be the least nonnegative integer
such that, for every $n\geq N(Y)$, the object
$X^{\otimes n}\otimes Y$ contains every simple permitted by
its universal degree. Let
$N_{\mathrm{all}}:=\max_{Y\in\Irr(\C)}N(Y)$.
\begin{enumerate}
\item If $\mathcal G$ is bipartite, equivalently $U(\C)=\mathbb{Z}/2\mathbb{Z}$,
then
\[
 N(Y)=\operatorname{ecc}_{\mathcal G}(Y)-1,
 \qquad
 N_{\mathrm{all}}=\operatorname{diam}(\mathcal G)-1\leq r-2.
\]
Equality $N(Y)=r-2$ holds precisely when $\mathcal G$ is a
path with $Y$ at an endpoint. Thus $N_{\mathrm{all}}=r-2$
precisely when $\mathcal G$ is a path.
\item If $\mathcal G$ is not bipartite, equivalently $U(\C)=1$,
let $\widehat{\mathcal G}$ be its parity double cover. Then
\[
 N(Y)=\operatorname{ecc}_{\widehat{\mathcal G}}((Y,0))-1,
 \qquad
 N_{\mathrm{all}}=\operatorname{diam}(\widehat{\mathcal G})-1
                  \leq2r-2.
\]
Equality $N(Y)=2r-2$ holds precisely when $\mathcal G$ is a
path with a single loop at one endpoint and $Y$ at the other.
Thus $N_{\mathrm{all}}=2r-2$ precisely when $\mathcal G$ has
this form.
\item
In both cases, $N_{\mathrm{all}}=N(\one)$. Hence the threshold
for all fusion matrix entries equals the threshold for the
support of the powers of $X$. Both uniform bounds are sharp
for every $r\geq2$, already over $\CC$.
\end{enumerate}
\end{theorem}

\begin{proof}
(1)--(2) In the bipartite case, let $\Gamma:=\mathcal G$ and
root it at $u:=Y$. In the nonbipartite case, let
$\Gamma:=\widehat{\mathcal G}$ and root it at $u:=(Y,0)$.
In either case $\Gamma$ is a connected bipartite graph.
By \eqref{eq:matrix-walk-support} and
Proposition~\ref{prop:exact-period}, the required support at
exponent $n$ is equivalent to reaching every vertex in the
bipartition class selected by the parity of $n$.
For the double cover, this uses the correspondence between walks
of length $n$ in $\mathcal G$ and walks ending at $(Z,n\bmod2)$
in $\widehat{\mathcal G}$.

Let $e:=\operatorname{ecc}_{\Gamma}(u)$. If $v$ is in the
required bipartition class, then
$\operatorname{dist}_{\Gamma}(u,v)\equiv n\pmod2$.
For $n\geq e-1$, this distance is at most $n$; it is at most
$e$, and when $n=e-1$ the value $e$ has the wrong parity.
A shortest path can therefore be extended to a walk of length
$n$ by inserting backtracking steps, each of length two.
Such steps are available even for the path of length zero, since
$\Gamma$ is connected and has at least two vertices.
Thus every $n\geq e-1$ has the required support.

If $e\geq2$, choose $v$ at distance $e$. It belongs to the
required bipartition class at exponent $e-2$, but no walk of
that length reaches it. Hence the least threshold is exactly
$e-1$. If $e=1$, the preceding construction works for every
$n\geq0$, so the threshold is again $e-1=0$.
Maximizing over roots gives the diameter formulas. In the
double cover the involution $(V,\epsilon)\mapsto(V,\epsilon+1)$
preserves eccentricity, so roots of the form $(Y,0)$ suffice.
A connected graph with $v$ vertices has diameter at most $v-1$.
Using $v=r$ and $v=2r$, respectively, gives the two bounds.

For the equality cases, a connected loopless graph on $v$
vertices has eccentricity $v-1$ at $u$ exactly when it is a
path with endpoint $u$. Indeed, a shortest path of length
$v-1$ uses every vertex, and any additional edge would shorten
the distance between the endpoints of the path. This proves the bipartite
claim. In the other case, equality forces
$\widehat{\mathcal G}$ to be a path on $2r$ vertices with
$(Y,0)$ at an endpoint. Its fixed-point-free involution must
reverse this path. The quotient is a path on $r$ vertices,
and the central edge becomes a loop at the endpoint opposite
$Y$. Conversely, the parity double cover of this graph is
the stated path, proving both directions of the equality claim.

(3) Fix an exponent $n$ for which $X^{\otimes n}$ contains
every simple in its universal component. Let $Y,Z$ be simple
and suppose that $Z$ has the degree of
$X^{\otimes n}\otimes Y$. Choose a simple constituent $T$ of
the nonzero object $Z\otimes Y^*$. Its degree is the degree
of $X^{\otimes n}$, so $T$ occurs in that tensor power.
Rigidity gives
$0\ne\Hom_{\C}(T,Z\otimes Y^*)
    \cong\Hom_{\C}(T\otimes Y,Z)$.
Semisimplicity then makes $Z$ a direct summand of $T\otimes Y$,
and hence of $X^{\otimes n}\otimes Y$.
Thus full support at $\one$ implies full permitted support at
every root for the same exponent. The converse follows by
taking $Y=\one$. The sets of exponents at which these support
conditions hold are therefore equal, and
$N_{\mathrm{all}}=N(\one)$.

Example~\ref{ex:sharpness} below realizes both equality cases
over $\CC$ in every rank $r\geq2$.
\end{proof}

When $U(\C)=1$, the adjacency matrix $A$ of $\mathcal G$ is
primitive. Once $A^n$ is positive, so is $A^{n+1}$, since every
column of $A$ is nonzero. As $r\geq2$, $A^0$ is not positive.
Thus $N_{\mathrm{all}}$ equals the exponent of $A$. When the Grothendieck ring is commutative,
its complexification with the simple basis is a table algebra, and
$N(\one)$ is the covering number of $[X]$, the least positive $n$ for
which $X^{\otimes n}$ contains every simple. If $t$ denotes the number
of nonunit self-dual simples, Xu's bound for a real basis element gives
$N(\one)\leq r+t-1\leq2r-2$ \cite[Proposition~2.3(ii)]{XuTable}.
The following odd-girth bound and its equality case are due to
J.~Wang and D.~Wang \cite{WangWang}. We use the proof given by Zhou.

\begin{corollary}[{\cite[Theorem~1]{Zhou}}]\label{cor:odd-girth}
Under the hypotheses of Theorem~\ref{thm:self-dual-saturation},
suppose $U(\C)=1$, and let $g$ be the odd girth of $\mathcal G$,
with a loop counted as a cycle of length one. Then
\[
 N_{\mathrm{all}}\leq2\operatorname{diam}(\mathcal G)\leq2r-g-1.
\]
Equality $N_{\mathrm{all}}=2r-g-1$ holds precisely when $\mathcal G$ consists of an
odd cycle of length $g$ with a path of length $r-g$ attached
at one of its vertices. In particular, a loopless fusion graph
satisfies $N_{\mathrm{all}}\leq2r-4$. \qed
\end{corollary}

The equality cases of Theorem~\ref{thm:self-dual-saturation}
have the following realizations.

\begin{example}
\label{ex:sharpness}
Take $\kk=\CC$, and let $\mathcal C(\mathfrak{sl}_2,k)$ denote the
standard quantum $\mathfrak{sl}_2$ fusion category at
level $k\geq1$. Thus it has $k+1$ simple objects
$V_0,\ldots,V_k$, with $V_0=\one$, and truncated fusion rules
\[
  V_a\otimes V_b
  \cong
  \bigoplus_{\substack{|a-b|\leq c\leq\min\{a+b,\,2k-a-b\}\\
                       c\equiv a+b\pmod2}}V_c\qquad (0\le a,b\le k).
\]
Every $V_a$ is self-dual. These categories and their even
fusion subcategories are the $A$ and adjoint $A$ families recalled
in~\cite[Section~2]{EMSmall}.

For the bipartite bound, take $k=r-1$ and $X:=V_1$.
The fusion graph of $X$ is the path
$V_0,\ V_1,\ \ldots,\ V_{r-1}$,
with $V_0=\one$ at an endpoint. Hence $X$ is faithful and
$N(\one)=N_{\mathrm{all}}=r-2$.

For the nonbipartite bound, take the even fusion subcategory of
$\mathcal C(\mathfrak{sl}_2,2r-1)$. Its simple objects are
$V_0,V_2,\ldots,V_{2r-2}$, so its rank is $r$. Let
$X:=V_{2r-2}$. The fusion rules give
\[
  X\otimes V_0=V_{2r-2},\qquad
  X\otimes V_{2j}
    =V_{2r-2j}\oplus V_{2r-2-2j}
    \quad(1\leq j\leq r-1).
\]
For $0\leq j\leq r-1$, let
\[
  W_j=
  \begin{cases}
    V_j,&j\text{ even},\\
    V_{2r-j-1},&j\text{ odd}.
  \end{cases}
\]
Substituting these labels into the fusion rules gives
 $$X\otimes W_0=W_1,$$
$$X\otimes W_j=W_{j-1}\oplus W_{j+1}
                         \qquad(1\leq j\leq r-2),$$
$$X\otimes W_{r-1}=W_{r-2}\oplus W_{r-1}.$$
The middle range is empty when $r=2$. Thus, in the order
$W_0,\ldots,W_{r-1}$, the fusion graph of $X$ is a path with a single
loop at $W_{r-1}$ and with $W_0=\one$. It is
connected and nonbipartite, so $X$ is faithful
and the universal grading is trivial. Theorem~\ref{thm:self-dual-saturation}
gives $N(\one)=N_{\mathrm{all}}=2r-2$.
\begin{center}
\begin{minipage}{\textwidth}\centering
\begin{tikzpicture}[x=1cm,y=1cm,line width=0.65pt,
                    every node/.style={font=\small}]
  \node[anchor=west] at (-0.45,3.85)
    {\textup{(a)} $\mathcal C(\mathfrak{sl}_2,r-1)$, with $X:=V_1$};
  \draw (0,3.05)--(3.65,3.05);
  \draw (5.35,3.05)--(7.2,3.05);
  \node at (4.5,3.05) {$\cdots$};
  \foreach \x in {0,1.8,7.2} {\fill (\x,3.05) circle (2pt);}
  \node[below=5pt] at (0,3.05) {$V_0=\one$};
  \node[below=5pt] at (1.8,3.05) {$V_1=X$};
  \node[below=5pt] at (7.2,3.05) {$V_{r-1}$};
  \node[anchor=west,align=left] at (8.45,3.05)
    {$U=C_2$\\$N(\one)=r-2$};

  \draw (0,1.8)--(7.2,1.8);
  \foreach \j in {0,...,4} {\fill (1.8*\j,1.8) circle (2pt);}
  \node[below=5pt] at (0,1.8) {$V_0=\one$};
  \node[below=5pt] at (1.8,1.8) {$V_1=X$};
  \node[below=5pt] at (3.6,1.8) {$V_2$};
  \node[below=5pt] at (5.4,1.8) {$V_3$};
  \node[below=5pt] at (7.2,1.8) {$V_4$};
  \node[anchor=west,align=left] at (8.45,1.8)
    {$r=5$\\$N(\one)=3$};
  \node[anchor=west] at (-0.45,0.65)
    {\textup{(b)} Even subcategory of $\mathcal C(\mathfrak{sl}_2,2r-1)$,
      with $X:=V_{2r-2}$};
  \draw (0,-0.15)--(3.65,-0.15);
  \draw (5.35,-0.15)--(7.2,-0.15);
  \node at (4.5,-0.15) {$\cdots$};
  \draw (7.48,-0.15) circle (0.28);
  \foreach \x in {0,1.8,7.2} {\fill (\x,-0.15) circle (2pt);}
  \node[below=5pt] at (0,-0.15) {$W_0=\one$};
  \node[below=5pt] at (1.8,-0.15) {$W_1=X$};
  \node[below=5pt] at (7.2,-0.15) {$W_{r-1}$};
  \node[anchor=west,align=left] at (8.45,-0.15)
    {$U=1$\\$N(\one)=2r-2$};

  \draw (0,-1.4)--(7.2,-1.4);
  \draw (7.48,-1.4) circle (0.28);
  \foreach \j in {0,...,4} {\fill (1.8*\j,-1.4) circle (2pt);}
  \node[below=5pt] at (0,-1.4) {$V_0=\one$};
  \node[below=5pt] at (1.8,-1.4) {$V_8=X$};
  \node[below=5pt] at (3.6,-1.4) {$V_2$};
  \node[below=5pt] at (5.4,-1.4) {$V_6$};
  \node[below=5pt] at (7.2,-1.4) {$V_4$};
  \node[anchor=west,align=left] at (8.45,-1.4)
    {$r=5$\\$N(\one)=8$};
\end{tikzpicture}

\smallskip
\parbox{0.94\textwidth}{\small
Fusion graphs of the two families. Each general pattern is followed
by its realization for $r=5$. For $r=2$, each path has only the
vertices $\one,X$, and the graph in \textup{(b)} has its loop at $X$.
In the general pattern in \textup{(b)}, the $V$-labels are given by
the displayed definition of $W_j$.}
\end{minipage}
\end{center}

These examples prove sharpness for every $r\geq2$ over $\CC$. \qed
\end{example}

\section{Group-theoretical fusion categories and their centers}\label{sec:group-theoretical}

Throughout this section, let
$\mathscr C:=\mathscr C(G,\omega,H,\psi)$ be a group-theoretical fusion category over $\kk$ as in
\S\ref{subsec:gt-preliminaries}. The field $\kk$ is algebraically
closed, and its characteristic is $0$ or $p\nmid |H|$.
In particular, the results allow 
$p\mid |G|$. We first identify the support and neutral kernel of the fusion subcategory
of $\C$ generated by an arbitrary object and compute its dimension. We then
specialize the criterion and the intrinsic counts to simple objects
and their finite tuples.

\subsection{Supports and neutral kernels}

\begin{lemma}\label{lem:gt-intermediate}
For objects $M,N\in\mathscr C$, the following hold:
\begin{enumerate}
\item
$\operatorname{supp}(M\otimes N)
 =\operatorname{supp}(M)\operatorname{supp}(N)$.
\item
The union of the supports of a fusion subcategory of $\C$ is a subgroup of $G$
containing $H$. 
\item
The fusion subcategories of $\C$ containing $\mathscr C_H$
are precisely $\mathscr C_K$, for subgroups $H\subseteq K\subseteq G$.
\end{enumerate}
\end{lemma}

\begin{proof}
(1) Choose representatives $t$ of the cosets $tH$ in
$\operatorname{supp}(M)$. Right multiplication by the basis element of degree $h$
induces an isomorphism $M_t\xrightarrow{\cong} M_{th}$, since the action in degree
$h^{-1}$ gives an inverse up to a nonzero scalar. Thus, as a graded right module, $M$ is the direct sum
of the free modules generated by the vector spaces $M_t$ in degrees
$t$. Tensoring over $\kk^\psi[H]$ with $N$ gives, as a graded vector
space, a direct sum with homogeneous pieces $M_t\otimes_\kk N_x$
in degrees $tx$. In particular, none of these pieces vanishes when
both factors are nonzero. Therefore
\[
 \operatorname{supp}(M\otimes N)
 =\bigcup_t t\operatorname{supp}(N)
 =\operatorname{supp}(M)\operatorname{supp}(N),
\]
where the last equality uses
$H\operatorname{supp}(N)=\operatorname{supp}(N)$.
(The cocycles affect only the nonzero scalar factors in these
identifications.)

(2) The union contains $H$, the support of the unit object.
If two elements belong to this union, choose objects whose supports
contain them; their product belongs to the support of the tensor
product by (1). Duality inverts supports, so the union is also
closed under inverses. It is therefore a subgroup containing $H$.

(3) Every $\mathscr C_K$ is a fusion subcategory of $\C$ containing
$\mathscr C_H$, by (1) and the behavior of supports under duality.
Conversely, let $\mathscr D$ contain $\mathscr C_H$, and let $K$
be its support subgroup. Choose a simple object
$Y:=(HgH,\pi)\in\mathscr D$ supported on a double coset in $K$.
For $T_\tau:=F_H^{-1}(\tau)$ (see \eqref{standard tensor equivalence}), the degree-$g$ fiber of
$T_\tau\otimes Y$ affords $\tau|_{H_g}\otimes\pi$.
Take $\tau$ to be the regular representation of $H$. Its
restriction to $H_g$ is $[H:H_g]$ copies of the regular
representation of $H_g$, and
\[
 \kk[H_g]\otimes\pi
 \cong\bigl(\kk^{\alpha_g}[H_g]\bigr)^{\oplus\dim\pi}
\]
as $\alpha_g$-projective representations, with diagonal action
on the left. For example, this isomorphism is obtained by sending
$e_h\otimes v$ to $u_h\otimes\pi(h)^{-1}v$, with trivial action
on the second factor on the right. The twisted regular module
contains every irreducible $\alpha_g$-projective representation.
Since $T_\tau\otimes Y\in\mathscr D$ and $\mathscr D$ is closed
under simple constituents, it contains every simple object
supported on $HgH$. Every double coset in $K$ occurs in the support
of a simple object of $\mathscr D$, so $\mathscr D=\mathscr C_K$.
\end{proof}

\begin{theorem}
\label{thm:gt-subcategory}\label{lem:gt-neutral-normal-kernel}
Let $\mathscr D\subseteq\mathscr C$ be a fusion subcategory, let
$K\subseteq G$ be its support subgroup, and let the normal subgroup $N\subseteq H$ be
determined by
$F_H(\mathscr D\cap\mathscr C_H)=\Rep(H/N)$.
Then $N\subseteq K$ is normal, $N\subseteq\operatorname{core}_K(H)$,
and
$\FPdim(\mathscr D)=\frac{|K|}{|N|}$.
\end{theorem}

\begin{proof}
Let $Y:=(HtH,\sigma)$ be a simple object of $\mathscr D$, and let
$T_\tau:=F_H^{-1}(\tau)$ for $\tau\in\Rep(H)$. Taking the
degree-$t$ fiber in the relative tensor product gives
\[
 (T_\tau\otimes Y)_t\cong\tau|_{H_t}\otimes\sigma,
 \qquad
 (Y\otimes T_\tau)_t\cong
 \sigma\otimes{}^t\tau|_{H_t},
\]
where ${}^t\tau(h):=\tau(t^{-1}ht)$ for $h\in H_t$.
Indeed, one can realize $T_\tau$ as the regular bimodule
$A:=\kk^\psi[H]$ tensored with the multiplicity space of $\tau$,
with $h$ acting on this space by $\tau(h)$ on the left and trivially
on the right. Equivalently one can put the extra action
$\tau(h^{-1})$ on the right and leave the left action on $A$ alone.
The two models are identified in degree $a\in H$ by applying
$\tau(a^{-1})$ to the multiplicity space. Using the first model on
the left of $Y$ and the second on the right reduces the relative
tensor product to the unit isomorphisms for $A$. At degree $t$,
moving $h\in H_t$ from the left of $t$ to its right gives
$t^{-1}ht$, as in the second formula.
Both projective representations have multiplier $\alpha_t$.
For $\eta\in\Rep(H)$, rigidity and these fiber formulas give
\[
\begin{aligned}
 &\operatorname{Hom}_{\mathscr C}
       (T_\eta,(Y\otimes T_\tau\otimes Y^*)_H)\cong
   \operatorname{Hom}_{\mathscr C}
       (T_\eta\otimes Y,Y\otimes T_\tau)\\
 &\qquad\cong
   \operatorname{Hom}_{\kk^{\alpha_t}[H_t]}
       (\eta|_{H_t}\otimes\sigma,
        \sigma\otimes{}^t\tau|_{H_t})\cong
   \operatorname{Hom}_{H_t}
       (\eta|_{H_t},
        \sigma\otimes{}^t\tau|_{H_t}\otimes\sigma^*).
\end{aligned}
\]
The multipliers of $\sigma$ and $\sigma^*$ cancel in the last
line. Frobenius reciprocity, applied for every $\eta$, therefore
identifies the neutral representation as
\[
 F_H((Y\otimes T_\tau\otimes Y^*)_H)
 \cong\operatorname{Ind}_{H_t}^H
       (\sigma\otimes{}^t\tau|_{H_t}\otimes\sigma^*).
\]
Taking $\tau$ trivial gives
$F_H((Y\otimes Y^*)_H)
 \cong\operatorname{Ind}_{H_t}^H(\sigma\otimes\sigma^*)$.

The representation $\sigma\otimes\sigma^*$ contains the trivial
representation, represented by the identity endomorphism of
$\sigma$. Thus the last induced representation contains the
permutation representation $\kk[H/H_t]$. It belongs to
$\Rep(H/N)$, so $N$ acts trivially on $\kk[H/H_t]$ and fixes
the coset $H_t$. Hence $N\subseteq H_t$.
The inducing fiber over this coset is also fixed pointwise by $N$.
On $\sigma\otimes\sigma^*$, the action of $n\in N$ is conjugation
by $\sigma(n)$ on $\operatorname{End}_\kk(\sigma)$; it is the
identity exactly when $\sigma(n)$ is scalar.

Now take $\tau\in\Rep(H/N)$. Then $T_\tau\in\mathscr D$, so
$N$ acts trivially on the neutral part of
$Y\otimes T_\tau\otimes Y^*$. On its inducing fiber the scalar
actions of $\sigma(n)$ and $\sigma^*(n)$ cancel, leaving
$\tau(t^{-1}nt)$. Hence
\[
 \tau(t^{-1}nt)=\operatorname{id}_\tau
 \qquad(n\in N,\ \tau\in\Rep(H/N)).
\]
The common kernel of these representations is $N$, as can also
be seen from the regular representation of $H/N$. Therefore
$t^{-1}Nt\subseteq N$, and equality follows because the two
groups have the same finite order. Every double coset in $K$
supports a simple object of $\mathscr D$. Together with normality
of $N$ in $H$, this proves normality in $K$. Since $N\subseteq H$,
it also proves $N\subseteq\operatorname{core}_K(H)$.

For the dimension formula, let
$R_{\mathscr E}:=
 \sum_{Y\in\Irr(\mathscr E)}\FPdim(Y)[Y]$
be the regular element in the real Grothendieck algebra of a
fusion subcategory $\mathscr E\subseteq\C$, and let $R_H:=R_{\mathscr C_H}$.
Recall that $[Y]R_{\mathscr E}=R_{\mathscr E}[Y]
=\FPdim(Y)R_{\mathscr E}$ for $Y\in\mathscr E$, and thus
$R_{\mathscr E}^2=\FPdim(\mathscr E)R_{\mathscr E}$.
The two fiber formulas above show that $R_H[Y]=[Y]R_H$ for
every simple $Y\in\mathscr C$; the regular representation of $H$, whether
restricted directly or after conjugation, yields the same
multiple of the twisted regular representation on $H_t$.

Lemma~\ref{lem:gt-intermediate} gives
$\mathscr D\vee\mathscr C_H=\mathscr C_K$. Indeed, the join
contains $\mathscr C_H$ and has support exactly $K$.
Let $u:=R_{\mathscr D}R_H$. Then $u$ is nonzero, has nonnegative
coefficients, and satisfies
\[
 (R_{\mathscr D}+R_H)u
 =\bigl(\FPdim(\mathscr D)+|H|\bigr)u.
\]
The support of $R_{\mathscr D}+R_H$ is closed under duality and
generates $\mathscr C_K$. Thus its multiplication matrix on
$\operatorname{Gr}(\mathscr C_K)$ is irreducible. Its positive
regular eigenvector is $R_{\mathscr C_K}$, with the same
eigenvalue. Perron--Frobenius uniqueness gives
$u=cR_{\mathscr C_K}$ for some $c>0$.
To compute $c$, compare coefficients of $\one$. The multiplicity
of $\one$ in $Y\otimes Z$ is $1$ when $Z\cong Y^*$ and is
$0$ otherwise, so
\[
 c=[u:\one]
 =\sum_{Y\in\Irr(\mathscr D\cap\mathscr C_H)}\FPdim(Y)^2
 =\FPdim(\mathscr D\cap\mathscr C_H)
 =\frac{|H|}{|N|}.
\]
Taking Frobenius--Perron dimensions in
$R_{\mathscr D}R_H=cR_{\mathscr C_K}$ now gives
$\FPdim(\mathscr D)|H|
 =\frac{|H|}{|N|}|K|$,
and cancellation of $|H|$ proves the formula.
\end{proof}

We can now give a finite generator criterion.

\begin{theorem}
\label{thm:gt-generator}
Let $0\ne V\in\mathscr C$, and let
$K_V:=\langle\operatorname{supp}(V)\rangle$, $r_V:=r(K_V)$,
\[
 W_V:=F_H\left(\bigoplus_{n=0}^{r_V-1}(V^{\otimes n})_H\right),
 \qquad N_V:=\ker W_V.
\]
Then $N_V\subseteq K_V$ is normal, $N_V\subseteq H$, and
\begin{equation}\label{eq:gt-generated-dimension}
 F_H(\langle V\rangle\cap\mathscr C_H)=\Rep(H/N_V),
 \qquad
 \FPdim(\langle V\rangle)=\frac{|K_V|}{|N_V|}.
\end{equation}

Moreover, the following are equivalent:
\begin{enumerate}
\item $\langle V\rangle=\mathscr C$.
\item $K_V=G$ and $N_V=1$.
\item $K_V=G$ and $W_V|_{S_G(H)}$ is faithful.
\end{enumerate}
For a finite family with nonzero direct sum, apply the test to that sum. A family consisting entirely of zero objects generates $\Vect$.
For a simple object $X:=(HgH,\pi)$, one has $K_X=\langle H,g\rangle$.
\end{theorem}

\begin{proof}
By
Lemma~\ref{lem:gt-intermediate}, the support subgroup of $\mathscr D:=\langle V\rangle$ is precisely
the subgroup $K_V$ generated by $\operatorname{supp}(V)$. Here $H\subseteq K_V$ since any $t\in\operatorname{supp}(V)$ satisfies $tH\subseteq\operatorname{supp}(V)$, so $t^{-1}(tH)=H\subseteq K_V$.
In particular, $\mathscr D\subseteq\mathscr C_{K_V}$, so
$\rank(\mathscr D)\leq r_V$.
Lemma~\ref{lem:short-powers} shows that every simple object of
$\mathscr D$ occurs in $V^{\otimes n}$ for some
$0\leq n\leq\rank(\mathscr D)-1\leq r_V-1$.
Taking the direct summands supported on $H$, we see that the
simple constituents of $F_H^{-1}(W_V)$ are exactly the simple
objects of $\mathscr D\cap\mathscr C_H$.

By the Tannakian correspondence, 
$F_H(\mathscr D\cap\mathscr C_H)=\Rep(H/N)$ for a normal subgroup $N\subseteq H$. Its simple
objects have common kernel $N$, and every one occurs in $W_V$.
It follows that $N=\ker W_V=N_V$. Theorem~\ref{thm:gt-subcategory} now
proves normality in $K_V$ and both equalities in
\eqref{eq:gt-generated-dimension}.

Since $\FPdim(\mathscr C)=|G|$, these equalities show that
$\mathscr D=\mathscr C$ implies $K_V=G$ and $N_V=1$.
Conversely, these two conditions give
$\FPdim(\mathscr D)=\FPdim(\mathscr C)$, so
$\mathscr D=\mathscr C$. This proves the equivalence of \textup{(1)} and \textup{(2)}.

When $K_V=G$, the subgroup $N_V$ is normal in $G$ and contained
in $H$. If it is nontrivial, it contains a minimal nontrivial
normal subgroup of $G$, necessarily one contained in $S_G(H)$.
Thus $N_V=1$ if and only if $N_V\cap S_G(H)=1$. The latter
intersection is the kernel of $W_V|_{S_G(H)}$, proving
the equivalence of \textup{(2)} and \textup{(3)}.

Finally, a direct sum generates exactly the fusion subcategory
generated by its summands, and the subgroup generated by $HgH$
is $\langle H,g\rangle$.
\end{proof}

\begin{remark}
If $Y_\tau:=F_H^{-1}(\tau)$ for $\tau\in\Irr(H)$, then
$W_X\cong\bigoplus_{\tau\in\Irr(H)}
 \tau^{\oplus\sum_{n=0}^{r_X-1}[X^{\otimes n}:Y_\tau]}$.
The multiplicities use only relative tensor products specified
by $\C$ and powers of exponent at most
$r_X-1\leq\rank(\mathscr C)-1$. \qed
\end{remark}

\subsection{The intrinsic counts in group data}

Let $N_1,\ldots,N_s$ be all the minimal nontrivial normal
subgroups of $G$ contained in $H$. For
$J\subseteq\{1,\ldots,s\}$, let
$N_J:=\prod_{j\in J}N_j$, with $N_\varnothing=1$.
For a tuple of simple labels
$\mathbf X:=(X_1,\ldots,X_t)$, with $X_i:=(Hg_iH,\pi_i)$, let
$V_{\mathbf X}:=\bigoplus_{i=1}^tX_i$ and
$K_{\mathbf X}:=\langle H,g_1,\ldots,g_t\rangle$.
Using the representation $W_{V_{\mathbf X}}$ from
Theorem~\ref{thm:gt-generator}, let
\[
 \Lambda_J^{(t)}:=\left\{\mathbf X\in\Irr(\mathscr C)^t\mid
 K_{\mathbf X}=G,\quad N_J\subseteq\ker W_{V_{\mathbf X}}\right\}.
\]
Let $a_J^{(t)}:=|\Lambda_J^{(t)}|$ and
\[
 b_J^{(t)}:=\sum_{\mathbf X\in\Lambda_J^{(t)}}
 \prod_{i=1}^t[H:H_{g_i}]^2(\dim\pi_i)^2.
\]

\begin{theorem}\label{thm:gt-count}
For every integer $t\geq1$, the intrinsic counts of
Theorem~\ref{thm:intrinsic} are
\[
 \nu_t(\mathscr C)=\sum_{J\subseteq\{1,\ldots,s\}}
       (-1)^{|J|}a_J^{(t)},
 \qquad
 \Phi_t(\mathscr C)=\sum_{J\subseteq\{1,\ldots,s\}}
       (-1)^{|J|}b_J^{(t)}.
\]
Either sum is positive precisely when $t$ simple objects generate
$\mathscr C$. 

For $t=1$ these give $\nu(\mathscr C)$ and
$\Phi(\mathscr C)$ and test existence of a faithful simple generator.
\end{theorem}

\begin{proof}
Let $\mathbf X:=(X_1,\ldots,X_t)\in{\rm Irr}(\C)^t$,
and let $V_{\mathbf X}:=\bigoplus_{i=1}^tX_i$. The fusion
subcategory of $\C$ generated by $V_{\mathbf X}$ is exactly
$\langle X_1,\ldots,X_t\rangle$, and its support subgroup is
$K_{\mathbf X}:=\langle H,g_1,\ldots,g_t\rangle$.
Theorem~\ref{thm:gt-generator} therefore gives
\[
 \langle X_1,\ldots,X_t\rangle=\mathscr C
 \text{\quad if and only if \quad}
 K_{\mathbf X}=G\ \text{ and }\ \ker W_{V_{\mathbf X}}=1.
\]
If $K_{\mathbf X}\ne G$, $\mathbf X$ cannot generate
$\mathscr C$ and does not belong to any $\Lambda_J^{(t)}$.
Thus such tuples contribute zero to both sides of each claimed
formula, and it remains to consider $t$-tuples $\mathbf X$ with $K_{\mathbf X}=G$.

Let $\mathbf X$ be such a tuple, and let
$N:=\ker W_{V_{\mathbf X}}$. By
Theorem~\ref{thm:gt-generator}, $N\subseteq H$ and is
normal in $K_{\mathbf X}=G$. If $N\ne1$, finiteness allows us
to choose a minimal nontrivial normal subgroup of $G$ contained
in $N$. This subgroup is also minimal among all nontrivial
normal subgroups of $G$, since any smaller one would still be
contained in $N$. It lies in $H$ and is therefore one of
$N_1,\ldots,N_s$. 

Conversely, if $N$ contains any $N_i$, then
$N\ne1$. Thus
$N=1$ if and only if $N_i\not\subseteq N$ for every $1\leq i\leq s$.

Let $I_{\mathbf X}:=\{1\le i\le s\mid N_i\subseteq N\}$.
For any $J\subseteq\{1,\ldots,s\}$, the product
$N_J:=\prod_{j\in J}N_j$ is contained in $N$ if and only if
each factor $N_j$ is contained in $N$. Hence
$\mathbf X\in\Lambda_J^{(t)}$ if and only if $N_J\subseteq N$ if and only if $J\subseteq I_{\mathbf X}$.
This also holds for $J=\varnothing$, since
$N_\varnothing=1$. Thus the coefficient assigned to
$\mathbf X$ by inclusion--exclusion is
\[
 \sum_{J\subseteq I_{\mathbf X}}(-1)^{|J|}
 =\begin{cases}
    1,&I_{\mathbf X}=\varnothing,\\
    0,&I_{\mathbf X}\ne\varnothing.
   \end{cases}
\]
Indeed, the empty set has only its empty subset, while for a
nonempty set the binomial identity makes the sum zero. By the
preceding kernel criterion, this coefficient is exactly $1$
when $\langle \mathbf X\rangle=\mathscr C$, and $0$ otherwise.

Since all sums are finite, we may sum these coefficients over
the $t$-tuples and interchange the order of summation. The
definition of $a_J^{(t)}$ then gives
\begin{align*}
 \sum_{J\subseteq\{1,\ldots,s\}}(-1)^{|J|}a_J^{(t)}
 &=\sum_{\substack{\mathbf X\in\Irr(\mathscr C)^t\\
                    K_{\mathbf X}=G}}
       \sum_{J\subseteq I_{\mathbf X}}(-1)^{|J|}\\
 &=\#\{(X_1,\ldots,X_t)\in\Irr(\mathscr C)^t
             \mid\langle X_1,\ldots,X_t\rangle=\mathscr C\}=\nu_t(\mathscr C),
\end{align*}
as claimed.

For the weighted formula, \eqref{eq:gt-simple-dimensions}
identifies the weight used in $b_J^{(t)}$ with the intrinsic
weight of the tuple; that is,
\[
 \prod_{i=1}^t[H:H_{g_i}]^2(\dim\pi_i)^2
   =\prod_{i=1}^t\FPdim(X_i)^2>0.
\]
Multiplying the coefficient of each $t$-tuple by this weight and
interchanging the finite sums in the same way, we obtain
\begin{align*}
 \sum_{J\subseteq\{1,\ldots,s\}}(-1)^{|J|}b_J^{(t)}
 &=\sum_{\substack{\mathbf X\in\Irr(\mathscr C)^t\\
                    K_{\mathbf X}=G}}
       \left(\prod_{i=1}^t\FPdim(X_i)^2\right)
       \sum_{J\subseteq I_{\mathbf X}}(-1)^{|J|}\\
 &=\sum_{\substack{(X_1,\ldots,X_t)\in\Irr(\mathscr C)^t\\
                    \langle X_1,\ldots,X_t\rangle=\mathscr C}}
       \prod_{i=1}^t\FPdim(X_i)^2
 =\Phi_t(\mathscr C).
\end{align*}

If $s=0$, the only index set is $J=\varnothing$. In this
case every tuple with $K_{\mathbf X}=G$ has trivial neutral
kernel, since a nontrivial kernel would contain a minimal nontrivial
normal subgroup of $G$ lying in $H$, contrary to $s=0$.
Thus the same argument gives
$\nu_t(\mathscr C)=a_\varnothing^{(t)}$ and
$\Phi_t(\mathscr C)=b_\varnothing^{(t)}$.

Finally, the first sum counts the generating $t$-tuples, and the
second is the sum of their strictly positive weights. Thus
either sum is positive if and only if at least one generating
$t$-tuple exists. Taking $t=1$ gives $\nu(\mathscr C)$ and
$\Phi(\mathscr C)$ and the claimed criterion for the existence
of a faithful simple generator.
\end{proof}

\subsection{Core-free subgroups}

\begin{theorem}\label{thm:gt-core-free}
\label{thm:gt-core-free-count}
Assume $\operatorname{core}_G(H)=1$ in parts \textup{(1)} and \textup{(2)}.
\begin{enumerate}
\item
A simple object
$(HgH,\pi)$ generates $\mathscr C$ if and only if
$\langle H,g\rangle=G$. Thus existence of a faithful simple
generator is independent of the cocycles $\omega$ and $\psi$, and is
equivalent to $G$ being generated by $H$ and one element.
More generally, simple objects $X_i:=(Hg_iH,\pi_i)$, $1\leq i\leq t$,
generate $\mathscr C$ if and only if
$\langle H,g_1,\ldots,g_t\rangle=G$.
\item
For any integer $t\geq1$, if $\mu_{[H,G]}$ is the M\"obius function of
the subgroup interval $[H,G]$, then
\begin{equation*}
 \nu_t(\mathscr C)
 =\sum_{H\subseteq K\subseteq G}\mu_{[H,G]}(K,G)r(K)^t
 \end{equation*}
 and
\begin{equation*}
 \Phi_t(\mathscr C)
 =\sum_{H\subseteq K\subseteq G}\mu_{[H,G]}(K,G)|K|^t
 =\#\{(g_1,\ldots,g_t)\in G^t\mid
             \langle H,g_1,\ldots,g_t\rangle=G\}.
\end{equation*}
In particular,
\begin{equation*}
 \nu(\mathscr C)
 =\sum_{\substack{g\in R\\\langle H,g\rangle=G}}\kappa_g,\qquad
 \Phi(\mathscr C)
 =\sum_{\substack{g\in R\\\langle H,g\rangle=G}}|HgH|
   =\#\{g\in G\mid\langle H,g\rangle=G\}.
\end{equation*}
\item
For arbitrary $H$, the subgroup sums in (2) are upper bounds for
$\nu_t(\mathscr C)$ and $\Phi_t(\mathscr C)$, respectively.
\end{enumerate}
\end{theorem}

\begin{proof}
(1) A generating tuple has $K_{\mathbf X}=G$ by
Theorem~\ref{thm:gt-generator}. Conversely, if
$K_{\mathbf X}=G$, its neutral kernel is a normal subgroup of
$G$ contained in $H$, so it lies in
$\operatorname{core}_G(H)=1$. The same theorem therefore shows
that the tuple generates. Every twisted stabilizer algebra has
at least one simple module, so every double coset admits a
simple label. This also proves the claimed existence criterion
and its independence of the cocycles.

(2) Fix $\mathbf X\in\Irr(\mathscr C)^t$. Every entry is
supported on $K$ precisely when $K_{\mathbf X}\subseteq K$.
The M\"obius identity on $[H,G]$ therefore gives
\[
 \sum_{K_{\mathbf X}\subseteq K\subseteq G}\mu_{[H,G]}(K,G)
 =\begin{cases}1,&K_{\mathbf X}=G,\\0,&K_{\mathbf X}\ne G.
 \end{cases}
\]
Sum this identity over the $t$-tuples. For a fixed $K$, there are
$r(K)^t$ $t$-tuples in $\Irr(\mathscr C_K)^t$, giving the formula
for $\nu_t$. Multiplying the identity first by
$\prod_i\FPdim(X_i)^2$ gives the formula for $\Phi_t$, since
the total weight of these $t$-tuples is
\[
 \left(\sum_{X\in\Irr(\mathscr C_K)}\FPdim(X)^2\right)^t
 =\FPdim(\mathscr C_K)^t=|K|^t.
\]
The same indicator, with
$K_{\mathbf X}$ replaced by $\langle H,g_1,\ldots,g_t\rangle$,
counts the element tuples in $G^t$; exactly $|K|^t$ of them
have every entry in $K$. This proves the second interpretation
of $\Phi_t$.

For $t=1$, whether $\langle H,g\rangle=G$ depends only on
$HgH$. Summing \eqref{eq:gt-simple-dimensions} over the eligible
double cosets gives the remaining formulas.

(3) Without the core-free hypothesis, the same sums still count
all $t$-tuples with $K_{\mathbf X}=G$, with their positive weights
in the weighted case. Every generating $t$-tuple has full support,
so restricting to those with trivial neutral kernel can only
decrease the two counts. This proves the upper bounds.
\end{proof}

Below $k(L)$ denotes the number of conjugacy classes of a finite group $L$.

\begin{corollary}\label{cor:gt-maximal-core-free}
If $H$ is a core-free maximal proper subgroup of $G$, every
simple object outside $\mathscr C_H$ is a faithful tensor
generator, $\nu(\mathscr C)=\rank(\mathscr C)-k(H)$,
and $\Phi(\mathscr C)=|G|-|H|$.
\end{corollary}

\begin{proof}
Maximality gives $\langle H,g\rangle=G$ exactly when $g\notin H$.
The neutral category has $k(H)$ simple objects and
Frobenius--Perron dimension $|H|$.
\end{proof}

\subsection{Normal subgroups and trivial cocycles}

\begin{corollary}\label{cor:gt-normal}
Suppose $H\subseteq G$ is normal, let $X:=(gH,\pi)$ be simple, and
let $m$ be the order of $gH$ in $G/H$. Then $\langle X\rangle=\C$ if and only if $G/H=\langle gH\rangle$ and
$F_H(X^{\otimes m})$ is a faithful representation of $H$.
If $\omega=\psi=1$, this representation is
$\pi\otimes{}^g\pi\otimes\cdots\otimes{}^{g^{m-1}}\pi$,
where ${}^g\pi(h):=\pi(g^{-1}hg)$.
\end{corollary}

\begin{proof}
Normality of $H$ gives a grading of $\mathscr C$ by $G/H$, with
neutral component $\mathscr C_H$. The simple object $X$ has
degree $gH$, so its $n$th tensor power has degree $(gH)^n$.
It is neutral exactly when $m\mid n$.
Every simple object of $\langle X\rangle$ occurs in a
nonnegative tensor power of $X$, by Lemma~\ref{lem:short-powers}.
Thus every neutral simple in $\langle X\rangle$ occurs in a
power of $X^{\otimes m}$, and
$\langle X\rangle\cap\mathscr C_H
 =\langle X^{\otimes m}\rangle$.
Let $R:=F_H(X^{\otimes m})$. The common kernel of the
representations in this neutral subcategory is $\ker R$;
it is contained in $\ker R$ since $R$ belongs to the
subcategory, and the reverse inclusion holds since an
element acting trivially on $R$ acts trivially on its tensor
powers, duals, and constituents. The Tannakian correspondence
therefore identifies the neutral subcategory with
$\Rep(H/\ker R)$. The support subgroup is $\langle H,g\rangle$,
so Theorem~\ref{thm:gt-generator} proves the criterion.

For trivial cocycles, the degree-$ab$ fiber of a relative tensor
product gives
\[
 (aH,\rho)\otimes(bH,\sigma)
 \cong(abH,\rho\otimes{}^a\sigma).
\]
Iterating, the degree-$g^n$ fiber of $X^{\otimes n}$ affords
$\bigotimes_{i=0}^{n-1}{}^{g^i}\pi$. When $n=m$, we have
$g^m\in H$. Right multiplication by $g^{-m}$ identifies this
fiber with the degree-$1$ fiber and intertwines the ordinary
$H$-actions. This gives the stated representation of $H$.
\end{proof}

\begin{lemma}[Relative Gasch\"utz criterion]
\label{lem:relative-gaschutz}
Let $H\subseteq G$ be normal. There exists $\pi\in\Irr(H)$ with
$\operatorname{core}_G(\ker\pi)=1$ if and only if $S_G(H)$ is
normally cyclic in $G$ (see \S\ref{sec:preliminaries}).
\end{lemma}

\begin{proof}
Since $H$ is normal in $G$, the relative socle is
$S_G(H)=\Soc(G)\cap H$. Since $\kk$ is algebraically
closed and $p\nmid|A(G)\cap H|\mid|H|$, it follows from \cite[Theorem~2.23, \textup{(1)}$\Leftrightarrow$\textup{(7)}]{Steinberg}
(with $N=H$ and with the number of irreducible constituents equal
to $1$) that  
$S_G(H)$ is normally cyclic in $G$ if and only if there exists
an irreducible $G$-representation whose restriction to $H$ is
faithful. We relate this last condition to the kernels of the
irreducible representations of $H$.

Let $U$ be any irreducible $G$-representation. Then $U|_H$ is
semisimple, since $p\nmid|H|$. Choose an irreducible constituent $\pi$ of $U|_H$.
By normality of $H$,
\[
 {}^g\pi(h):=\pi(g^{-1}hg)\qquad(g\in G,\ h\in H)
\]
is an irreducible representation of $H$. The action of $g$ on $U$
sends its $\pi$-isotypic component to its ${}^g\pi$-isotypic
component.
The sum of the isotypic components belonging to the $G$-orbit
of $\pi$ is therefore a nonzero $G$-submodule of $U$.
Irreducibility of $U$ implies that this sum is all of $U$.
Thus the distinct irreducible constituents of $U|_H$ are exactly
the conjugates of $\pi$. Their multiplicities are equal, since
translation by $g$ is a linear isomorphism between the corresponding
isotypic components and all these conjugate representations have
the same dimension. If $\pi_1,\ldots,\pi_r$ are the distinct
conjugates, then for some positive integer $e$,
$U|_H\cong\bigoplus_{i=1}^r\pi_i^{\oplus e}$.
The kernel of a direct sum is the intersection of the kernels of
its summands, and repeating a summand does not change that
intersection. Since $\ker({}^g\pi)=g(\ker\pi)g^{-1}$, we obtain
$\ker(U|_H)
 =\bigcap_{i=1}^r\ker\pi_i
 =\bigcap_{g\in G}g(\ker\pi)g^{-1}
 =\operatorname{core}_G(\ker\pi)$.

Suppose now that $S_G(H)$ is normally cyclic in $G$.
Steinberg's theorem supplies an irreducible $G$-representation
$U$ such that $U|_H$ is faithful. Choose any irreducible
constituent $\pi$ of $U|_H$. The kernel identity just proved
gives $\operatorname{core}_G(\ker\pi)=1$.

Conversely, suppose that $\pi\in\Irr(H)$ satisfies
$\operatorname{core}_G(\ker\pi)=1$.
The induced representation $\operatorname{Ind}_H^G\pi$ is
nonzero and finite dimensional, so it has an irreducible quotient
$U$. The quotient map and Frobenius reciprocity give
$0\ne\operatorname{Hom}_G(\operatorname{Ind}_H^G\pi,U)
 \cong\operatorname{Hom}_H(\pi,U|_H)$.
A nonzero $H$-homomorphism from the irreducible representation
$\pi$ is injective. Since $U|_H$ is semisimple, its image is a
direct summand, so $\pi$ is an irreducible constituent of
$U|_H$. Applying the same kernel identity yields
$\ker(U|_H)=\operatorname{core}_G(\ker\pi)=1$.
Thus $U$ is an irreducible $G$-representation whose restriction
to $H$ is faithful, and Steinberg's theorem implies that
$S_G(H)\subseteq G$ is normally cyclic.
\end{proof}

\begin{theorem}[The normal-subgroup criterion]
\label{thm:gt-normal-gaschutz}
Let $H\subseteq G$ be normal, let $m:=[G:H]$, and let
$\mathscr C:=\mathscr C(G,1,H,1)$. A simple object
$X:=(gH,\pi)$ generates $\mathscr C$ if and only if
\[
 \langle gH\rangle=G/H,\qquad
 \operatorname{core}_G(\ker\pi)=1,\qquad
 Z(H)\subseteq Z(G),\qquad
 \gcd(m,|Z(H)|)=1.
\]
Thus $\mathscr C$ has a faithful simple tensor generator if and
only if $G/H$ is cyclic, $S_G(H)$ is normally cyclic in $G$,
$Z(H)\subseteq Z(G)$, and $\gcd(m,|Z(H)|)=1$.
\end{theorem}

\begin{proof}
If $gH$ does not generate $G/H$, the support of $X$ does not
generate $G$, so $X$ cannot generate $\mathscr C$.
Assume henceforth that $gH$ generates $G/H$, and let
\[
 \pi_i(h):=\pi(g^{-i}hg^i),\qquad
 R_\pi:=\bigotimes_{i=0}^{m-1}\pi_i,\qquad
 K_\pi:=\bigcap_{i=0}^{m-1}\ker\pi_i.
\]
Every element of $G$ has the form $g^ih$ with $0\leq i<m$
and $h\in H$. Since $\ker\pi$ is normal in $H$, it follows that
$K_\pi=\operatorname{core}_G(\ker\pi)$.
By Corollary~\ref{cor:gt-normal}, $X$ generates exactly when
$R_\pi$ is faithful.

Let $P_\pi\subseteq H$ consist of those elements $h$ for which
every $\pi_i(h)$ is scalar. This is a subgroup, and
$K_\pi\subseteq\ker R_\pi$.
For $h\in P_\pi$ and $a\in H$, every $\pi_i$ kills the
commutator $hah^{-1}a^{-1}$, so
$[P_\pi,H]\subseteq K_\pi$. On the other hand, Schur's lemma
gives $Z(H)\subseteq P_\pi$, since every $\pi_i$ is irreducible.
Thus if 
$K_\pi=1$ then $P_\pi=Z(H)$.

Suppose first that $R_\pi$ is faithful. Then $K_\pi=1$.
Let $\lambda:Z(H)\to\kk^\times$ be the central character of
$\pi$. The restriction of $R_\pi$ to $Z(H)$ acts by the scalar
character
\[
 \Lambda(z):=\prod_{i=0}^{m-1}\lambda(g^{-i}zg^i).
\]
Faithfulness of $R_\pi$ implies injectivity of $\Lambda$.
Moreover,
\[
 \Lambda(g^{-1}zg)
 =\prod_{i=1}^{m}\lambda(g^{-i}zg^i)
 =\Lambda(z),
\]
since $g^m\in H$ centralizes $Z(H)$. Injectivity now gives
$g^{-1}zg=z$. Since $H$ already centralizes $Z(H)$ and
$G=\langle H,g\rangle$, we obtain $Z(H)\subseteq Z(G)$.
Therefore $\Lambda=\lambda^m$.
The injective character $\Lambda$ embeds $Z(H)$ into a finite
subgroup of $\kk^\times$, so $Z(H)$ is cyclic. Also $\lambda$
is faithful, and the map $z\mapsto z^m$ on $Z(H)$ must be
injective. For a finite cyclic group this is equivalent to
$\gcd(m,|Z(H)|)=1$.

Conversely, suppose $K_\pi=1$, $Z(H)\subseteq Z(G)$, and
$\gcd(m,|Z(H)|)=1$. All $\pi_i$ have the same central
character $\lambda$, so
$\ker\lambda=Z(H)\cap K_\pi=1$.
Thus $Z(H)$ is cyclic and $\lambda^m$ is faithful.
If $h\in\ker R_\pi$, then
$\bigotimes_i\pi_i(h)$ is the identity. Each matrix
$\pi_i(h)$ must be scalar, since conjugation by the tensor product
is trivial on the endomorphisms of the $i$th tensor factor, so
$\pi_i(h)$ commutes with every endomorphism of that factor.
Hence $h\in P_\pi=Z(H)$. On this subgroup, $R_\pi$ acts by
$\lambda^m$, whose kernel is trivial. Thus $R_\pi$ is faithful.

The criterion for a fixed simple object is now proved. For
existence, choose $gH$ generating $G/H$ and apply
Lemma~\ref{lem:relative-gaschutz}; it supplies an irreducible
$\pi$ with $K_\pi=1$ exactly when $S_G(H)$ is normally cyclic
in $G$. The other conditions do not depend on $\pi$, giving
the final claim.
\end{proof}

\begin{corollary}
\label{cor:gt-socle-grading}
For normal $H\subseteq G$ and $\mathscr C:=\mathscr C(G,1,H,1)$,
we have
$U(\mathscr C)\cong\widehat{Z(H)}\rtimes(G/H)$,
where the action on central characters is induced by conjugation.

Moreover, the following are equivalent:
\begin{enumerate}
\item $\mathscr C$ has a faithful simple tensor generator.
\item $S_G(H)$ is normally cyclic in $G$ and $U(\mathscr C)$ is cyclic.
\item $\Soc(G)$ is normally cyclic in $G$ and $U(\mathscr C)$ is cyclic.
\end{enumerate}
\end{corollary}

\begin{proof}
In characteristic $0$, the split extension giving the universal
grading is described in \cite[Proposition~6.3]{GelakiNaidu}.
We identify its kernel canonically with the character group
of $Z(H)$ and compute the action under our standing characteristic
assumption.
For $Y:=(gH,\pi)$, the neutral object $Y\otimes Y^*$
corresponds to $\pi\otimes\pi^*$.
An element $h\in H$ acts trivially on all these representations
exactly when every irreducible representation of $H$ sends $h$
to a scalar matrix. This condition is equivalent to $h\in Z(H)$;
one implication is Schur's lemma, and for the other, every
commutator $hah^{-1}a^{-1}$ is then killed by every irreducible
representation, hence by the faithful regular representation.
The Tannakian correspondence therefore gives
$\mathscr C_{\rm ad}=\Rep(H/Z(H))\subseteq\mathscr C_H$.

Give $(gH,\pi)$ degree $(\lambda_\pi,gH)$, where
$\lambda_\pi\in\widehat{Z(H)}$ is its central character.
This degree is independent of the chosen representative of
$gH$, since inner automorphisms of $H$ act trivially on $Z(H)$.
Every central character $\lambda$ occurs, since the nonzero
representation $\operatorname{Ind}_{Z(H)}^H\lambda$ is
semisimple and $Z(H)$ acts on all of it through $\lambda$.
Thus every pair $(\lambda,gH)$ occurs as a degree.
The tensor product formula in Corollary~\ref{cor:gt-normal}
gives the multiplication
\[
 (\lambda,aH)(\mu,bH)
   =(\lambda\,{}^a\mu,abH),\qquad
 {}^a\mu(z):=\mu(a^{-1}za).
\]
The neutral component is exactly $\Rep(H/Z(H))=\mathscr C_{\rm ad}$.
Hence this faithful grading is the universal grading, proving
the formula for $U(\mathscr C)$.

A finite semidirect product is cyclic if and only if its two
factors are cyclic of coprime orders and the action is trivial.
Here $|\widehat{Z(H)}|=|Z(H)|$, and characters separate elements
of $Z(H)$ since $p\nmid|H|$. Thus cyclicity of $U(\mathscr C)$
implies that $G/H$ is cyclic, $Z(H)\subseteq Z(G)$, and
$\gcd([G:H],|Z(H)|)=1$. Together with normal cyclicity of
$S_G(H)$, these are the existence conditions in
Theorem~\ref{thm:gt-normal-gaschutz}; this proves
that \textup{(2)} implies \textup{(1)}.

Conversely, a faithful simple generator makes $U(\mathscr C)$
cyclic by Proposition~\ref{prop:grading-obstruction}, and
Theorem~\ref{thm:gt-normal-gaschutz} gives normal cyclicity of
$S_G(H)$.
Thus \textup{(1)} and \textup{(2)} are equivalent.

It remains to compare the two socles, assuming $U(\mathscr C)$
cyclic. For a prime $\ell$, let $A_\ell\subseteq A(G)$ be the Sylow
$\ell$-subgroup and let $B_\ell:=A_\ell\cap H$.
The group $A_\ell$ is a semisimple $\mathbb F_\ell[G]$-module,
and its quotient by $B_\ell$ embeds in $G/H$.
Since this quotient is both elementary abelian and cyclic,
it is zero or one-dimensional. Its $G$-action is trivial,
because conjugation acts trivially on the cyclic quotient $G/H$.

If $A_\ell/B_\ell\ne0$, then $\ell\mid[G:H]$ and therefore
$\ell\nmid|Z(H)|$. Thus $B_\ell$ has no trivial simple
constituent, since a trivial submodule would be a subgroup of
$Z(G)\cap H\subseteq Z(H)$ of order $\ell$.
Semisimplicity gives
$A_\ell\cong B_\ell\oplus\mathbb F_\ell$ in this case.
Adding this one copy of a previously absent simple module
preserves cyclicity. Explicitly, if $b$ generates $B_\ell$
and $I$ is the augmentation ideal of $\mathbb F_\ell[G]$,
then $IB_\ell=B_\ell$, since $B_\ell/IB_\ell$ is a trivial
quotient. Thus $I b=B_\ell$, so $(b,1)$ generates
$B_\ell\oplus\mathbb F_\ell$.

Conversely, a submodule of a cyclic semisimple module is cyclic,
since an equivariant projection sends a generator to a generator
of the submodule.
We conclude, also in the zero-quotient case, that $A_\ell$ is
cyclic precisely when $B_\ell$ is cyclic.

Combining the Sylow subgroups, using the integer projections
onto them, shows that $A(G)$ is cyclic as a $\mathbb Z[G]$-module
exactly when $A(G)\cap H$ is cyclic. By
\cite[Proposition~2.8]{Steinberg}, these two conditions are
equivalent to normal cyclicity of $\Soc(G)$ and $S_G(H)$,
respectively. This proves the equivalence of \textup{(2)} and \textup{(3)}.
\end{proof}

\begin{corollary}\label{cor:gt-normal-count}
Let $H\subseteq G$ be normal and
$\mathscr C:=\mathscr C(G,1,H,1)$.
If $G/H$ is noncyclic, $Z(H)\nsubseteq Z(G)$, or
$\gcd([G:H],|Z(H)|)\ne1$, then
$\nu(\mathscr C)=\Phi(\mathscr C)=0$.
Otherwise, with $m:=[G:H]$ and the subgroups $N_J$ above, we have
$$
 \nu(\mathscr C)
 =\varphi(m)\sum_{J\subseteq\{1,\ldots,s\}}
       (-1)^{|J|}k(H/N_J),\qquad
 \Phi(\mathscr C)
 =\varphi(m)\sum_{J\subseteq\{1,\ldots,s\}}
       (-1)^{|J|}|H/N_J|.
$$
\end{corollary}

\begin{proof}
The zero cases follow from Theorem~\ref{thm:gt-normal-gaschutz}.
Assume its quotient and center conditions hold. The faithful
simple labels are precisely $(gH,\pi)$ with $gH$ generating
$G/H$ and $\operatorname{core}_G(\ker\pi)=1$.
There are $\varphi(m)$ choices for $gH$, independently of $\pi$.

The core of $\ker\pi$ is a normal subgroup of $G$ contained
in $H$. It is nontrivial exactly when it contains one of
$N_1,\ldots,N_s$. Since each $N_i$ is normal in $G$,
\[
 N_i\subseteq\operatorname{core}_G(\ker\pi)
 \text{\quad if and only if \quad} N_i\subseteq\ker\pi.
\]
For an index set $J$, all the conditions on the right hold
exactly when $N_J\subseteq\ker\pi$. Such irreducibles are
precisely the irreducible representations inflated from
$H/N_J$. Their number is $k(H/N_J)$, and their squared
dimensions sum to $|H/N_J|$ by the decomposition of its
semisimple regular representation. Inclusion--exclusion
therefore gives the two alternating sums in the statement.
Finally, normality of $H$ implies
$\FPdim(gH,\pi)=\dim\pi$, so these squared dimensions are
exactly the weights defining $\Phi$. Multiplication by
$\varphi(m)$ accounts for the generating cosets and completes
both formulas, including the empty-index-set case.
\end{proof}

\subsection{Symmetric fusion categories and pointed categories}
\label{sec:symmetric}

\begin{corollary}[Group representations and Gasch\"utz's theorem]
\label{cor:rep-generators}\label{thm:gaschutz}
Let $G$ be a finite group, and assume $p\nmid|G|$. The following hold:
\begin{enumerate}
\item
For a nonzero representation $\rho:G\to\operatorname{GL}(V)$,
$\langle V\rangle=\Rep(G/\ker\rho)\subseteq \Rep(G)$.
\item
A simple object generates $\Rep(G)$ precisely when it is
a faithful irreducible representation. Such an object exists
if and only if $\Soc(G)$ is normally cyclic in $G$.
\item
If $\mu_G$ is the M\"obius function of the normal subgroup lattice of $G$,
then for every integer $t\geq1$,
\[
 \nu_t(\Rep(G))=\sum_{N\trianglelefteq G}\mu_G(1,N)k(G/N)^t,
 \qquad
 \Phi_t(\Rep(G))=\sum_{N\trianglelefteq G}\mu_G(1,N)|G/N|^t.
\]
\end{enumerate}
\end{corollary}

\begin{proof}
(1) Since $p\nmid|G|$, the category $\Rep(G)$ is semisimple.
Take $H=G$ and $\omega=\psi=1$ in
Theorem~\ref{thm:gt-generator}. The neutral component is then the
whole category $\mathscr C(G,1,G,1)$, and the equivalence $F_G$
identifies it with $\Rep(G)$. For a nonzero representation $V$,
the support subgroup in this presentation is $K_V=G$. Thus the
rank bound and the representation used in that theorem become
\[
 r_V=\rank\Rep(G)=k(G),\qquad
 W_V\cong\bigoplus_{n=0}^{r_V-1}V^{\otimes n}.
\]
Let $N:=\ker\rho$. Every element of $N$ acts trivially on every
tensor power of $V$, including $V^{\otimes0}=\one$, so
$N\subseteq\ker W_V$. If $G\ne1$, then $k(G)\geq2$ and $V$
is a direct summand of $W_V$. Thus $\ker W_V\subseteq N$, and
$N_V=\ker W_V=N$. The first equality in
\eqref{eq:gt-generated-dimension} therefore gives
$\langle V\rangle=\Rep(G/N)$ under the identification by $F_G$.
For $G=1$, any nonzero $V$ is a direct sum of copies of $\one$,
so the claim is immediate.

(2) By \textup{(1)}, a simple object of $\Rep(G)$ generates precisely when its kernel
$N$ is trivial.
To obtain the existence criterion, apply
Lemma~\ref{lem:relative-gaschutz} with $H=G$. Then
$S_G(G)=\Soc(G)$, and
$\operatorname{core}_G(\ker\pi)=\ker\pi$ since the kernel of a
representation of $G$ is normal. Thus that lemma says exactly that
there is a faithful irreducible representation if and only if
$\Soc(G)$ is normally cyclic in $G$. This is the Gasch\"utz
criterion \cite[Corollary~2.26]{Steinberg}.

(3) Let $\boldsymbol\pi:=(\pi_1,\ldots,\pi_t)\in\Irr(G)^t$ and
let $K_{\boldsymbol\pi}:=\bigcap_{i=1}^t\ker\pi_i$. The kernel of
$\bigoplus_{i=1}^t\pi_i$ is $K_{\boldsymbol\pi}$, so
\textup{(1)} shows that $\boldsymbol\pi$ generates $\Rep(G)$ exactly when
$K_{\boldsymbol\pi}=1$. On the normal subgroup lattice, ordered by
inclusion, the M\"obius identity with lower endpoint $1$ is
\[
 \sum_{\substack{N\trianglelefteq G\\N\subseteq K}}
       \mu_G(1,N)
 =\begin{cases}1,&K=1,\\0,&K\ne1,\end{cases}
 \qquad K\trianglelefteq G.
\]
Thus, taking $K=K_{\boldsymbol\pi}$ gives the indicator that
$\boldsymbol\pi$ generates. Sum this identity over all $t$-tuples and
interchange the finite sums. For a fixed $N\trianglelefteq G$,
the condition $N\subseteq K_{\boldsymbol\pi}$ means that every
$\pi_i$ is inflated from an irreducible representation of $G/N$.
There are therefore $k(G/N)^t$ such tuples, which gives the
formula for $\nu_t$.

For the weighted count, multiply the same indicator by
$\prod_{i=1}^t\FPdim(\pi_i)^2$ before summing and use $\FPdim(\pi_i)=\dim_{\kk}\pi_i$.
Since $p\nmid|G/N|$ and $\kk$ is algebraically closed, the
semisimple regular representation of $G/N$ decomposes with each
irreducible $\sigma$ occurring $\dim_{\kk}\sigma$ times. Thus
\[
 \sum_{\sigma\in\Irr(G/N)}(\dim_{\kk}\sigma)^2=|G/N|,
\]
so the total weight of the
$t$-tuples trivial on $N$ is
\[
 \left(\sum_{\sigma\in\Irr(G/N)}
                 (\dim_{\kk}\sigma)^2\right)^t=|G/N|^t.
\]
Interchanging the finite sums now gives the stated formula for
$\Phi_t$.
\end{proof}

\begin{corollary}
\label{thm:symmetric}
Let $\mathscr C$ be a symmetric fusion category over $\kk$ with characteristic
$0$. There is a pair $(G,z)$, unique up to isomorphism, with
$G$ finite, $z\in Z(G)$, $z^2=1$, and
$\mathscr C\simeq\Rep(G,z)$ as symmetric tensor categories.
For the object corresponding to $\rho:G\to\operatorname{GL}(V)$,
$\langle V\rangle\simeq\Rep(G/\ker\rho,\bar z)$.
In particular, $\mathscr C$ has a faithful simple generator
if and only if $\Soc(G)$ is normally cyclic in $G$.
The intrinsic counts are those of $\Rep(G)$ from Corollary \ref{cor:rep-generators}.
\end{corollary}

\begin{proof}
Deligne's theorem gives the presentation and uniqueness
\cite[Corollary~9.9.25 and Theorem~9.9.26]{EGNO}.
The categories $\Rep(G,z)$ and $\Rep(G)$ have the same objects,
tensor products, and duals; $z$ modifies only the symmetry.
For $V\ne0$, Corollary~\ref{cor:rep-generators} therefore
identifies the underlying tensor subcategory generated by $V$
with $\Rep(G/\ker\rho)$. The induced symmetry is determined
by the image $\bar z$ of $z$, giving
$\Rep(G/\ker\rho,\bar z)$ as a symmetric category.
If $V=0$, then $\ker\rho=G$ and both sides are $\Vect$, so
the same conclusion holds.
The existence criterion and both intrinsic counts now follow
from Corollary~\ref{cor:rep-generators}, since generation and
Frobenius--Perron dimensions are unchanged by the symmetry.
\end{proof}

\begin{remark}[Symmetric fusion categories in characteristic $p>0$]
The symmetric rank-three classification
\cite[Theorems~5.1 and~5.2]{Czenky} gives the following possibilities.
\begin{itemize}
\item $\Vect(\mathbb{Z}/3\mathbb{Z})$ with its usual symmetry occurs
in every characteristic $p>0$. Each of its two nontrivial simple
objects is a tensor generator.
\item $\Rep(S_3)$ occurs for $p>3$. Its $2$-dimensional simple
object is its unique faithful simple generator.
\item $\Vect(\mathbb{Z}/3\mathbb{Z})^{\mathbb{Z}/2\mathbb{Z}}$, for
the inversion action, occurs for $p=3$. Its $2$-dimensional simple
object is its unique faithful simple generator.
\item $\Ver_7^+$ occurs for $p=7$. Both $L_3$ and $L_5$ are
faithful simple generators, since
$L_3^{\otimes2}\cong\one\oplus L_3\oplus L_5$ and $L_5^{\otimes2}\cong\one\oplus L_3$.
\end{itemize}
In the two
nonpointed integral cases, the $2$-dimensional simple $V$ satisfies
$V^{\otimes2}\cong\one\oplus\varepsilon\oplus V$, where
$\varepsilon$ is the nontrivial invertible simple.  
The equivariantization also has the group-theoretical
presentation $\mathscr C(S_3,1,\mathbb{Z}/2\mathbb{Z},1)$, where $\mathbb{Z}/2\mathbb{Z}$ is generated by
a transposition. Corollary~\ref{cor:gt-maximal-core-free} gives its
unique faithful simple and exhibits a case with $p\mid|G|$ but
$p\nmid|H|$.

Finally, if $p\geq5$ and $\C$ is a symmetric fusion category
that is not super-Tannakian, then \cite[Theorem~3.1]{Czenky} gives
$\rank(\C)\geq\frac{p-1}{2}$.
Equality is attained by $\Ver_p^+$. Therefore at fixed rank $r$, such examples
can occur only in characteristics $p\leq2r+1$. \qed
\end{remark}

\begin{corollary}
\label{cor:pointed-generators}
In any characteristic $p\ge 0$, the following hold:
\begin{enumerate}
\item
For a nonzero object
$V\in\Vect(G,\omega)$ with support $S\subseteq G$, we have
\[
 \langle V\rangle=\Vect(\langle S\rangle,\omega|_{\langle S\rangle}).
\]
A simple object labeled by $g$ generates if and only if
$G=\langle g\rangle$. Thus a pointed fusion category has a
faithful simple generator exactly when its group of simple
objects is cyclic. 
\item
Both $\nu$ and $\Phi$ are zero for noncyclic
$G$, and equal $\varphi(|G|)$ for cyclic $G$.
More generally,
\[
 \nu_t(\Vect(G,\omega))=\Phi_t(\Vect(G,\omega))
 =\#\{(g_1,\ldots,g_t)\in G^t\mid\langle g_1,\ldots,g_t\rangle=G\}.
\]
\end{enumerate}
\end{corollary}

\begin{proof}
Take $H=1$ in Theorem~\ref{thm:gt-generator}. Then
$\mathscr C(G,\omega,1,1)=\Vect(G,\omega)$, the support
subgroup is $\langle S\rangle$, and the neutral kernel is
trivial. Equivalently, tensor products and duals of simples
correspond to products and inverses of their labels in $G$.
Thus the simple objects of $\langle V\rangle$ are exactly
those labeled by $\langle S\rangle$, with the restricted
associator. This proves \textup{(1)}.

Every simple object has Frobenius--Perron dimension $1$, so
the weighted and unweighted counts agree. A tuple generates
exactly when its labels generate $G$, proving the general
formula in \textup{(2)}. For one label, this is possible only
when $G$ is cyclic, and then there are $\varphi(|G|)$ choices.
\end{proof}

\begin{example}
\label{ex:s3-zero}
Assume $p\ne2,3$.
Let $V$ be the $2$-dimensional irreducible representation of $S_3$.
The fusion rule is
$V\otimes V\cong\one\oplus\varepsilon\oplus V$,
where $\varepsilon$ is the sign representation.
Thus $V$ is the unique faithful simple generator of $\Rep(S_3)$,
with $\nu=1$ and $\Phi=4$. This also shows that existence of a
faithful simple generator is not invariant under categorical
Morita equivalence, since $\Vect(S_3)$ has none. \qed
\end{example}

\begin{example}
\label{ex:gt-s4-a4}
Assume $p=0$, and let
$\mathscr C:=\mathscr C(S_4,1,A_4,1)$.
Let $t:=(12)$, let $\chi$ generate the character group of
$A_4/V_4\cong \mathbb{Z}/3\mathbb{Z}$, and let $V$ be the $3$-dimensional
standard representation of $A_4$.
The two coset components each have simple dimensions $1,1,1,3$.
Conjugation by $t$ fixes $V$ and interchanges $\chi$ and $\chi^2$.
For $X:=(tA_4,V)$, the character of $V$ has values
$(3,-1,0,0)$ on the identity, the double transpositions, and
the two classes of $3$-cycles in $A_4$. Its square has values
$(9,1,0,0)$, which are also the values of
$\one+\chi+\chi^2+2V$. Since ${}^tV\cong V$, we obtain
\[
 X^{\otimes2}\cong V\otimes{}^tV
 \cong\one\oplus\chi\oplus\chi^2\oplus V^{\oplus2}.
\]
Thus $\langle X\rangle=\C$ by Corollary~\ref{cor:gt-normal}.
The other $3$-dimensional simple is neutral, and the remaining
simples are invertible. Hence $X$ is the unique faithful simple,
and
\[
 \rank(\mathscr C)=8,\qquad\FPdim(\mathscr C)=24,
 \qquad\nu(\mathscr C)=1,\qquad\Phi(\mathscr C)=9.
\]
The invertible objects form $\mathbb{Z}/3\mathbb{Z}\rtimes \mathbb{Z}/2\mathbb{Z}\cong S_3$, with
the second factor inverting the first. This group is nonabelian,
so $\mathscr C$ admits no braiding. \qed
\end{example}

\begin{example}
\label{ex:gt-relative-socle}\label{ex:cyclic-not-sufficient}
Assume $p=0$. Let
$A:=\mathbb{Z}/3\mathbb{Z}\times \mathbb{Z}/3\mathbb{Z}$, written additively, and let
\[
 H:=A\rtimes\langle s\rangle,\qquad
 s(a,b)s^{-1}:=(-a,-b).
\]
Here $s$ has order two.
Let $t$ have order two, interchange the two coordinates of $A$,
and commute with $s$. Let
$G:=H\rtimes\langle t\rangle$ and
$\mathscr C:=\mathscr C(G,1,H,1)$.
The center of $H$ is trivial, and $\Soc(H)=A$.
The $H$-conjugates of $(a,b)$ are $(a,b)$ and $(-a,-b)$,
so $\Soc(H)$ is not normally cyclic in $H$.
Thus $\Rep(H)$ has no faithful simple generator, although
$U(\Rep(H))\cong\widehat{Z(H)}=1$.

Let $\zeta\in\kk$ be a primitive cube root of unity, let
$\chi_1(a,b):=\zeta^a$, $\chi_2(a,b):=\zeta^b$, and let
$\pi_i:=\operatorname{Ind}_A^H\chi_i$.
Each $\pi_i$ is irreducible of dimension $2$; its two distinct
$A$-weights are interchanged by $s$.
Their kernels are the respective coordinate subgroups of $A$,
which are interchanged by $t$. Hence
$\operatorname{core}_G(\ker\pi_i)=1$.
Since $Z(H)=1$, Theorem~\ref{thm:gt-normal-gaschutz} shows that
$(tH,\pi_1)$ and $(tH,\pi_2)$ are faithful simple generators.

The minimal nontrivial normal subgroups of $G$ contained in $H$
are the diagonal and antidiagonal lines $N_+,N_-\subset A$.
The irreducible representations of $H$ consist of the two
characters inflated from $H/A$ and the four $2$-dimensional
representations indexed by the inverse pairs of nontrivial
characters of $A$. Thus $k(H)=2+(9-1)/2=6$.
Also $H/N_\pm\cong S_3$ and
$H/(N_+N_-)\cong \mathbb{Z}/2\mathbb{Z}$.
Corollary~\ref{cor:gt-normal-count} gives
\[
 \nu(\mathscr C)=6-3-3+2=2,\qquad
 \Phi(\mathscr C)=18-6-6+2=8.
\]
Here $\rank(\mathscr C)=12$, $\FPdim(\mathscr C)=36$, and
$S_G(H)=A$ is normally generated in $G$ by $(1,0)$.
This distinguishes normal generation in $G$ from normal
generation in $H$. \qed
\end{example}

\begin{example}
\label{ex:gt-cocycle-dependence}
Assume $p\ne2$. Let
$G:=\mathbb F_2^3$, written additively,
$H:=\{(0,a,b)\mid a,b\in\mathbb F_2\}$, and $g:=(1,0,0)$.
Let
\[
 \omega(x,y,z):=(-1)^{x_1y_2z_3},\qquad\psi=1.
\]
Trilinearity gives the normalized $3$-cocycle identity, and
$\omega|_{H^3}=1$.
The stabilizer multiplier on $g+H$, with the convention of
\cite[Section~5.1]{GelakiNaidu}, is
\[
 \alpha_g(h,k):=(-1)^{k_2h_3}.
\]
Indeed, the numerator factors in that formula have first
argument in $H$ and equal $1$, whereas its denominator is
$\omega(h+k+g,k,h)=(-1)^{k_2h_3}$.
The corresponding twisted group algebra has generators $u,v$
with $u^2=v^2=1$ and $uv=-vu$, and is
$\operatorname{M}_2(\kk)$; take
\[
 u:=\begin{pmatrix}1&0\\0&-1\end{pmatrix},\qquad
 v:=\begin{pmatrix}0&1\\1&0\end{pmatrix}.
\]
Thus $\mathscr C(G,\omega,H,1)$ has four invertible neutral
simples and a unique simple $X$ of dimension $2$ in the other
component. Duality fixes $X$, and $\chi\otimes X\cong X$ for
every $\chi\in\widehat H$, since each is a simple object in
the same nonneutral component. Rigidity gives
\[
 \dim\operatorname{Hom}(\chi,X\otimes X)
 =\dim\operatorname{Hom}(\chi\otimes X,X)=1.
\]
The four invertible objects already account for the total
Frobenius--Perron dimension $\FPdim(X)^2=4$, so
$X^{\otimes2}\cong\bigoplus_{\chi\in\widehat H}\chi$.
Hence $X$ is the unique faithful simple generator, with
$\nu=1$ and $\Phi=4$. The adjoint subcategory is exactly the
neutral pointed component; $X\otimes X^*$ contains all four
neutral simples, and the other simple adjoint products are
the unit. Thus $U(\mathscr C)\cong\mathbb{Z}/2\mathbb{Z}$.

For $\mathscr C(G,1,H,1)$, the category is
pointed with group $\widehat H\times G/H\cong (\mathbb{Z}/2\mathbb{Z})^3$ and has
no faithful simple generator. Moreover, $\Soc(G)=G$ is not
normally cyclic. Thus the socle criterion for trivial cocycles
does not extend unchanged to arbitrary cocycles. \qed
\end{example}

\subsection{Centers of group-theoretical fusion categories}\label{sec:centers}
\label{sec:pointed-centers}

Throughout this subsection $\kk$ has characteristic $0$.
For a group-theoretical fusion category $\mathscr C$ with presentation
$\mathscr C(G,\omega,H,\psi)$, Morita invariance gives a braided
equivalence
$\mathcal Z(\mathscr C)\simeq
 \mathcal Z(\Vect(G,\omega))$
\cite[Theorem~8.12.3]{EGNO}.
Let
$$\mathscr B:=\mathcal Z(\Vect(G,\omega)),\qquad A:=\operatorname{Inv}(\mathscr B),\qquad A_0:=\widehat{G_{\mathrm{ab}}},\qquad B:=Z_\omega(G).$$

\begin{lemma}\label{lem:center-full-support}
Let $\mathscr D\subseteq\mathscr B$ be a fusion subcategory such that every
$g\in G$ occurs in the support of some object of $\mathscr D$.
Then its M\"uger centralizer $\mathscr D'$ is pointed.
\end{lemma}

\begin{proof}
For a fusion subcategory $\mathscr E\subseteq\mathscr B$, let
$K_{\mathscr E}$ be the union of the supports of its objects.
Tensor products and duals show that this is a subgroup of $G$,
and the conjugacy-class supports of simple objects show that it is normal.
By hypothesis, $K_{\mathscr D}=G$.
The support and centralizer identities of
\cite[Proposition~5.2]{NNW} imply that $K_{\mathscr D'}$
centralizes $K_{\mathscr D}$ and that
\[
 K_{\mathscr D'}\subseteq Z(G),\qquad
 \mathscr D'\cap\Rep(G)=\Rep(G/K_{\mathscr D})=\Vect.
\]
Let $Y$ be a simple object of $\mathscr D'$. Its support is a
conjugacy class contained in $Z(G)$, hence a singleton $\{z\}$.
The support of $Y\otimes Y^*$ is therefore $\{1\}$, so this
object belongs to $\mathscr D'\cap\Rep(G)=\Vect$.
Moreover, rigidity gives
$\dim_\kk\Hom(\one,Y\otimes Y^*)
 =\dim_\kk\End(Y)=1$.
Thus $Y\otimes Y^*\cong\one$, and $Y$ is invertible.
Every simple object of $\mathscr D'$ is therefore invertible.
\end{proof}

\begin{theorem}
\label{thm:center-existence}
Let $\mathscr C$ be a group-theoretical fusion category over $\kk$ with characteristic $0$. The following
are equivalent:
\begin{enumerate}
\item $\mathcal Z(\mathscr C)$ has a faithful simple object.
\item $\operatorname{Inv}(\mathcal Z(\mathscr C))$ is cyclic.
\item $U(\mathcal Z(\mathscr C))$ is cyclic.
\end{enumerate}
For a pointed Morita presentation $\mathcal Z(\mathscr C)\simeq
\mathcal Z(\Vect(G,\omega))$, when these conditions hold, every
conjugacy class that normally generates $G$ supports a faithful simple
object.
\end{theorem}

\begin{proof}
Work in the braided equivalent category $\mathscr B$.
If $X$ is faithful, an invertible object $L$ satisfying $m_X(L)=1$
centralizes $X$ and hence the fusion subcategory it generates (see \S\ref{subsec:center-preliminaries}).
Thus $L$ centralizes all of $\mathscr B$. Nondegeneracy gives
$L\cong\one$, so $m_X:A\to\kk^\times$ is faithful.
Every finite subgroup of $\kk^\times$ is cyclic. This proves
that \textup{(1)} implies \textup{(2)}.

Conversely, assume that $A$ is cyclic. Its subgroup
$A_0=\widehat{G_{\mathrm{ab}}}$ is cyclic, so $G_{\mathrm{ab}}$ is cyclic.
By Kutzko's theorem \cite{Kutzko}, a finite group with cyclic
abelianization is normally generated by one element.
Choose any such normal generator $a\in G$ and a simple object
$X_0:=X(a,\pi_0)$ supported on its conjugacy class.
For $(1,\lambda)\in A_0$, equation~\eqref{eq:center-monodromy-explicit}
gives
$m_{X_0}(1,\lambda)=\lambda(a)$.
Thus $m_{X_0}|_{A_0}=\operatorname{ev}_a$, where
$\operatorname{ev}_a(\lambda):=\lambda(a)$.
This character is faithful; if $\lambda(a)=1$, then $\lambda$
is trivial on the normal closure of $a$, which is $G$.

A faithful character of a subgroup of a finite cyclic group extends
to a faithful character of the whole group. To see this, let the
subgroup and group have orders $d$ and $n$, respectively, with
$d\mid n$. In compatible cyclic coordinates, the prescribed character
has exponent $r$ modulo $d$, where $\gcd(r,d)=1$.
Choose an integer $k$ such that $k\equiv r\pmod d$ and
$k\equiv1\pmod\ell$ for every prime $\ell\mid n$ with
$\ell\nmid d$. The Chinese remainder theorem gives such $k$,
and $\gcd(k,n)=1$. The character with exponent $k$ is the required
faithful extension.

Choose such an extension $\xi:A\to\kk^\times$ of
$\operatorname{ev}_a$. The character $\xi m_{X_0}^{-1}$ is trivial
on $A_0$, so the exact sequence~\eqref{eq:center-flux-sequence}
gives a character $\eta:B\to\kk^\times$ with
$\xi m_{X_0}^{-1}=\eta\circ q$.
Since $B\subseteq Z(G)$, it acts on $\Ind_B^G\eta$ by the
character $\eta$; that is, for $z\in B$ and an elementary tensor $h\otimes v$,
\[
 z(h\otimes v)=h\otimes zv=\eta(z)(h\otimes v).
\]
Choose an irreducible constituent $\tau$ of this nonzero induced
representation. Then $\tau(z)=\eta(z)\operatorname{id}_\tau$ on $B$.
The neutral simple object $T:=X(1,\tau)$ therefore has monodromy
character $m_T=\eta\circ q$.
Every simple constituent $X$ of $T\otimes X_0$ is supported on
$a^G$, since $T$ is supported at the identity, and
$m_X=m_Tm_{X_0}=\xi$
by \eqref{eq:center-monodromy-product}.

Let $\mathscr D:=\langle X\rangle$.
The support of a tensor product of graded vector spaces is the
setwise product of their supports, and duality inverts the support.
Thus the support of $\mathscr D$ is $\langle a^G\rangle=G$, so
Lemma~\ref{lem:center-full-support} shows that $\mathscr D'$ is pointed.
An invertible object centralizes $\mathscr D$ exactly when it
centralizes $X$, so its invertible group is $\ker m_X=1$.
Thus $\mathscr D'=\Vect$, and the double-centralizer theorem gives
$\mathscr D=\mathscr B$. This proves
that \textup{(2)} implies \textup{(1)}. Since the normal generator
$a$ was arbitrary, it also proves the final claim.

For a modular category, monodromy identifies the universal grading
group with the character group of the invertible objects; that is,
$U(\mathscr B)\cong\widehat A$ \cite[\S\,6.1]{GN}.
A finite abelian group is cyclic exactly when its character group
is cyclic. Thus \textup{(2)} and \textup{(3)} are equivalent.
\end{proof}

\begin{corollary}
\label{thm:center-generator}
Let $X:=X(a,\pi)$ be a simple object of
$\mathscr B:=\mathcal Z(\Vect(G,\omega))$. Then
$\langle X\rangle=\mathscr B$ if and only if $\langle a^G\rangle=G$ and $\ker m_X=1$.
Thus if $\langle a^G\rangle=G$, then
$\FPdim(\langle X\rangle)=\frac{|G|^2}{|\ker m_X|}$.

More generally, let $X_i:=X(a_i,\pi_i)$, $1\leq i\leq t$. Then
$\langle X_1,\dots,X_t\rangle =\mathscr B$ if and only if
\[
 \langle a_1^G,\ldots,a_t^G\rangle=G,
 \qquad \bigcap_{i=1}^t\ker m_{X_i}=1.
\]
Under the first condition,
\[
 \FPdim\langle X_1,\ldots,X_t\rangle
 =\frac{|G|^2}{|\bigcap_{i=1}^t\ker m_{X_i}|}.
\]
If $A={\rm Inv}(\mathscr B)$ is noncyclic, then $\Phi(\mathscr B)=0$. If $A$ is cyclic, then
\[
 \Phi(\mathscr B)
 =\frac{|G|\varphi(|A|)}{|B|\varphi(|G_{\mathrm{ab}}|)}
   \#\{a\in G\mid\langle a^G\rangle=G\}.
\]
\end{corollary}

\begin{proof}
Let $\mathscr D:=\langle X\rangle$. Its support is
$\langle a^G\rangle$, so full support is necessary for
$\mathscr D=\mathscr B$. When the support is $G$,
Lemma~\ref{lem:center-full-support} shows that $\mathscr D'$ is pointed.
An invertible object $L$ belongs to $\mathscr D'$ exactly when
$m_X(L)=1$, since centralizing $X$ is equivalent to centralizing
the subcategory it generates. Thus
$\operatorname{Inv}(\mathscr D')=\ker m_X$ and
$\FPdim(\mathscr D')=|\ker m_X|$.
The identity
$\FPdim(\mathscr D)\FPdim(\mathscr D')=|G|^2$
\cite[Theorem~8.21.5]{EGNO} proves the dimension formula and,
together with the double-centralizer theorem, the generator criterion.

For a family, the support is
$\langle a_1^G,\ldots,a_t^G\rangle$, and an invertible object
centralizes the generated subcategory precisely when it lies in
every $\ker m_{X_i}$. The same argument proves both claims
for families.

The noncyclic case of the weighted count follows from
Theorem~\ref{thm:center-existence}. Suppose that $A$ is cyclic,
and fix a normal generator $a\in G$.
Let $C:=C_G(a)$, $b:=|B|$, and $R:=\kk^{\beta_a}[C]$.
Write $u_x$ for the standard basis element of $R$ indexed by $x\in C$.
For $z\in B$, equation~\eqref{eq:center-monodromy-explicit}
shows that $u_z$ acts as a scalar on every simple $R$-module.
Since $R$ is semisimple, its Wedderburn decomposition then implies
that $u_z$ is central in $R$.
Thus the twisted group subalgebra
$R_B:=\kk^{\beta_a|_{B\times B}}[B]$
is central, commutative, and semisimple of dimension $b$.
In particular, it has exactly $b$ primitive idempotents.
Choosing representatives $h$ of $C/B$ gives a decomposition
of $R_B$-modules
$R=\bigoplus_{h\in C/B}u_hR_B$.
Each $u_h$ is invertible, so $R$ is free of rank $|C|/b$ over $R_B$.
For every primitive idempotent $e\in R_B$, we therefore have
\[
 \dim_\kk(Re)=\frac{|C|}{b},\qquad
 \sum_{\substack{\pi\in\Irr_{\beta_a}(C)\\\pi(e)=\operatorname{id}}}
       (\dim\pi)^2=\frac{|C|}{b}.
\]
The second equality is the Wedderburn dimension formula for the
semisimple algebra $Re$.

The scalar action of $R_B$ on $\pi$ determines the monodromy
character of $X(a,\pi)$ by \eqref{eq:center-monodromy-explicit}.
Conversely, that character determines every scalar $\pi(z)$;
for each $z\in B$, choose an invertible $(z,\lambda)$ and divide
$m_{X(a,\pi)}(z,\lambda)$ by $\lambda(a)$.
Thus distinct $R_B$-characters give distinct monodromy characters.
All of them restrict to $\operatorname{ev}_a$ on $A_0$.
There are exactly $b=|A/A_0|$ extensions of this character to $A$,
and all $b$ summands $Re$ are nonzero by the freeness above.
The central-character summands and these extensions therefore
correspond bijectively.

Since $a$ normally generates $G$, $\operatorname{ev}_a$ is faithful.
Restriction of faithful characters from the cyclic group $A$ to
$A_0$ is surjective, by the Chinese remainder argument in the
proof of Theorem~\ref{thm:center-existence}.
In cyclic coordinates this is the group surjection
$(\ZZ/|A|\ZZ)^\times\twoheadrightarrow
 (\ZZ/|A_0|\ZZ)^\times$,
whose fibers all have the same size. Thus exactly
$f:=\varphi(|A|)/\varphi(|A_0|)$ of the extensions of
$\operatorname{ev}_a$ are faithful.
Each associated block has squared projective dimensions summing
to $|C|/b$, while $\FPdim X(a,\pi)=[G:C]\dim\pi$.
The contribution of the conjugacy class $a^G$ to the weighted count is
\[
 [G:C]^2 f\frac{|C|}{b}
 =\frac{|G|\,|a^G|}{|B|}
   \frac{\varphi(|A|)}{\varphi(|G_{\mathrm{ab}}|)}.
\]
Finally, summing $|a^G|$ over the conjugacy classes that normally
generate $G$ counts all normal generators of $G$. This proves the formula.
\end{proof}

The individual object criterion is Naidu's criterion
\cite[Theorem~3.9]{Naidu2021}, expressed using invertible objects.
Lemma~\ref{lem:center-full-support} justifies this reduction from
all central-support simple objects.
The character-realization argument in the proof of
Theorem~\ref{thm:center-existence} also shows, for every $a\in G$,
that
$$\{m_{X(a,\pi)}\mid\pi\in\Irr_{\beta_a}(C_G(a))\}
 =
 \{\xi\in\widehat A\mid\xi|_{A_0}=\operatorname{ev}_a\}.
$$
Indeed, the restriction condition follows from
\eqref{eq:center-monodromy-explicit}. Conversely, for an extension
$\xi$ on the right, choose any $X_0:=X(a,\pi_0)$. The character
$\xi m_{X_0}^{-1}$ factors through $B$, and the induced-representation
argument above produces a neutral simple $T$ such that every
simple constituent of $T\otimes X_0$ has character $\xi$.
(Neither normal generation by $a$ nor cyclicity of $A$ is used in
this argument.)

\begin{corollary}
\label{cor:untwisted-center-generators}
The category $\mathcal Z(\Vect(G))$ has a simple tensor generator
if and only if $Z(G)$ and $G_{\mathrm{ab}}$ are cyclic and
\begin{equation*}
 \gcd(|Z(G)|,|G_{\mathrm{ab}}|)=1.
\end{equation*}
More precisely, write $\lambda_\pi:Z(G)\to\kk^\times$ for the central
character of $\pi\in\Irr(C_G(a))$. Then $X(a,\pi)$ is a tensor
generator if and only if
$\gen{a^G}=G$, $\lambda_\pi$ is faithful, and $\gcd(|Z(G)|,|G_{\mathrm{ab}}|)=1$.
When the existence conditions hold,
\[
 \Phi\bigl(\mathcal Z(\Vect(G))\bigr)
 =\frac{|G|\varphi(|Z(G)|)}{|Z(G)|}
   \#\{a\in G\mid\langle a^G\rangle=G\}.
\]
Otherwise this weighted count is zero.
\end{corollary}

\begin{proof}
When $\omega=1$, equations
\eqref{eq:center-flux-sequence}--\eqref{eq:center-invertible-product-explicit}
identify
$A=Z(G)\times\widehat{G_{\mathrm{ab}}}$.
This product is cyclic exactly when the two factors are cyclic of
relatively prime orders, so the existence claim follows from
Theorem~\ref{thm:center-existence}.
For a specified simple object, \eqref{eq:center-monodromy-explicit}
becomes
\[
 m_{X(a,\pi)}(z,\chi)=\lambda_\pi(z)\chi(a).
\]
If $a$ normally generates $G$, evaluation at $a$ is faithful on
$\widehat{G_{\mathrm{ab}}}$. The displayed character is then faithful
exactly when $\lambda_\pi$ is faithful and its image has trivial
intersection with the image of evaluation at $a$. These finite
cyclic subgroups of $\kk^\times$ have trivial intersection exactly
when their orders are relatively prime. Apply
Corollary~\ref{thm:center-generator}.
The weighted count follows from the same Corollary~\ref{thm:center-generator} and
$\varphi(|A|)=\varphi(|Z(G)|)\varphi(|G_{\mathrm{ab}}|)$
when the two factor orders are relatively prime.
\end{proof}

\begin{example}
\label{ex:center-s3-simple}
For $G:=S_3$, the normal generators are the transpositions,
$Z(G)=1$, and $G_{\mathrm{ab}}\cong \mathbb{Z}/2\mathbb{Z}$.
The two irreducible characters of the centralizer
$C_{S_3}((12))\cong \mathbb{Z}/2\mathbb{Z}$ give exactly two simple tensor generators
of $\mathcal Z(\Vect(S_3))$, both of dimension $3$. Hence
\[
 \nu(\mathcal Z(\Vect(S_3)))=2,\qquad
 \Phi(\mathcal Z(\Vect(S_3)))=18.
\]
In fact these conclusions hold for every $3$-cocycle on $S_3$, since 
the exact sequence \eqref{eq:center-flux-sequence} gives $A=A_0\cong \mathbb{Z}/2\mathbb{Z}$, while every projective
multiplier on the cyclic centralizer is a coboundary.
This is also the case $S_3\cong\operatorname{Dih}_3$ of
\cite[Example~3.11(b)]{Naidu2021}.

If $G$ is {\em nonabelian simple}, then $Z(G)=G_{\mathrm{ab}}=1$, so
$A=1$ for every $\omega$. Every $a\ne1$ normally generates $G$.
Thus every simple $X(a,\pi)$ with $a\ne1$ is a tensor
generator, for every $\omega$ and every allowable $\pi$.
This special case also follows from
\cite[Corollary~3.10 and Example~3.11(c)]{Naidu2021}.
The simples with $a=1$ form the proper fusion subcategory $\Rep(G)\subset \mathscr B$.
Thus, with $k(G)$ denoting the number of conjugacy classes of $G$,
$\nu(\mathscr B)=\rank(\mathscr B)-k(G)$ and 
$\Phi(\mathscr B)=|G|^2-|G|$. \qed
\end{example}

For cyclic $G$, the fusion rules and the invariant factors of the
group of invertibles are known \cite[\S5.1.2, equation~(5.3)]{BuicanRadhakrishnan}.
The same cyclic presentation and invariant factors occur in
\cite[Lemma~4.4 and Proposition~4.5]{LiLiu}. We recall the calculation
in our notation and deduce the generator count.

\begin{proposition}
\label{prop:center-cyclic-twists}
Let $n\geq2$, and let
$0\leq s<n$. Choose a primitive $n^2$th root $\zeta\in\kk^\times$, and let
$\xi:=\zeta^n$. Represent elements of $\mathbb{Z}/n\mathbb{Z}$
by the integers $0,\ldots,n-1$, and define the normalized $3$-cocycle
\[
 \omega_s(a,b,c)=\xi^{s a\lfloor(b+c)/n\rfloor}\qquad (a,b,c\in \mathbb{Z}/n\mathbb{Z}).
\]
The category $\mathcal Z(\Vect(\mathbb{Z}/n\mathbb{Z},\omega_s))$ is pointed, and its
group of invertible objects is
\begin{equation}\label{eq:center-cyclic-fusion-group}
 A_{n,s}\cong (\mathbb{Z}/d\mathbb{Z})\times (\mathbb{Z}/(n^2/d)\mathbb{Z}),\qquad d:=\gcd(n,2s).
\end{equation}
Thus, it has a simple tensor generator if and only if
$\gcd(n,2s)=1$. If this holds, the simple object supported at $1\in \mathbb{Z}/n\mathbb{Z}$
with projective character $x\mapsto\zeta^{sx}$ is a tensor generator.

Moreover,
\[
 \nu\bigl(\mathcal Z(\Vect(\mathbb{Z}/n\mathbb{Z},\omega_s))\bigr)
 =\Phi\bigl(\mathcal Z(\Vect(\mathbb{Z}/n\mathbb{Z},\omega_s))\bigr)
 =\begin{cases}
    \varphi(n^2),&\gcd(n,2s)=1,\\
    0,&\gcd(n,2s)>1.
  \end{cases}
\]
\end{proposition}

\begin{proof}
Write $[a+b]_n$ for the residue of $a+b$ in $\{0,\ldots,n-1\}$.
The identity
\[
 \left\lfloor\frac{b+c}{n}\right\rfloor+
 \left\lfloor\frac{[b+c]_n+t}{n}\right\rfloor
 =
 \left\lfloor\frac{c+t}{n}\right\rfloor+
 \left\lfloor\frac{b+[c+t]_n}{n}\right\rfloor
\]
verifies the $3$-cocycle identity for $\omega_s$.
More explicitly, after using this identity, the difference between
the exponents of $\xi$ on its two sides is
$sn\lfloor(a+b)/n\rfloor\lfloor(c+t)/n\rfloor$, which is
divisible by $n$. Normalization follows since the exponent is
zero whenever one of the arguments is zero.
These $n$ cocycles represent all classes. Indeed, the periodic
resolution of the cyclic group gives
$H^3(\ZZ/n\ZZ,\kk^\times)\cong\mu_n$, the group of $n$th roots of unity.
The product $\prod_{j=0}^{n-1}\omega(1,j,1)$ is unchanged by a
$3$-coboundary, whose factors telescope, and takes the distinct values
$\xi^s$ on the displayed cocycles.
Using \eqref{eq:center-beta-explicit}, we obtain
\[
 \beta_a(x,y)=\xi^{s a\lfloor(x+y)/n\rfloor}.
\]
For $0\leq j<n$, let
$\lambda_{a,j}(x):=\zeta^{sax}\xi^{jx}$.
These functions satisfy
\[
 \frac{\lambda_{a,j}(x)\lambda_{a,j}(y)}
      {\lambda_{a,j}([x+y]_n)}
 =\zeta^{san\lfloor(x+y)/n\rfloor}
 =\beta_a(x,y).
\]
Thus they are $1$-dimensional $\beta_a$-projective representations.
Tensoring by $\lambda_{a,0}^{-1}$ identifies the category of
$\beta_a$-projective representations with ordinary representations
of $\ZZ/n\ZZ$. The $n$ displayed characters therefore exhaust
the irreducibles over $a$, and all $n^2$ simple objects $X(a,j)$
of the center are invertible.

Let $q:=\lfloor(a+b)/n\rfloor$.
Equation~\eqref{eq:center-beta-explicit} gives
$\beta_x(a,b)=\xi^{sxq}$, so the projective character of the
tensor product, by \eqref{eq:center-invertible-product-explicit}, is
\[
 \begin{aligned}
 \beta_x(a,b)\lambda_{a,j}(x)\lambda_{b,l}(x)
 &=\xi^{sxq}\zeta^{s(a+b)x}\xi^{(j+l)x}=\zeta^{s[a+b]_nx}\xi^{(j+l+2sq)x}.
 \end{aligned}
\]
Hence
\[
 X(a,j)\otimes X(b,l)
 \cong X\bigl([a+b]_n,[j+l+2sq]_n\bigr).
\]
In additive notation, let $u:=X(1,0)$ and $v:=X(0,1)$.
Then $X(a,j)=au+jv$ for $0\leq a,j<n$, while
$nv=0$ and $nu=2sv$.
The resulting presentation has relation matrix
\[
 \begin{pmatrix}n&-2s\\0&n\end{pmatrix}.
\]
Its determinant is $n^2$, the known order of $A_{n,s}$, so these
are all the relations. The first Smith invariant is the greatest
common divisor of the matrix entries, namely $d=\gcd(n,2s)$;
the second is $n^2/d$. This proves
\eqref{eq:center-cyclic-fusion-group}.

A pointed fusion category has a simple tensor generator precisely
when its group of invertible objects is cyclic. Since $d\mid n$,
the invariant factors above show that this happens exactly when
$d=1$. In that case, $2s$ is invertible modulo $n$, and
$nu=2sv$ implies $v\in\gen{u}$. Thus $u=X(1,0)$ itself generates
$A_{n,s}$ and has the projective character stated in the proposition.
When the group is cyclic, exactly $\varphi(n^2)$ of its elements
generate it. Every simple object has Frobenius--Perron dimension
$1$, so the weighted and unweighted counts coincide; otherwise
both counts are zero.
\end{proof}

\begin{example}\label{ex:center-cyclic-three}
For $n=3$ and $s=1$, the group in
\eqref{eq:center-cyclic-fusion-group} is $\mathbb{Z}/9\mathbb{Z}$; the object $X(1,0)$
has order $9$ and is a simple tensor generator. Thus a nontrivial twist
can produce a simple generator even when the untwisted center, whose
fusion group is $\mathbb{Z}/3\mathbb{Z}\times \mathbb{Z}/3\mathbb{Z}$, has none.
All six generators of $\mathbb{Z}/9\mathbb{Z}$ are faithful simple objects, so
$\nu=\Phi=6$.
For $n=2$ and $s=1$, the fusion group is $\mathbb{Z}/2\mathbb{Z}\times \mathbb{Z}/2\mathbb{Z}$, so the
center $\mathcal Z\!\left(\operatorname{Vec}(\mathbb{Z}/2\mathbb{Z},\omega_1)\right)$,
where 
$\omega_1(a,b,c):=(-1)^{abc}$,
has no simple tensor generator.
For even $n$, none of the centers
$\mathcal Z(\Vect(\mathbb Z/n\mathbb Z,\omega_s))$ has a simple tensor generator. \qed
\end{example}

\section{Rank-two categories in characteristic \texorpdfstring{$p>0$}{p>0}}\label{sec:rank-two}

Let $\C$ have simple objects $\one,X$. Then $X$ is self-dual and
generates $\C$, and its fusion rule is
\[
  X^{\otimes2}\cong\one\oplus mX,\qquad m\in\ZZ_{\geq0}.
\]
In characteristic $0$, Ostrik's classification gives exactly four tensor
equivalence classes: the two pointed categories with $m=0$, and the
Fibonacci and Yang--Lee categories with $m=1$ \cite{OstrikRankTwo}.
Every separable rank-two category in characteristic $p>0$ lifts to
one of these four categories in characteristic $0$; in particular, its
fusion rule has $m\in\{0,1\}$ \cite[Theorem~9.3]{ENO}.
The argument below also treats categories of global dimension $0$
and requires neither a braiding nor a pivotal structure.
Etingof, Ostrik and Venkatesh ask whether $m\geq2$ can occur
in positive characteristic and exclude this case for braided categories
\cite[\S4.3]{EOV}. We use the signed multiplicities in the
sphericalization, as in Thornton's calculation for near-group categories
over $\CC$ \cite[Lemmas~2.3--2.4]{Thornton}. In positive characteristic,
vanishing of the global dimension imposes a congruence on their difference.

\begin{theorem}\label{thm:rank-two-obstruction}
Let $\C$ be a fusion category in
characteristic $p>2$, with simple objects $\one,X$ and
$X^{\otimes2}\cong\one\oplus mX$ ($m\in\ZZ_{\geq0}$).
If $\Dim(\C)=0$, there is an integer $s$ such that
\begin{equation*}
  |s|\leq m,\qquad s\equiv m\pmod2,\qquad p\mid s^2+4.
\end{equation*}
In particular, $p\equiv1\pmod4$ and
\begin{equation*}
  p\leq
  \begin{cases}
    m^2+4,&m\text{ odd},\\
    m^2/4+1,&m\text{ even}.
  \end{cases}
\end{equation*}
For $m\geq2$, the hypothesis $\Dim(\C)=0$ is automatic.
If $m\equiv2\pmod4$, the bound sharpens to
$p\leq(m-2)^2/4+1$.
\end{theorem}

\begin{proof}
Let $F:\widetilde{\C}\to\C$ be the sphericalization from
\S\ref{subsec:sphericalization}. Its simple objects are
$\one_+,\one_-,X_+,X_-$, with dimensions $1,-1,d,-d$, where
$d\ne0$. The central sign object $g:=\one_-$ exchanges the two
lifts of $X$ and satisfies $g^{\otimes2}\cong\one_+$.

Since $X^*\cong X$, the dual of a lift of $X$ is again a lift of $X$.
Sphericality preserves its dimension under duality, and $d\ne-d$
because $p>2$. Thus both $X_+$ and $X_-$ are self-dual.
Rigidity gives multiplicity one for $\one_+$ in $X_+^{\otimes2}$.
Applying $F$ gives $X^{\otimes2}\cong\one\oplus mX$; its unit
has multiplicity one, already accounted for by $\one_+$.
Thus $\one_-$ does not occur, and
\[
 X_+^{\otimes2}\cong\one_+\oplus aX_+\oplus bX_-,
 \qquad a,b\in\ZZ_{\geq0},\quad a+b=m.
\]
Let $s:=a-b$. Then $|s|\leq m$ and $s\equiv m\pmod2$.
Taking spherical dimensions gives $d^2=1+sd$.
By \eqref{eq:sphericalization-norms}, $|X|^2=d^2$ and
$\Dim(\C)=1+d^2$. Therefore
\[
 \begin{aligned}
 \Dim(\C)^2
 &=(1+d^2)^2=(d^2-1)^2+4d^2
 =(s^2+4)d^2
 =(s^2+4)|X|^2.
 \end{aligned}
\]
Since $|X|^2\ne0$, this identity shows that $\Dim(\C)=0$
is equivalent to the integer divisibility $p\mid s^2+4$.
In particular, the image of $s/2$ in $\mathbb F_p$ squares to
$-1$. The multiplicative group $\mathbb F_p^\times$ is cyclic,
so $-1$ is a square precisely when $p\equiv1\pmod4$.

If $m$ is odd, the positive integer $s^2+4$ gives
$p\leq s^2+4\leq m^2+4$.
If $m$ is even, write $s=2t$. Since $p$ is odd,
$p\mid t^2+1$, and $|t|\leq m/2$. Thus
$p\leq t^2+1\leq m^2/4+1$.

For the refined bound, suppose $m\equiv2\pmod4$, and let
$n:=m/2$, which is a positive odd integer.
If $t$ is even, then $|t|\leq n-1$, so
$p\leq(n-1)^2+1$.
If $t$ is odd, then $p$ divides the positive integer
$(t^2+1)/2$, and
\[
 p\leq\frac{t^2+1}{2}\leq\frac{n^2+1}{2}
 \leq(n-1)^2+1.
\]
The last inequality follows from
$(n-1)^2+1-(n^2+1)/2=(n-1)(n-3)/2\geq0$
for positive odd $n$. This is the claimed bound
$p\leq(m-2)^2/4+1$.

Finally, if $m\geq2$ and $\Dim(\C)\ne0$, the lifting theorem
\cite[Theorem~9.3]{ENO} produces a fusion category in characteristic
$0$ with the same fusion rule. Ostrik's classification
\cite{OstrikRankTwo} permits only $m=0$ or $m=1$, a contradiction.
Thus $\Dim(\C)=0$ is automatic for $m\geq2$.
\end{proof}

\begin{proposition}\label{prop:pivotal-rank-two}
Let $\C$ be a pivotal rank-two fusion category in characteristic $p>0$,
with $X^{\otimes2}\cong\one\oplus mX$ ($m\in\ZZ_{\geq0}$). Then
$\Dim(\C)=0$ if and only if $p\mid m^2+4$.
Thus $m\geq2$ requires $p\mid m^2+4$; for $p=2$, it requires even $m$.
If $m>0$, the pivotal structure is unique.
\end{proposition}

\begin{proof}
For each simple object $Y$, its left pivotal dimension equals
the right pivotal dimension of $Y^*$. Both simples are self-dual, so
the two dimensions agree on simples. By semisimplicity the pivotal
structure is spherical.
Let $d:=\dim(X)\ne0$ and $D:=\Dim(\C)$.
Taking dimensions of the fusion rule gives
$d^2=1+md$, and sphericality gives $D=1+d^2$. Hence
\[
 D^2=(d^2-1)^2+4d^2=(m^2+4)d^2.
\]
Since $d\ne0$, we have $D=0$ exactly when the integer $m^2+4=0$
in $\kk$, equivalently when $p\mid m^2+4$.
For $m\geq2$, nonzero global dimension would give a
lift in characteristic $0$ with the same fusion rule, contradicting
Ostrik's classification. Therefore $D=0$ in this case.
For $p=2$, the condition $2\mid m^2+4$ is exactly that $m$ is even.

For uniqueness, two pivotal structures differ by a tensor
automorphism of $\mathrm{Id}_{\C}$. Its components on
$\one$ and $X$ are $\operatorname{id}_{\one}$ and
$\lambda\operatorname{id}_X$, respectively, for
$\lambda\in\kk^\times$.
Its component on $X^{\otimes2}$ is therefore
$\lambda^2\operatorname{id}_{X^{\otimes2}}$.
Naturality with respect to an inclusion of the summand $\one$
forces $\lambda^2=1$. When $m>0$, an inclusion of a summand
$X$ also forces $\lambda^2=\lambda$. Thus $\lambda=1$,
and the two pivotal structures agree.
\end{proof}

\begin{proposition}\label{prop:nonpivotal-rank-two}
Let $\C$ have rank two and fusion rule
$X^{\otimes2}\cong\one\oplus mX$ ($m\in\ZZ_{\geq0}$) in characteristic $p>2$.
\begin{enumerate}
\item If $m\leq1$, then $\C$ admits a spherical structure.
\item If $\C$ admits no pivotal structure, then $m\geq2$ and there is
an integer $s$ satisfying
\[
  |s|\leq m-2,\qquad s\equiv m\pmod2,\qquad p\mid s^2+4.
\]
In particular,
\[
  p\leq
  \begin{cases}
    (m-2)^2+4,&m\text{ odd},\\
    (m-2)^2/4+1,&m\text{ even}.
  \end{cases}
\]
If $m\equiv0\pmod4$, this sharpens to
$p\leq(m-4)^2/4+1$.
\end{enumerate}
\end{proposition}

\begin{proof}
Use the sphericalization and the nonnegative integers $a,b$
from the proof of Theorem~\ref{thm:rank-two-obstruction}, so that
$a+b=m$ and
$X_+^{\otimes2}\cong\one_+\oplus aX_+\oplus bX_-$.
If $b=0$, the full additive subcategory with simples
$\one_+,X_+$ is closed under tensor products and duals.
It is therefore a fusion subcategory of $\widetilde{\C}$ and
inherits its spherical structure.
The forgetful functor maps these two simples bijectively to
$\one,X$ and induces isomorphisms on their Hom spaces.
By semisimplicity its restriction is fully faithful and essentially
surjective, hence a tensor equivalence with $\C$.
Transporting the spherical structure along this equivalence gives
one on $\C$.

If $a=0$, use the subcategory with simples $\one_+,X_-$ instead.
Indeed, $X_-\cong g\otimes X_+$, and centrality of $g$ and
$g^{\otimes2}\cong\one_+$ give
$X_-^{\otimes2}\cong X_+^{\otimes2}
 \cong\one_+\oplus bX_-$.
The same argument applies. When $m\leq1$, the equality $a+b=m$
forces at least one coefficient to vanish, proving \textup{(1)}.

If $\C$ admits no pivotal structure, neither coefficient can
vanish. Thus $a,b\geq1$, $m\geq2$, and
\[
 |s|=|a-b|=m-2\min(a,b)\leq m-2,
 \qquad s:=a-b\equiv m\pmod2.
\]
The lifting argument in Theorem~\ref{thm:rank-two-obstruction}
gives $\Dim(\C)=0$, and its dimension calculation gives
$p\mid s^2+4$ for this same integer $s$.
For odd $m$, it follows that $p\leq s^2+4\leq(m-2)^2+4$.
For even $m$, writing $s=2t$ gives
$p\mid t^2+1$ and $|t|\leq(m-2)/2$, hence the displayed even bound.
Finally, when $m\equiv0\pmod4$, the integer $(m-2)/2$ is odd.
The refined parity argument in the preceding theorem, with $m-2$
in place of $m$, gives $p\leq(m-4)^2/4+1$.
\end{proof}

\begin{remark}
Wang--Dong--Li \cite{WDL} classify, in characteristic $0$, the
fusion rings of fusion categories generated by a self-dual simple object
of Frobenius--Perron dimension $2$. Their five types are described
by valued graphs and generalized Cartan matrices. \qed
\end{remark}

\begin{corollary}\label{cor:rank-two-three-mod-four}
In characteristic $p\equiv3\pmod4$,
every rank-two fusion category is separable. There are exactly four
classes up to tensor equivalence: the two pointed categories
$\Vect(\mathbb{Z}/2\mathbb{Z},\omega)$ and the two distinct reductions of the
Fibonacci and Yang--Lee tensor categories.
More generally, in characteristic $p>0$ there are exactly four
separable rank-two tensor equivalence classes if $p\notin\{2,5\}$,
and exactly two if $p\in\{2,5\}$. In characteristic $2$ the two
separable classes are nonpointed; in characteristic $5$ they are pointed.
\end{corollary}

\begin{proof}
If $p\equiv3\pmod4$, Theorem~\ref{thm:rank-two-obstruction}
excludes zero global dimension, so every rank-two fusion category
is separable. In any characteristic $p>0$, a separable
rank-two category lifts to characteristic $0$ with the same
fusion rule. Ostrik's classification permits only $m=0$ and $m=1$,
with two characteristic-zero tensor equivalence classes for each
fusion rule. Faithfulness of lifting
\cite[Theorem~4.1]{EtingofLifting} therefore gives at most two
separable tensor equivalence classes for each of these two fusion rules.

For $p\ne2$, the classes with $m=0$ are the pointed
categories associated to
$H^3(\ZZ/2\ZZ,\kk^\times)\cong\{1,-1\}$.
Their global dimension is $2$, so both are separable.
For $p=2$, every pointed rank-two category has global dimension
$2=0$ and is not separable.

For $m=1$ and $p\ne5$, the Fibonacci and Yang--Lee tensor
categories have good reductions \cite[Remark~4.8]{EOV}.
Their spherical structures reduce, and their dimensions satisfy
\[
 d^2=1+d,\qquad \Dim(\C)^2=5d^2\ne0.
\]
Thus both reductions are separable, including when $p=2$.
They remain distinct as tensor categories; their spherical
dimensions are the two distinct roots of $d^2-d-1$, whose
discriminant is $5$, and the pivotal structure is unique by
Proposition~\ref{prop:pivotal-rank-two}.
For $p=5$, every category with $m=1$ is spherical by
Proposition~\ref{prop:nonpivotal-rank-two}, and
Proposition~\ref{prop:pivotal-rank-two} gives zero global dimension.

We have therefore exhibited four separable classes when
$p\notin\{2,5\}$, two nonpointed separable classes when $p=2$,
and two pointed separable classes when $p=5$.
The lifting bound shows that these lists exhaust the possibilities.
In particular, the four-class list is the complete rank-two
classification when $p\equiv3\pmod4$.
\end{proof}

\begin{corollary}\label{cor:rank-two-small-m}
The following hold:
\begin{enumerate}
\item
The fusion rule $X^{\otimes2}\cong\one\oplus2X$ has no categorification
in characteristic $p>2$. 
\item
If $3\leq m\leq6$ and $p>2$, any categorification satisfies the
following necessary conditions.
\begin{itemize}
\item $m=3$: $p=13$ in the pivotal case, and $p=5$ in the nonpivotal case.
\item $m=4$: $p=5$ in the pivotal case; the nonpivotal case is impossible.
\item $m=5$: $p=29$ in the pivotal case, and $p\in\{5,13\}$
in the nonpivotal case.
\item $m=6$: $p=5$ in either case.
\end{itemize}
\end{enumerate}
\end{corollary}

\begin{proof}
For $m=2$, the even bound in
Theorem~\ref{thm:rank-two-obstruction} gives $p\leq2$,
contrary to $p>2$.
For a pivotal category, Proposition~\ref{prop:pivotal-rank-two}
requires $p\mid m^2+4$. For $m=3,4,5,6$, respectively, these
integers are
$13$, $20=4\cdot5$, $29$, and $40=8\cdot5$.
Their odd prime divisors give the pivotal entries in the list.

In the nonpivotal case,
Proposition~\ref{prop:nonpivotal-rank-two} requires
$|s|\leq m-2$ and $s\equiv m\pmod2$.
The possible values of $s^2+4$ are therefore
\[
 m=3:\,\, \{5\},\qquad 
 m=4:\,\, \{4,8\},\qquad
 m=5:\,\, \{5,13\},\qquad
 m=6:\,\, \{4,8,20\}.
 \]
Taking odd prime divisors gives the nonpivotal entries.
For $m=4$, neither $4$ nor $8$ has an odd prime divisor.
\end{proof}

\begin{remark}
The classification of braided rank-two categories by Etingof, Ostrik, and Venkatesh 
\cite[Proposition~4.7 and Remark~4.8]{EOV} excludes $m\geq2$ in every
characteristic. For $m=1$ and $p\ne5$, the Fibonacci and Yang--Lee reductions each admit two mutually
inverse braidings. For $m=1$ and $p=5$, the unique braided category is
$\Ver_5^+$. For $m=0$, there are four braided
equivalence classes when $p\ne2$ and one when $p=2$.
 \qed
\end{remark}

\begin{remark}
In characteristic $0$, Edie-Michell's classification
\cite[Theorem~1.1]{EMSmall} assumes
$\C=\langle X\rangle$, $\FPdim(X)<2$, and $\C_{\ad}=\langle X\otimes X^*\rangle$.
It gives an explicit list up to tensor equivalence and twisting the
associator by a $3$-cocycle on the cyclic grading group. Its ingredients
are cyclic pointed categories, categories of $ADE$ type, and the
exceptional quantum-subgroup categories $\mathscr E_4$ and
$\mathscr E_{16,6}$.

For a simple tensor generator $X$, the equality
$\C_{\ad}=\langle X\otimes X^*\rangle$ holds whenever
$X\otimes X^*\cong X^*\otimes X$. This includes the cases in which
$X$ is self-dual or $\C$ is braided. Indeed, for every simple
constituent $Y$ of $X^{\otimes n}$, the object $Y\otimes Y^*$ is a summand of
$X^{\otimes n}\otimes(X^*)^{\otimes n}
  \cong(X\otimes X^*)^{\otimes n}$.
Thus $\C_{\ad}\subseteq\langle X\otimes X^*\rangle$; the reverse
inclusion follows from the definition of $\C_{\ad}$. \qed
\end{remark}

\begin{remark}
For a {\em unitary} fusion category over $\CC$ generated by a simple object
of Frobenius--Perron dimension $(1+\sqrt5)/2$,
\cite[Theorem~1.1]{EMGolden} gives the families
\[
  \Fib^{\boxtimes n}\rtimes^{\omega} \mathbb{Z}/(nm)\mathbb{Z}
  \qquad\text{and}\qquad
  \mathcal{TT}_3^{\boxtimes n}\rtimes^{\omega} \mathbb{Z}/(2nm)\mathbb{Z},
  \qquad n,m\in\mathbb{Z}_{\geq1}.
\]
The first action cyclically permutes the $n$ Fibonacci factors. The
second factors through an order-$2n$ action that also interchanges
the two Fibonacci generators in the rank-six category
$\mathcal{TT}_3$, the dual even part of the $2D2$ subfactor.
Here $\omega$ is a $3$-cocycle on the acting cyclic group, with
values in $S^1$: on $\mathbb{Z}/(nm)\mathbb{Z}$ in the first family
and on $\mathbb{Z}/(2nm)\mathbb{Z}$ in the second. \qed
\end{remark}

\raggedbottom

\end{document}